\documentclass[11pt]{article}
\usepackage[english]{babel}
\usepackage{amsmath,amssymb,latexsym,theorem}
\usepackage{authblk}

\usepackage[letterpaper,margin=1.28in]{geometry}
\usepackage{microtype}
\usepackage{xcolor}
\definecolor{revisiongreen}{RGB}{0,112,40}
\usepackage[hidelinks]{hyperref}
\hypersetup{pdftitle={Around the Conjecture of Lewin and Rota Nodari},pdfauthor={Hichem Hajaiej}}
\usepackage{epsfig}
\numberwithin{equation}{section}
\newenvironment{itemizeminus}{\begin{itemize} }{\end{itemize}}
\newenvironment{proof}{\noindent\textbf{Proof\ }}{\hspace*{\fill}$\Box$\medskip}
\newtheorem{theorem}{Theorem}[section]
\newtheorem{corollary}[theorem]{Corollary}
\newtheorem{lemma}[theorem]{Lemma}
\newtheorem{proposition}[theorem]{Proposition}
\newtheorem{example}[theorem]{Example}
\newtheorem{remark}[theorem]{Remark}
\begin{document}
\title{Around the Conjecture of Lewin and Rota Nodari}
\author{Hichem Hajaiej}
\affil{Department of Mathematics, California State University, Los Angeles, CA 90032, USA}
\date{}
\maketitle

\begin{abstract}
We investigate the conjectures of Lewin and Rota Nodari concerning the mass curve of positive standing waves for the double-power nonlinear Schr\"odinger equation
\(-\Delta u+\omega u=u^q-u^p\), \(1<q<p\). We establish strict mass monotonicity throughout the mass-subcritical and mass-critical ranges in dimension two and in every dimension \(n\ge4\), complementing the known three-dimensional result. Just above the mass-critical exponent, we prove that the mass curve has a unique nondegenerate minimum. Our analysis extends to separated defocusing mixtures, remains uniform as the two powers coalesce, and gives a quantitative near-critical range for unbounded defocusing exponents. It yields exact multiplicity of positive normalized solutions, a strict separation between the minimum mass and the energy-attainment threshold, and uniqueness of constrained minimizers in the stated near-critical regime. For Sobolev-subcritical mixtures in dimensions two and three, the standing wave at the mass minimum is orbitally unstable despite having purely imaginary linearized spectrum.

In contrast to the predicted finite transition in the defocusing exponent, we show that in every dimension \(n\ge7\) there is a strip immediately above the Sobolev-critical focusing exponent in which the initial mass slope is negative for every higher defocusing power. Thus every such branch has an interior global minimum, regardless of how large the defocusing exponent becomes. We also obtain an exact projected slope formula, explicit bounds on critical frequencies, and a uniform low-frequency exclusion of critical points on both sides of the Sobolev exponent. The proofs combine local Pohozaev identities, radial quadratic-form estimates, singular perturbation analysis and a Sobolev-bubble limit.
\end{abstract}



\section{Introduction}\label{sec. intro}

{\color{black}
We consider the focusing--defocusing nonlinear Schr\"odinger equation
\[
 i\partial_t\psi=-\Delta\psi-f(\psi),\qquad
 f(\psi)=|\psi|^{q-1}\psi-|\psi|^{p-1}\psi,
 \qquad 1<q<p,
\]
on \(\mathbb R^n\), together with extensions to mixtures of powers. A standing wave is a solution of the form
\(\psi(t,x)=e^{i\omega t}u(x)\), where the real profile satisfies
\[
 -\Delta u+\omega u=f(u).
\]
For sufficiently regular solutions the flow conserves mass and energy. In the real profile formulation we use
\[
 F(t):=\int_0^t f(\tau)\,d\tau
 =\frac{|t|^{q+1}}{q+1}-\frac{|t|^{p+1}}{p+1},
 \qquad F_\omega(t):=F(t)-\frac{\omega}{2}t^2,
\]
\[
 Q(u)=\tfrac12\|u\|_2^2,\qquad
 E(u)=\tfrac12\|\nabla u\|_2^2-\int_{\mathbb R^n}F(u).
\]
Put $S_\omega=E+\omega Q$. The two variational formulations are
\[
 S_\omega'(u)=0\quad(\omega\text{ prescribed}),\qquad
 E'(u)+\omega Q'(u)=0,\quad Q(u)=c\quad(c\text{ prescribed}).
\]
Write $\omega_*:=\max_{t>0}2F(t)/t^2$ for the double-power upper frequency threshold. On the positive branch $u_\omega$, set $M(\omega)=Q(u_\omega)$ and
$d(\omega)=S_\omega(u_\omega)$. Stationarity gives
\[
 d'(\omega)=M(\omega),\qquad d''(\omega)=M'(\omega).
\]
Under fixed-frequency uniqueness, the number of positive normalized profiles modulo translations is
\[
 \mathcal N(c)=\#\{\omega\in(0,\omega_*):M(\omega)=c\}.
\]
Hence strict monotonicity implies $\mathcal N(c)=1$ for $c$ in the range of $M$.
The celebrated Grillakis--Shatah--Strauss theory \cite{GSS-one,GSS-two}, following Shatah and Strauss \cite{Shatah-Strauss-1985}, gives the dynamical counterpart. Under its spectral and well-posedness hypotheses, including one negative direction of the real linearized action,
\[
 \begin{array}{ll}
 M'(\omega)>0 &\Longrightarrow \text{orbital stability},\\
 M'(\omega)<0 &\Longrightarrow \text{orbital instability}.
 \end{array}
\]
The ordinary slope criterion is inconclusive at $M'=0$. Thus injectivity determines normalized uniqueness, whereas the slope determines stability under the stated hypotheses.

\paragraph{The pure-power benchmark.}
The classical pure-power theory combines existence by radial compactness \cite{Strauss-1977}, fixed-frequency uniqueness \cite{Coffman-1972,McLeod-Serrin-1981,Kwong,McLeod-1993}, and stability and sharp interpolation estimates \cite{Cazenave-Lions-1982,rev:WeinsteinSharp,Weinstein-Modulational}.

These results give an explicit benchmark for the mass curve.
For \(f(t)=|t|^{s-1}t\) and \(1<s<2^\ast-1\), let \(W_s\)
be the positive radial unit-frequency profile. Here
\(2^\ast=2n/(n-2)\) for \(n\ge3\) and \(2^\ast=\infty\)
for \(n=1,2\). Scaling yields
\[
 u_\omega(x)=\omega^{1/(s-1)}W_s(\sqrt\omega\,x),
 \qquad
 M(\omega)=Q(W_s)\,\omega^{\frac{2}{s-1}-\frac n2}.
\]
Thus the mass increases for \(s<q_c:=1+4/n\), decreases
for \(s>q_c\), and is constant at \(Q(W_{q_c})\) for
\(s=q_c\). The critical profile also marks a sharp dynamical
threshold. Dodson proved global well-posedness and scattering for
the focusing mass-critical pure-power equation for all initial data
of strictly smaller mass, while the standing wave at the threshold
does not scatter \cite{Dodson-2015}.

\paragraph{The normalized problem.}
We study the normalized problem
\begin{equation}\label{eq:main}
 -\Delta u+\omega u=f(u),\qquad Q(u)=c,
\end{equation}
with \(f(t)=t^q-t^p\) for \(t>0\), \(1<q<p\), and odd
extension, as well as separated mixtures of focusing and
defocusing powers. A normalized solution has prescribed mass
\(c\), with frequency \(\omega\) determined by the equation.
A normalized energy minimizer attains
\(m(c)=\inf_{Q(u)=c}E(u)\) in the energy space, which is
\(H^1\) in the Sobolev-subcritical case and
\(X_p=H^1\cap L^{p+1}\) when required by the defocusing term.
The competing powers remove the scaling that fixes the sign
of \(M'\) in the pure-power problem. In the three-dimensional
cubic--quintic case, Killip, Oh, Pocovnicu, and Vi\c{s}an
conjectured that the mass has a single minimum
\cite{Killip-Oh-Pocovnicu-Visan}.

\paragraph{Fixed-frequency theory.}
For the double-power nonlinearity, the ordering $1<q<p$ is essential:
\[
 G(t):=\frac{2F(t)}{t^2}
 =\frac{2t^{q-1}}{q+1}-\frac{2t^{p-1}}{p+1},\qquad t>0.
\]
Thus $G(0+)=0$, $G>0$ near zero, and $G(t)\to-\infty$ as $t\to\infty$; in particular, $0<\omega_*=\max_{t>0}G(t)<\infty$.
If $q>p>1$, the lower power is defocusing and the higher power focusing, so $G(t)\to+\infty$ as $t\to\infty$. The finite upper-frequency threshold mechanism no longer applies. If $p=q$, the equation is linear and has no nonzero $H^1(\mathbb R^n)$ solution. Neither case is covered by the double-power results below.

The threshold can be computed explicitly. Indeed,
\[
 G'(t)=2t^{q-2}\left(\frac{q-1}{q+1}
 -\frac{p-1}{p+1}t^{p-q}\right),
 \qquad
 t_* =\left(\frac{(q-1)(p+1)}{(q+1)(p-1)}\right)^{1/(p-q)}.
\]
The unique maximizer is $t_*$, and hence
\[
 \boxed{\omega_*=G(t_*)=
 \frac{2(p-q)}{(q+1)(p-1)}t_*^{q-1}.}
\]
To see why the endpoint is excluded, let $u$ be a finite-energy
stationary profile and suppose $\omega\ge\omega_*$. Then
\[
 F_\omega(t)=\tfrac12 t^2(G(|t|)-\omega)\le0\quad(t\ne0),
 \qquad F_\omega(0)=0.
\]
The Pohozaev identity gives
\[
 \frac{n-2}{2}\|\nabla u\|_2^2=n\int_{\mathbb R^n}F_\omega(u)\,dx.
\]
For $n\ge3$ this forces $u=0$. For $n=2$ it gives
$F_\omega(u)=0$ almost everywhere. At equality $\omega=\omega_*$
the zero set is $\{0,\pm t_*\}$; an $H^1$ function taking only
these values is constant almost everywhere and hence zero by
square integrability. For $\omega>\omega_*$ the zero set is $\{0\}$.
In dimension one, a positive localized profile attains a maximum $a>0$;
the first integral gives
\[
 \tfrac12(u')^2+F_\omega(u)=0,\qquad F_\omega(a)=0.
\]
This is impossible for $\omega>\omega_*$; at equality $a=t_*$ and
$F'_{\omega_*}(t_*)=0$, so ODE uniqueness forces the nonlocalized
constant profile. Conversely, for $0<\omega<\omega_*$,
\[
 F_\omega(t_*)=\tfrac12t_*^2(\omega_* -\omega)>0.
\]
For $n\ge2$, the fixed-frequency existence and nondegeneracy theorem
of Lewin and Rota Nodari \cite[Theorem~2]{Lewin-Nodari-2020} gives
\[
 \{\omega>0:\text{a positive finite-energy profile exists}\}=(0,\omega_*).
\]
\[
 \ker L_+=\operatorname{span}\{\partial_{x_j}u_\omega:1\le j\le n\},
 \quad L_+=-\Delta+\omega-f'(u_\omega).
\]
In dimension one existence on the same interval follows by quadrature:
the first positive zero $a$ of $F_\omega$ is simple, and the decreasing
half-profile is defined by
\[
 x=\int_{u(x)}^a\frac{dt}{\sqrt{-2F_\omega(t)}},\qquad x\ge0.
\]
The integral is finite at $a$ and diverges logarithmically at zero,
giving an even exponentially decaying profile. Thus $\omega_*$ is the
supremum of admissible positive frequencies, not an attained maximum.
The positive profile is unique up to translation and strictly radially decreasing.
Their endpoint results include
\[
 M(\omega)\to\infty,\qquad M'(\omega)>0\quad(\omega\uparrow\omega_*)
\]
\cite[Theorems~3 and~4]{Lewin-Nodari-2020}. The conjectures concern the interior slope and constrained uniqueness.

\paragraph{Minima of the mass curve versus energy minimizers.}
A global minimum of the mass curve is a frequency $\omega_{\rm m}\in(0,\omega_*)$ such that
\[
 c_{\rm m}:=M(\omega_{\rm m})=\inf_{0<\omega<\omega_*}M(\omega).
\]
A local minimum satisfies $M(\omega_{\rm m})\le M(\omega)$ for all $\omega$ in a neighborhood of $\omega_{\rm m}$. An interior critical point satisfies $M'(\omega_{\rm m})=0$; it is a nondegenerate local minimum if additionally $M''(\omega_{\rm m})>0$.
In contrast, with $X$ denoting the energy space specified above, a constrained energy minimizer satisfies
\[
 S_c=\{v\in X:Q(v)=c\},\qquad
 u_c\in S_c,\qquad E(u_c)=m(c)=\inf_{v\in S_c}E(v).
\]
The condition $M'(\omega_{\rm m})=0$ alone does not imply $E(u_{\omega_{\rm m}})=m(c_{\rm m})$.
If the mass curve satisfies
\[
 M'<0\ \text{on }(0,\omega_{\rm m}),\qquad
 M'>0\ \text{on }(\omega_{\rm m},\omega_*),\qquad
 M(0+)=M(\omega_* -)=+\infty,
\]
then fixed-frequency uniqueness gives the exact multiplicity
\[
 \mathcal N(c)=\begin{cases}
 0,&0<c<c_{\rm m},\\
 1,&c=c_{\rm m},\\
 2,&c>c_{\rm m}.
 \end{cases}
\]
Thus uniqueness of the minimum together with strict monotonicity on either side determines the number of positive normalized solutions, not necessarily the number of constrained energy minimizers.

\paragraph{Conjectures 1 and 2 on the mass curve.}
Conjecture~1 says that \(M'\) has at most one zero in
\((0,\omega_*)\). Conjecture~2 specifies when there should be
no zero and when there should be exactly one. In its
one-zero alternative, \(M'<0\) before the zero and \(M'>0\)
after it. With \(q_c=1+4/n\) and
\(q_{\rm S}=1+4/(n-2)\) for \(n\ge3\), its three predictions
and their status are as follows \cite[Conjectures~1 and~2]{Lewin-Nodari-2020}.

\begin{enumerate}
\item \textbf{At and below \(q_c\): proved in all dimensions \(n\ge2\).}
The prediction is \(M'>0\) throughout \((0,\omega_*)\) for
every \(p>q\). We prove it in dimension two and in dimensions
\(n\ge4\) (Corollary~\ref{thm planar LN} and
Theorem~\ref{thm LN higher}). Luo proved the
three-dimensional case \cite[Theorem~2.1]{Luo-double-three}.

\item \textbf{The one-minimum prediction: proved near \(q_c\).}
The conjecture predicts exactly one zero of \(M'\) when
\(2\le n\le6\) and \(q>q_c\), or when \(n\ge7\) and
\(q_c<q\le q_{\rm S}\). We prove a unique nondegenerate
minimum in every \(n\ge2\) for \(q>q_c\) sufficiently close
to \(q_c\), uniformly for \(q<p\le P\) with any fixed
\(P>q_c\). For unbounded \(p\), we prove the same result on
the range \(0<q-q_c\le a_n e^{-K_n p}\)
(Theorem~\ref{thm uniform double fold},
Corollary~\ref{cor LN higher uniform}, and
Theorem~\ref{thm exponential single minimum wedge}).
The general one-minimum classification outside these ranges
remains open.

\item \textbf{The finite transition for \(n\ge7\) and \(q>q_{\rm S}\):
false on a strip.}
The conjecture predicts a finite \(p_c(n,q)>q\) with
exactly one zero of \(M'\) for \(q<p<p_c(n,q)\) and
\(M'>0\) everywhere for \(p>p_c(n,q)\). The statement
leaves \(p=p_c(n,q)\) unspecified. We prove that, for
\(q_{\rm S}<q<q_{\rm S}+\varepsilon_n\), the initial slope
satisfies \(M'(0+)<0\) for \emph{every} \(p>q\)
(Theorem~\ref{thm no finite transition near qs}).
Thus there is an interior global minimum for every \(p>q\),
and no finite \(p_c(n,q)\) can give the predicted transition
in that strip. Whether the minimum there is always unique,
and whether a transition occurs farther above \(q_{\rm S}\),
remain open.
\end{enumerate}

These results verify Conjecture~1 in the strict-monotonicity and
near-critical one-minimum ranges of items~1 and~2. In the strip
of item~3, the refutation concerns the predicted absence of
critical points for large \(p\). Conjecture~1 there still asks
whether the minimum is the only critical point.

\paragraph{Conjecture 3 on energy minimizers.}
Let \(c_{\rm g}\) be the infimum of the positive masses at
which \(m(c)\) is attained. Lewin and Rota Nodari established
attainment for \(c\ge c_{\rm g}\) with \(c>0\) when
\(q\ne q_c\), and for \(c>c_{\rm g}\) when \(q=q_c\).
They proved uniqueness of the positive centered minimizer
in certain mass ranges and conjectured uniqueness at
\emph{every} mass in this attainment range
\cite[Theorems~6 and~7 and Conjecture~3]{Lewin-Nodari-2020}.
For real profiles this is uniqueness up to translation and
sign. We prove it for \(q\le q_c\) wherever the infimum is
attained, using fixed-frequency uniqueness and strict mass
monotonicity. We also prove it in the near-critical
supercritical regime of Theorem~\ref{thm mixture LN fold},
including at \(c=c_{\rm g}\). The general supercritical case
remains open. The result in item~3 refutes a slope prediction
of Conjecture~2 and leaves this minimizer-uniqueness question
open in the strip.

\paragraph{Strict monotonicity up to the mass-critical exponent.}
Theorems on strict monotonicity give
\[
 \mathcal N(c)=
 \begin{cases}
 1,&q<q_c,\\
 1,&q=q_c,\ c>Q(W_{q_c}),\\
 0,&q=q_c,\ 0<c\le Q(W_{q_c}).
 \end{cases}
\]
The proof combines a local Pohozaev identity with a radial square completion that compensates for the inverse-square term in higher dimensions. Compact continuation extends the argument to separated mixtures with all focusing powers at most $q_c$, including Sobolev-supercritical defocusing powers (Theorem~\ref{thm LN mixtures low dim}).

\paragraph{A unique nondegenerate minimum and two normalized solutions.}
Just above \(q_c\), Theorem~\ref{thm mixture LN fold} proves
that the mass has exactly one critical frequency, a
nondegenerate global minimum, for a focusing power and a fixed
compact mixture of higher defocusing powers in every dimension
\(n\ge2\). For two powers this extends the three-dimensional
near-critical result of Luo \cite[Theorem~3.1]{Luo-double-three}.
A low-frequency expansion constructs the minimum. Weighted
estimates on the radial quadratic form exclude further critical
points on the rest of the branch. The estimates remain uniform as
the two powers coalesce, including for the limiting logarithmic
equation (Theorem~\ref{thm uniform double fold} and
Corollary~\ref{cor LN higher uniform}). For unbounded \(p\),
Theorem~\ref{thm exponential single minimum wedge} proves the
same conclusion throughout \(0<q-q_c\le a_n e^{-K_np}\) and
locates the minimizing frequency in a joint limit with
\(p\to\infty\).

In the regime of Theorem~\ref{thm mixture LN fold}, the thresholds satisfy
\[
 0<c_{\rm m}<c_{\rm g},\qquad
 \mathcal N(c)=2\quad(c>c_{\rm m}).
\]
For $c\in(c_{\rm m},c_{\rm g})$ neither profile attains $m(c)$; for $c\ge c_{\rm g}$ the constrained minimizer is unique up to translation and sign. This proves Conjecture~3 in the stated double-power regime \cite{Lewin-Nodari-2020}. Theorem~\ref{thm mixture LN fold} also gives the leading threshold gap.

For Sobolev-subcritical mixtures in dimensions two and three,
the higher-frequency solution is orbitally stable even for
\(c_{\rm m}<c<c_{\rm g}\), where there is no energy minimizer.
At \(c=c_{\rm m}\), the wave is orbitally unstable despite
having purely imaginary linearized spectrum
(Theorem~\ref{thm mixture fold dynamics}). The radial
linearization has a Jordan chain of length four at zero.
On the lower-frequency branch the real unstable eigenvalue
emerges at order \((c-c_{\rm m})^{1/4}\). These results describe
the dynamics at the turning point, precisely where the ordinary
slope criterion becomes inconclusive.

\paragraph{Failure of the predicted high-dimensional transition.}
Theorem~\ref{thm no finite transition near qs} establishes
\[
 n\ge7,\quad q_{\rm S}<q<q_{\rm S}+\varepsilon_n,\quad p>q
 \quad\Longrightarrow\quad M'(0+)<0.
\]
Together with the upper endpoint behavior, this gives an interior global minimum for every $p>q$, excluding the predicted finite transition in this strip. The proof uses the peak-normalized Sobolev-bubble limit as $p\to\infty$ to construct a negative mass-tangent direction away from the origin. Theorem~\ref{thm uniform positive frequency near qs} extends the negative slope to a fixed fraction of the frequency interval, uniformly in $p>q$ on both sides of $q_{\rm S}$.

\paragraph{Bounds on the remaining critical frequencies.}
An exact projected formula for \(M'\) yields a strict
turning-point constraint in every dimension \(n\ge2\)
(Theorem~\ref{thm all dim slope criterion}). For
\(n\ge3\) and \(q_c<q<q_{\rm S}\), explicit lower and upper
bounds confine every critical frequency to an interior interval
(Theorems~\ref{thm explicit lower general} and
\ref{thm explicit upper general}). The count is finite and can
change along an exponent path only through an interior degeneracy
\(M'=M''=0\) (Corollary~\ref{cor critical points continuation}).
In dimensions \(n\ge4\), the uniform negative slope near zero
extends this conclusion through \(q_{\rm S}\).
Theorem~\ref{thm analytic cubic intervals} gives sharper
bounds for the three-dimensional cubic--quintic equation.
For \(q_c<q<\min\{5,2^\ast-1\}\),
Theorem~\ref{thm full log transfer} extends the analysis of
coalescing powers beyond the near-critical range. The
logarithmic limit determines the exact solution count at
every regular mass after rescaling, and all nondegenerate
turning points persist when the logarithmic branch has
only nondegenerate critical points.

The zero-frequency projection gives an exact sign criterion
in dimensions \(n\ge7\). When the initial slope changes sign
in dimensions seven and eight, Theorem~\ref{thm endpoint turn asymptotics}
locates the local minimum that emerges from zero frequency.

Appendices~\ref{app near critical refinements} and
\ref{app spectral refinements} give finer threshold and spectral
asymptotics and additional slope tests.
Appendix~\ref{sec line double power} treats the one-dimensional
problem, and Appendix~\ref{app large mass} describes the large-mass
energy and the shape of near-minimizers.
}

\section{Notation and variational setting}\label{sec. setting}

We write \(2^\ast=2n/(n-2)\) for \(n\ge3\) and
\(2^\ast=\infty\) for \(n=1,2\).
The mass-critical exponent of \(f\) is \(q_c=1+4/n\), and
the corresponding exponent of \(F\) is \(r_c=q_c+1\).
We put \(\kappa=q_c-1=4/n\). For a pure power
\(1<s<2^\ast-1\), \(W_s\) denotes the positive radial
\(H^1\) solution of \(-\Delta W_s+W_s=W_s^s\), centered at
the origin. {\color{black}We use the classical uniqueness
and radial nondegeneracy of this profile
\cite{Kwong,Weinstein-Modulational}.} We use \(c_{\mathrm{ref}}=Q(W_{q_c})\) for the
reference mass of this unit-coefficient critical profile.
For a critical focusing coefficient \(b>0\) we use
\[
 W_b^{\mathrm{crit}}=b^{-1/(q_c-1)}W_{q_c},\qquad
 T_b(v)=\tfrac12\|\nabla v\|_2^2
                    -\frac{b}{r_c}\|v\|_{r_c}^{r_c}.
\]
Thus 
\[
 Q(W_b^{\mathrm{crit}})=b^{-n/2}c_{\mathrm{ref}}.
\]

{\color{black}In the double-power equation \(p\) is
the higher, defocusing exponent. Exponents in the measures
describe powers of \(f\) in the profile equations and powers
of \(F\) in Theorem~\ref{thm higher competing}. We write
\(\delta_s\) for the unit point mass at exponent \(s\).}

We use $u_c$ for a centered positive minimizer and $u_\omega$ for a centered positive profile. In dimension one, radial means even. The threshold notation is
\[
 c_{\rm m}=\min_{0<\omega<\omega_*}M(\omega),\qquad
 c_{\rm g}=\inf\{c>0:m(c)\text{ is attained}\},
\]
where $c_{\rm m}$ is used in the one-minimum regimes. The subscripts ${\rm m}$ and ${\rm g}$ on frequencies refer to profiles at these thresholds. Attainment at $c_{\rm g}$ is specified in the individual theorems. At a nondegenerate turning point, $M'=0$ and $M''\ne0$; on a locally invertible branch, $\omega'(c)=1/M'(\omega(c))$.

We use \(\langle\cdot,\cdot\rangle\) for the real \(L^2\)
pairing or its extension by duality. The real linearization
at a positive profile is \(L_+=-\Delta+\omega-f'(u)\).
Its radial restriction is also written \(L\). The radial
mass tangent space consists of radial real \(H^1\) functions
\(h\) with \(\langle u,h\rangle=0\), and its constrained
second variation is \(\langle Lh,h\rangle\).
For the complex Schr\"odinger flow we extend \(f\) by
\(f(\psi)=f(|\psi|)\psi/|\psi|\) for \(\psi\ne0\) and by
zero at the origin, and use \(\int F(|\psi|)\) in the energy.
The imaginary linearization at \(u\) is
\(L_-=-\Delta+\omega-f(u)/u\).
The orbit of \(u\) is \(\{e^{i\theta}u(\cdot-y):
\theta\in\mathbb R,\ y\in\mathbb R^n\}\); for a unique
positive minimizer \(u_c\) we denote it by \(\mathcal O_c\)
and write \(d_c(v)=\inf_{w\in\mathcal O_c}\|v-w\|_{H^1}\).
Orbital stability means that data sufficiently close to the
orbit in \(H^1\) generate a global solution that stays arbitrarily
close to it in \(H^1\) for all time.

Two identities used throughout follow by testing the stationary
equation with \(u\) and differentiating the energy under the
mass-preserving dilation \(u_\tau(x)=\tau^{n/2}u(\tau x)\),
respectively:
\[
 \|\nabla u\|_2^2+2\omega Q(u)=\int u f(u),\qquad
 \|\nabla u\|_2^2=\frac n2\int\bigl(u f(u)-2F(u)\bigr).
\]
The second is the mass-preserving Pohozaev identity. In
particular, at a stationary profile
\(E(u)+\omega Q(u)=\|\nabla u\|_2^2/n\).
{\color{black}For a differentiable branch of profiles
\(u_\omega\), the Euler--Lagrange equation gives
\[
 \frac{d}{d\omega}E(u_\omega)=-\omega M'(\omega).
\]
On a minimizing branch parametrized by mass, the same identity
gives \(m'(c)=-\omega(c)\).}

\section{Attainment and strict mass monotonicity}
\label{sec higher competing}
\subsection{Attainment of the constrained infimum}

Coercivity and spatial stretching locate the mass threshold
for attainment for separated mixtures in every \(n\ge2\).
The first positive stationary state can occur at a smaller mass.

\begin{theorem}[Threshold and endpoint selection]\label{thm higher competing}
Let \(n\ge2\), \(r_c=2+4/n\), and
\[
 F(t)=\int\frac{|t|^r}{r}\,d\mu_+(r)
     -\int\frac{|t|^r}{r}\,d\mu_-(r).
\]
Here \(\mu_\pm\) are nonzero finite positive measures supported
in \([r_0,r_1]\) and \([r_2,r_3]\), respectively, with
\(2<r_0\le r_1<r_2\le r_3<\infty\) and \(r_1<2^\ast\).
Use \(Q(u)=\tfrac12\|u\|_2^2\) and minimize over \(H^1\)
functions with finite defocusing integral.

\begin{itemizeminus}
\item If \(\mu_+((2,r_c))>0\), then \(m(c)<0\)
and the infimum is attained at every \(c>0\).
\item If \(\mu_+=b\,\delta_{r_c}\), put
\(c_{\rm g}=b^{-n/2}Q(W)\), where
\(-\Delta W+W=W^{1+4/n}\).
Then \(m(c)=0\) and is unattained for \(0<c\le c_{\rm g}\).
For \(c>c_{\rm g}\), \(m(c)<0\) and is attained.
\item If \(r_0>r_c\), there is \(0<c_{\rm g}<\infty\)
such that \(m(c)=0\) and is unattained below \(c_{\rm g}\),
\(m(c_{\rm g})=0\) is attained, and \(m(c)<0\) is attained
above \(c_{\rm g}\). The threshold is given by the
attained variational formula
\[
 c_{\rm g}=\inf_{\int F(u)>0}Q(u)
 \left(\frac{\|\nabla u\|_2^2}{2\int F(u)}\right)^{n/2}.
\]
If \(T_*\) is the largest squared gradient norm among
minimizers at \(c_{\rm g}\), then
\[
 m'_-(c_{\rm g})=0,\qquad m'_+(c_{\rm g})=-\frac{T_*}{n c_{\rm g}}<0.
\]
Centered nonnegative radially decreasing minimizers at
masses decreasing to \(c_{\rm g}\) are precompact in \(H^1\).
Every limit has squared gradient norm \(T_*\).
{\color{black}Equivalently, the limiting profiles have
the largest frequency among minimizers at \(c_{\rm g}\), and
\(m'_+(c_{\rm g})\) is the negative of that frequency.}
\end{itemizeminus}
\end{theorem}

\begin{proof}
Write $T(u)=\|\nabla u\|_2^2$ and
$P_\pm(u)=\int\!\int |u(x)|^r/r\,dx\,d\mu_\pm(r)$.
Separation of the powers gives $F(t)>0$ near zero for $t\ne0$
and $F(t)\le Ct^2$ globally. Hence
\[
 E(u)\ge \tfrac12 T(u)-2Cc,\qquad m(c)\le0,
\]
where the latter follows by spreading a smooth trial.

\emph{Compactness at negative levels.}
Rearrange a minimizing sequence into nonnegative radial decreasing
functions $u_j\rightharpoonup v$ in $H^1$. Local compactness at
$r_0,r_1<2^\ast$ and the radial bound give
\[
 u_j(r)^2\le Cc r^{-n},\qquad
 \sup_j\int_{|x|>R}|u_j|^r\le C R^{-n(r_0-2)/2}
 \quad(r_0\le r\le r_1,\ R\ge1).
\]
Thus $P_+(u_j)\to P_+(v)$, while $P_-$ is lower semicontinuous
by Fatou. If $m(c)<0$, then $E(v)\le m(c)<0$ and $d=Q(v)>0$.
For $v_s(x)=v(x/s^{1/n})$,
\[
 Q(v_s)=sd,\qquad E(v_s)=sE(v)+\tfrac12(s^{1-2/n}-s)T(v).
\]
If $d<c$, taking $s=c/d>1$ yields $E(v_s)<m(c)$.
Therefore $d=c$ and the infimum is attained.

\emph{Subcritical and critical focusing powers.}
For $u_t(x)=t^{n/2}u(tx)$, put $a(r)=n(r-2)/2$. Then
\[
 E(u_t)=\tfrac12 t^2T(u)
 -\int \frac{t^{a(r)}}r\|u\|_r^r\,d\mu_+(r)
 +\int \frac{t^{a(r)}}r\|u\|_r^r\,d\mu_-(r).
\]
If $\mu_+((2,r_c))>0$, a compact subset of these exponents
has positive measure and $a(r)<2$, uniformly there.
Its contribution dominates the kinetic and defocusing terms as $t\downarrow0$.
For $\mu_+=b\delta_{r_c}$, the sharp inequality
\cite{rev:WeinsteinSharp} gives
\[
 E(u)\ge \tfrac12[1-(c/c_{\rm g})^{2/n}]T(u)+P_-(u).
\]
This excludes attainment for $c\le c_{\rm g}$.
For $c>c_{\rm g}$, an amplitude-rescaled critical optimizer
makes the coefficient of $t^2$ negative, whereas $P_-(u_t)=o(t^2)$.

\emph{Supercritical focusing powers.}
For $r_0>r_c$, the Gagliardo--Nirenberg inequality gives, uniformly
for bounded masses,
\[
 P_+(u)=o(T(u))\quad(T(u)\to0).
\]
Since $E(u)\le0$ implies $T(u)\le4Cc$, small masses admit no
nonzero trial of nonpositive energy. A low-amplitude smooth trial
with $\int F(u)>0$ has negative energy after a sufficiently large
spatial stretch. The stretch identity shows that the negative levels
form an upper interval and that the zero-energy stretch satisfies
\[
 s=\left(\frac{T(u)}{2\int F(u)}\right)^{n/2}.
\]
This yields the threshold formula. Continuity of the stretch excludes
negative energy at $c_{\rm g}$ and zero-energy attainment below it.

\emph{Endpoint compactness.}
For centered decreasing minimizers at $c_j\downarrow c_{\rm g}$,
coercivity and the small-gradient estimate imply
\[
 0<\inf_j T(u_j)\le\sup_j T(u_j)<\infty,
 \qquad P_+(u_j)\ge\tfrac12 T(u_j).
\]
The preceding compactness gives a nonzero limit $v$ with
$E(v)\le0$ and $Q(v)\le c_{\rm g}$. Strict inequality in the mass
would, by stretching, give negative energy at $c_{\rm g}$. Hence
\[
 Q(v)=c_{\rm g},\qquad E(v)=0,\qquad
 \tfrac12 T(u_j)+P_-(u_j)\longrightarrow
 \tfrac12 T(v)+P_-(v).
\]
Here the last limit follows from $P_+(u_j)\to P_+(v)$ and
$E(u_j)\to0$ by lower semicontinuity. Separate lower semicontinuity
then gives $T(u_j)\to T(v)$ and strong $H^1$ convergence.
The same argument at fixed mass $c_{\rm g}$ proves attainment of $T_*$.
Rearrangement preserves the gradient norm of minimizers, since otherwise
it would strictly lower their energy.

To compute the right slope, stretch a threshold minimizer
with squared gradient norm \(T_*\) up to mass \(c>c_{\rm g}\).
The energy bound gives
\[
 \limsup_{c\downarrow c_{\rm g}}\frac{m(c)}{c-c_{\rm g}}
 \le -\frac{T_*}{n c_{\rm g}}.
\]
Conversely, stretch a minimizer at \(c>c_{\rm g}\) back
to \(c_{\rm g}\). With \(s=c_{\rm g}/c\) and
\(T_c=\|\nabla u_c\|_2^2\), this gives
\[
 0\le s\,m(c)+\tfrac12(s^{1-2/n}-s)T_c,
 \qquad s=c_{\rm g}/c.
\]
The preceding compactness gives \(\limsup T_c\le T_*\),
proving the matching lower bound on the slope. In particular,
\[
 m'_+(c_{\rm g})=\lim_{c\downarrow c_{\rm g}}\frac{m(c)}{c-c_{\rm g}}
 =-\frac{T_*}{n c_{\rm g}}.
\]
Equality forces the squared gradient norm of every
subsequential limit to equal \(T_*\).
{\color{black}Every minimizer with \(E\le0\) is
bounded. Choose \(T\) so that \(F\) is strictly decreasing
on \([T,\infty)\). If truncation to \([-T,T]\) lowers its
mass, it lowers its energy strictly. Restoring the mass by
spatial stretching then lowers this negative energy further,
contradicting minimality. Compactly supported variations,
with a fixed smooth correction for the mass, give the
Euler--Lagrange equation for the bounded minimizer.
In particular at \(c_{\rm g}\), \(E=0\) and Pohozaev gives
\(\omega=\|\nabla u\|_2^2/(n c_{\rm g})\).}
\end{proof}

We now turn from attainment of the minimum energy to the full
positive stationary branch. The distinction matters in the
supercritical regime, where stationary states can exist at masses
below the attainment threshold.

\subsection{The radial form and mass monotonicity}
\label{sec radial mixtures}

We use a common radial form for the monotonicity theorem and
for the supercritical turning point. The form is obtained from
the mass-tangent perturbation by an integral change of variables,
as in Luo's three-dimensional calculation \cite{Luo-double-three}.

\begin{lemma}[Radial mass-tangent form]\label{lem radial mass tangent}
Let \(u\) be a positive centered radial profile in dimension \(n\ge2\)
with \(f(u)=u\,a(u)\) and \(\omega>0\). For a smooth compactly
supported radial \(h\) with \(\langle u,h\rangle=0\), put
\[
 \begin{gathered}
 w=r^{n-1}u^2,\quad y=-u'/u,\quad B(t)=4a(t)-nt a'(t),\\
 \eta(r)=\frac{2}{r w(r)}\int_0^r w(s)\frac{h(s)}{u(s)}\,ds.
 \end{gathered}
\]
Then, writing \(|\mathbb S^{n-1}|\) for the unit sphere area,
\begin{equation}\label{eq radial mass tangent}
 \frac{\langle Lh,h\rangle}{|\mathbb S^{n-1}|}
 =\int_0^\infty w\left[
   \frac{r^2}{4}(\eta'')^2+K(\eta')^2
   -\frac r4(B(u))'\eta^2\right]\,dr,
\end{equation}
where \(K=(n+1)/4+ry+\tfrac32r^2y'-\tfrac14r^2u a'(u)\).
A prime on a radial quantity denotes its radial derivative.
\end{lemma}

\begin{proof}
Set \(D=nu/2+ru'\), \(d=D/u\), \(b=r/2\), and \(g=h/u\).
Then \(g=d\eta+b\eta'\), \((wb)'=wd\), and
\(LD/u=B(u)/2-2\omega\).
The ground-state transform gives
\(\langle Lh,h\rangle/|\mathbb S^{n-1}|
=\int w[(g')^2-u a'(u)g^2]\,dr\).
To expand, write \(g=d\eta+b\eta'\) and integrate the terms
involving \(d'\eta\). Using the formula for \(LD/u\) gives
the integral of
\[
 w\left[((d+\tfrac12)\eta'+b\eta'')^2
 -(2bd'+u a'(u)b^2)(\eta')^2
 -\tfrac r4(B(u))'\eta^2\right].
\]
Integration of the mixed \(\eta'\eta''\) term gives
\eqref{eq radial mass tangent}. The boundary terms vanish since
\(\eta\) vanishes beyond the support of \(h\) and is \(O(1)\)
at zero with \(\eta'=O(r)\).
\end{proof}

We will use two consequences of the radial formulation.
Smooth compactly supported radial mass-tangent functions are dense
in the \(H^1\) tangent space, by correcting ordinary approximants
with a fixed compactly supported test function having nonzero
pairing with \(u\). On compact radial intervals away from zero
their transforms converge in \(H^1\), by the defining integral
and \(h/u=(n/2-ry)\eta+(r/2)\eta'\).
Thus nonnegative weighted lower bounds for the right side of
\eqref{eq radial mass tangent} pass to every radial tangent vector
by first restricting to compact intervals.

For a strictly decreasing profile, the radial form has a negative
direction, obtained from \(u'\) by differentiating the equation:
\(Lu'=-(n-1)u'/r^2\) in the radial sector. If the form is strictly
positive on the radial tangent space, there is no radial kernel.
A kernel vector in the tangent space would contradict strict
positivity. A kernel vector outside it could be added to the
negative direction to make it tangent without changing the
negative form value. Since the essential spectrum starts at
\(\omega>0\), \(L\) is radially invertible. The vector \(L^{-1}u\)
cannot be tangent, and the decomposition into its span and the
tangent space is form-orthogonal. The negative direction therefore
forces \(\langle u,L^{-1}u\rangle<0\). Differentiation of the
profile equation gives 
\[
 M'=-\langle u,L^{-1}u\rangle>0.
\]

\begingroup\color{black}
\begin{lemma}[Pohozaev estimate for separated powers]
\label{lem separated pohozaev}
Let \(n\ge2\) and let \(u\) be a positive decaying profile of
a separated mixture with focusing and defocusing measures
\(\mu_+\) and \(\mu_-\) supported in compact intervals
\([q_0,q_1]\) and \([p_0,p_1]\), with \(1<q_0\le q_1<p_0\).
Assume \(q_1<2^\ast-1\) or that the focusing measure is a single
atom at \(q_1\). Let \(G(t)=2F(t)/t^2\), \(0<\omega<\omega_*=\max_{t>0}G(t)\),
\(b=ry\), and
\[
 A_s=\frac n{s+1}-\frac{n-2}{2},\qquad
 S(t)=\int A_qt^{q-1}\,d\mu_+(q)-\int A_pt^{p-1}\,d\mu_-(p).
\]
The local Pohozaev function
\[
 \Pi=r^n\left(\tfrac12(u')^2+F(u)-\tfrac12\omega u^2\right)
       +\tfrac{n-2}{2}r^{n-1}u u'
\]
is positive for \(r>0\). With \(x=\log r\), a dot denoting
\(d/dx\), \(X=\dot\eta\), \(\mathcal W=w/r\) and \(T=n-2-2b\),
the derivative terms of \eqref{eq radial mass tangent} equal
\[
 \int_{\mathbb R}\mathcal W
 \left[\tfrac14(\dot X+\tfrac12 TX)^2+K_\# X^2\right]dx,
 \qquad
 K_\#=\frac{(n+2-2b)^2}{16}
          +\frac54\dot b-\frac14r^2u a'(u).
\]
If \(q_1<4\), then \(K_\#>0\) and \(K_\#\ge(n+2-2b)^2/16\).
\end{lemma}

\begin{proof}
The equation gives \(\Pi'=r^{n-1}u^2(S(u)-\omega)\).
By separation of the powers, both \(G\) and \(a\) have
a unique maximum, and \(G'(t)=2(a(t)-G(t))/t\).
Let \(t_G\) maximize \(G\) and let \(\beta\) be the larger
root of \(a(t)=\omega\). Since
\(a(t_G)=G(t_G)=\omega_*>\omega\), one has
\(t_G<\beta\). Also \(u(0)<\beta\) by the origin
equation and strict decrease. The identity
\[
 S(t)=a(t)+\tfrac n2(G(t)-a(t))
\]
shows \(S(t)>\omega\) on \([t_G,\beta]\):
inside this interval \(a(t)>\omega\) and \(G(t)\ge a(t)\),
and at \(\beta\) the last comparison is strict.
When \(q_1<2^\ast-1\), the coefficient \(D_s=(s+1)A_s=n-(n-2)(s+1)/2\)
is nonincreasing in \(s\), and \(D_{q_1}>0\).
Termwise differentiation therefore gives
\[
 S'(t)\ \ge\ \tfrac12 D_{q_1}G'(t)>0\qquad(0<t<t_G).
\]
Indeed the derivative of each term of \(G/2\) is multiplied
by \(D_s\) in \(S'\), with opposite signs on the two
supports. This proves the single sign change of \(S-\omega\)
when \(q_1<2^\ast-1\). In the remaining case write
\(\mu_+=b_{\rm f}\delta_q\) with \(q=q_1\ge 2^\ast-1\).
Then
\[
 t^{1-q}S(t)=b_{\rm f}A_q-\int A_p t^{p-q}\,d\mu_-(p).
\]
The first term is nonpositive and every \(A_p<0\).
The right-hand side is strictly increasing; wherever
\(S(t)>0\), the function \(S\) is strictly increasing as well.
Together with \(S(0+)=0\) and \(S(\beta)>\omega\), this yields
exactly one sign change of \(S-\omega\) on \((0,\beta)\),
from negative to positive. Along the decreasing profile \(\Pi'\) therefore
switches sign only from positive to negative. The vanishing
of \(\Pi\) at both endpoints forces strict positivity inside.

The Riccati equation gives
\[
 \dot b=r^2(a(u)-G(u))+\frac{2\Pi}{r^{n-2}u^2}.
\]
Where \(a'(u)\ge0\), separation of the powers gives
\[
 a(u)-G(u)=u^{-2}\int_0^u t^2a'(t)\,dt
             \ge \frac{u a'(u)}{q_1+1},
\]
because focusing denominators \(q+1\) are at most
\(q_1+1\) and defocusing denominators \(p+1\) are larger.
Thus \(\dot b>0\) there. Where \(a'(u)\le0\), this sign
holds at all smaller radii because \(a'\) has only one
sign change. One has \(y'(0)=(a(u(0))-\omega)/n>0\).
A first zero of \(y'\) in this region would satisfy
\(y''=(n-1)y/r^2+a'(u)u'>0\), a contradiction.
Hence \(\dot b=b+r^2y'>0\) also there.

The original square in logarithmic coordinates is
\((\dot X-X)^2/4\). Completing it with \(\dot X+TX/2\)
adds \((1+T)/4+T^2/16+\dot T/8\) to \(K\).
Since \(\dot T=-2\dot b\), this gives \(K_\#\).
No boundary terms survive for the compactly supported
tangent variations in Lemma~\ref{lem radial mass tangent}.
On \(a'(u)\ge0\), the estimate for \(\dot b\) gives
\(K_\#\ge(n+2-2b)^2/16+(4-q_1)\dot b/4\).
On \(a'(u)\le0\) the bound follows directly.
\end{proof}

\begin{theorem}[Mass monotonicity for separated mixtures]
\label{thm LN mixtures low dim}
Let \(n\ge2\), and let \(\mu_+,\mu_-\) be nonzero
finite positive measures supported in \([q_0,q_1]\) and
\([p_0,p_1]\), respectively, with
\[
 1<q_0\le q_1\le1+4/n,\qquad q_1<p_0\le p_1<\infty.
\]
Set
\[
 a(t)=\int t^{q-1}\,d\mu_+(q)-\int t^{p-1}\,d\mu_-(p),
 \qquad f(u)=u\,a(|u|).
\]
Write \(F(t)=\int_0^t f(s)\,ds\) and
\(\omega_*=\max_{t>0}2F(t)/t^2\).
For every \(0<\omega<\omega_*\), the positive stationary
solution is unique up to translation. Its mass satisfies
\(dQ(u_\omega)/d\omega>0\) throughout this interval.
If the focusing measure charges \(q<1+4/n\), there is
exactly one positive stationary state up to translation
at each positive mass. If the focusing measure is a pure
critical atom of weight \(b\), the same conclusion holds
exactly for \(c>b^{-n/2}Q(W)\), where
\(-\Delta W+W=W^{1+4/n}\).
\end{theorem}

\begin{proof}
By Lemma~\ref{lem separated pohozaev}, \(\dot b>0\)
and \(r^2u a'(u)\le(q_1+1)\dot b\) wherever \(a'(u)\ge0\).
For the subcritical and critical range we use a square with
\(\dot X-2X\): the derivative terms are exactly
\[
 \int_{\mathbb R}\mathcal W\left[
 \tfrac14(\dot X-2X)^2+
 \tfrac14(6\dot b-r^2u a'(u))X^2\right]dx .
\]
This follows by subtracting \((T+3)/4\) from \(K\)
when replacing \((\dot X-X)^2/4\) by
\((\dot X-2X)^2/4\). The remaining coefficient is at least
\((5-q_1)\dot b/4\) where \(a'(u)\ge0\), and at least
\(6\dot b/4\) where \(a'(u)\le0\).

Put \(\ell=\max\{0,4-n(p_0-1)\}\).
The function \(B-\ell a\) is strictly increasing:
its focusing coefficients are nonnegative, as are its
defocusing coefficients after accounting for the minus
sign. The separation makes at least one strictly positive.
The differentiated Riccati equation implies
\[
 (a(u))'\le ((y')_+)'+((n-1)/r-2y)(y')_+,
\]
Where \(y'>0\), the right-hand side equals
\((a(u))'+(n-1)y/r^2\) by the differentiated Riccati equation.
Where \(y'\le0\), the first-zero argument in
Lemma~\ref{lem separated pohozaev} gives \(a'(u)>0\).
Integrating with \(-rw\eta^2\), with the derivative of
\((y')_+\) understood weakly, and completing a square gives
\[
 -\int rw(a(u))'\eta^2\,dr
 \ge \int w(y')_+(\eta^2+2r\eta\eta')\,dr
 \ge -\int wr^2(y')_+(\eta')^2\,dr .
\]
Since \(r^2(y')_+\le\dot b\) and \(5-q_1-\ell>0\),
the derivative coefficient after absorption is positive.
The strict inequality follows from \(q_1\le q_c\le3\)
when \(\ell=0\), and from \(p_0>q_1\) when \(\ell>0\).
The term from \(B-\ell a\) contributes a strictly positive
weight on \(\eta^2\). Lemma~\ref{lem radial mass tangent}
now yields, in the radial sector,
\[
 \langle Lh,h\rangle>0\quad(h\ne0,\ \langle u,h\rangle=0),
 \qquad \ker L=\{0\},
 \qquad M'(\omega)=-\langle u,L^{-1}u\rangle>0.
\]

\emph{Fixed-frequency uniqueness by continuation.}
Interpolate the focusing and defocusing measures with atoms in their respective supports. For $s\in[0,1]$ and fixed $0<\theta<1$, set
\[
 G_s(t)=\frac{2F_s(t)}{t^2},\qquad
 \omega_*(s)=\max_{t>0}G_s(t),\qquad
 \omega_s=\theta\omega_*(s).
\]
Uniformly in $s$, $G_s(t)\to0$ as $t\downarrow0$ and $G_s(t)\to-\infty$ as $t\to\infty$, by separation of the powers. Hence $\omega_*(s)>0$ is continuous. Since $a_s$ has a unique maximum and $\omega_s<\omega_*(s)<\max a_s$, the roots of $a_s(t)=\omega_s$ are simple and continuous:
\[
 0<\alpha_s<\beta_s,\qquad
 0<c_0\le\alpha_s\le u_s(0)\le\beta_s\le C_0.
\]
Here $u_s$ is any centered positive state; the amplitude bounds follow from radial monotonicity and the equation at the origin.

\emph{Compactness.} For $s_j\to s$, the radial equation and the amplitude bounds give, after extraction,
\[
 u_{s_j}\to u\quad\text{in }C^1_{\rm loc},\qquad
 u(0)\ge c_0,\quad u\ge0,\quad u'\le0.
\]
Writing $e_s(r)=\tfrac12 u_s'(r)^2+F_s(u_s(r))-\tfrac12\omega_s u_s(r)^2$, we have
\[
 e_s'(r)=-\frac{n-1}{r}|u_s'(r)|^2,\qquad
 e_s(\infty)=0,\qquad \|u_s'\|_\infty\le C.
\]
Consequently,
\[
 0\le e_s(R)=(n-1)\int_R^\infty\frac{|u_s'|^2}{r}\,dr
 \le\frac{(n-1)\|u_s'\|_\infty u_s(R)}{R}\le\frac C R.
\]
The same bound holds for the limit. If $l=\lim_{r\to\infty}u(r)>0$, the radial equation implies $a_s(l)=\omega_s$. Taking radii with $u'\to0$ gives
\[
 F_s(l)-\tfrac12\omega_s l^2=0,\qquad l\in\{\alpha_s,\beta_s\}.
\]
But, with $H_s(t)=F_s(t)-\omega_s t^2/2$,
\[
 H_s(\alpha_s)<0< H_s(\beta_s).
\]
Indeed $H_s'=t(a_s-\omega_s)$, and $\max H_s>0$ since $\omega_s<\omega_*(s)$. Thus $l=0$. Local convergence and monotonicity imply uniform exterior smallness. Since $\inf_s\omega_s>0$, exponential comparison gives, for some $R,C,\kappa>0$,
\[
 \omega_{s_j}-a_{s_j}(u_{s_j})\ge\kappa^2\quad(r\ge R),
 \qquad u_{s_j}(r)\le Ce^{-\kappa(r-R)}.
\]
Dominated convergence and the tested equation yield
\[
 u_{s_j}\to u\text{ in }L^2\cap L^\infty,\qquad
 \|\nabla u_{s_j}\|_2^2=\int f_{s_j}(u_{s_j})u_{s_j}-\omega_{s_j}\|u_{s_j}\|_2^2
 \to\|\nabla u\|_2^2.
\]
Hence convergence is strong in $H^1$.

\emph{Continuation.} For $d>n+2$, use the implicit function theorem on
\[
 X_d=(H^2\cap W^{2,d})_{\rm rad},\qquad Y_d=(L^2\cap L^d)_{\rm rad},
 \qquad L_s:X_d\longrightarrow Y_d.
\]
Radial invertibility and elliptic estimates give an isomorphism; the nonlinear map is $C^1$ since $X_d\hookrightarrow L^\infty$. The equation and the resolvent of $-\Delta+1$ upgrade the preceding compactness to $X_d$. For a nearby continued state $v$, $\|v^-\|_\infty$ is small. Testing with its negative part gives
\[
 \|\nabla v^-\|_2^2+\omega_s\|v^-\|_2^2
 \le\tfrac12\omega_s\|v^-\|_2^2,
 \qquad v^-=0.
\]
The strong maximum principle gives $v>0$. Compactness and local uniqueness make the number of centered positive states locally constant in $s$, hence constant on $[0,1]$. At the double power it equals one by \cite[Theorem 2]{Lewin-Nodari-2020}.
Since \(\theta\) was arbitrary, fixed-frequency
uniqueness follows. Combining this with the strict slope estimate gives
\[
 M(\omega_1)=M(\omega_2)\ \Longrightarrow\ \omega_1=\omega_2
 \ \Longrightarrow\ u_{\omega_1}=u_{\omega_2}
\]
for centered positive profiles. Hence every mass in the range of $M$ has exactly one positive normalized profile modulo translations. Frequencies \(\omega\ge\omega_*\)
are excluded by Pohozaev, since
\(F(t)-\omega t^2/2\le0\) and is strictly negative
at nonzero small amplitudes. Positive finite-energy states are bounded by testing the
equation with \((u-T)_+\) for large \(T\), using the sign
of \(f(u)-\omega u\) on this set. Local elliptic estimates
with the bounded potential and \(L^2\) integrability give
uniform decay. For \(\omega<0\) the equation on the tail
contradicts positivity by the exterior Dirichlet eigenfunction
test. At \(\omega=0\), testing the equation and using
the usual Pohozaev identity gives
\[
 0=\int\!\left(\int A_q u^{q+1}\,d\mu_+
                  -\int A_p u^{p+1}\,d\mu_-\right)
       \ge A_{q_1}\|\nabla u\|_2^2>0.
\]
Here \(A_s\) is strictly decreasing and \(A_{q_1}>0\).
Thus only positive admissible frequencies occur.

Finally the positive mass slope gives uniqueness
at each prescribed mass. Existence in the stated
ranges follows from Theorem~\ref{thm higher competing}.
For a pure critical focusing atom, Pohozaev gives
\(\|\nabla u\|_2^2< (2b/r_c)\|u\|_{r_c}^{r_c}\)
at any positive state, since the defocusing integral is strictly positive and is subtracted
in the mass-preserving Pohozaev identity. The sharp critical inequality forces
\(c>b^{-n/2}Q(W)\), proving the claimed exclusion.
\end{proof}

\endgroup

{\color{black}The following double-power specialization
settles the subcritical and mass-critical cases of
\cite[Conjecture~2]{Lewin-Nodari-2020} in dimension two.}

\begin{corollary}[The planar double power]\label{thm planar LN}
Let \(n=2\), \(1<q<p\), and \(q\le3\). For
\(-\Delta u+\omega u=u^q-u^p\) the positive branch has
\(M'(\omega)>0\) at every admissible frequency. Up to translation,
there is exactly one positive state at each mass \(c>0\) for \(q<3\).
For \(q=3\) there is exactly one at \(c>Q(W)\) and none at
\(0<c\le Q(W)\), where \(-\Delta W+W=W^3\).
\end{corollary}

\begin{proof}
Apply Theorem~\ref{thm LN mixtures low dim} to the two atomic
measures. These mass thresholds use the
convention \(Q=\|\cdot\|_2^2/2\).
\end{proof}

\section{A single mass minimum near the mass-critical exponent}

\subsection{A focusing power with a defocusing mixture}

Just above the critical focusing power, the preceding
monotonicity argument still controls frequencies bounded
away from zero. The small-frequency analysis will then
locate the sole turning point. To relate the two estimates
on a single branch, we first establish fixed-frequency
uniqueness for one focusing power against a defocusing
measure.

\begin{lemma}[Fixed-frequency uniqueness for one focusing power]
\label{lem one focus frequency}
Let \(n\ge2\), \(q>1\) and let \(\nu\) be a nonzero finite
positive measure with compact support in \((q,\infty)\).
For \(f(t)=t^q-\int t^p\,d\nu(p)\) on \(t>0\), the
positive decaying branch exists exactly on
\(0<\omega<\omega_*=\max_{t>0}2F(t)/t^2\) among positive
frequencies. The solution is unique up to translation and
the centered radial linearization is invertible.
\end{lemma}

\begin{proof}
Put \(a(t)=f(t)/t\) and \(g(t)=f(t)-\omega t\).
For \(t=e^x\), write \(a(e^x)-\omega=e^{(q-1)x}H(x)\),
where
\[
 H(x)=1-\omega e^{-(q-1)x}-\int e^{(p-q)x}\,d\nu(p).
\]
The function \(H\) is strictly concave and tends to
\(-\infty\) at both ends. If \(0<\omega<\omega_*\),
the positive primitive condition implies that \(H>0\)
somewhere. Thus \(g\) has two simple positive zeros
\(\alpha<\beta\), and \(H' /H\) decreases strictly
from \(+\infty\) to \(-\infty\) between their logarithms.
On \((\alpha,\beta)\),
\(t g'(t)/g(t)=q+H'(\log t)/H(\log t)\).
On \((0,\alpha)\), \(a'(t)>0\), since the ratio
\(\int (p-1)t^{p-q}\,d\nu(p)/(q-1)\) is strictly
increasing and \(a'(\alpha)>0\). Thus
\(t g'(t)-\ell g(t)=t[t a'(t)+(1-\ell)(a(t)-\omega)]>0\)
there for every \(\ell>1\). This verifies the
hypotheses of Lewin and Rota Nodari
\cite[Theorem 1]{Lewin-Nodari-2020}. The positive
primitive condition gives existence and Pohozaev excludes
\(\omega\ge\omega_*\). The latter exclusion also holds when
\(n=2\) because the primitive is strictly negative at
small positive amplitudes.
\end{proof}

\begingroup\color{black}
\begin{theorem}[The mass minimum and the threshold for attainment]
\label{thm mixture LN fold}
Let \(n\ge2\), \(q_c=1+4/n\), and let \(\nu\)
be a nonzero finite positive measure with compact support in
\((q_c,\infty)\). Write \(p_-=\inf\operatorname{supp}\nu\).
For \(q>q_c\) sufficiently close to \(q_c\), the unique
positive frequency branch for \(f(t)=t^q-\int t^p\,d\nu(p)\)
has exactly one critical frequency \(\omega_{\rm m}\),
a nondegenerate mass minimum \(c_{\rm m}\).
The positive normalized solution count, up to translation,
is zero below \(c_{\rm m}\), one at \(c_{\rm m}\), and
two above \(c_{\rm m}\).

There is a unique minimizer up to translation and sign
at every mass \(c\ge c_{\rm g}\), where \(c_{\rm g}>c_{\rm m}\)
is the attainment threshold from
Theorem~\ref{thm higher competing}. It belongs to the
higher-frequency branch. At \(c_{\rm g}\) it is the unique
positive profile on the branch of zero energy.
Let \(\omega_{\rm g}\) be its frequency and put
\[
 b_-=\frac{p_--q_c}{q_c-1},\qquad
 c_{\mathrm{ref}}=Q(W),\qquad -\Delta W+W=W^{q_c},
\]
where \(W\) is the centered positive radial solution.
Then, as \(q\downarrow q_c\),
\[
 \frac{\omega_{\rm g}}{\omega_{\rm m}}
     \longrightarrow (1+b_-)^{1/b_-},\qquad
 c_{\rm g}-c_{\rm m}
    =\frac{n^2 c_{\mathrm{ref}}}{8}(q-q_c)
        \left(1-\frac{\log(1+b_-)}{b_-}\right)
      +o(q-q_c).
\]
These formulas hold even if \(\nu\) has no atom at \(p_-\).
\end{theorem}

\begin{proof}
Choose \(q>q_c\) close enough to \(q_c\) that
\(q<\min\{4,p_-,2^\ast-1\}\).
By Lemma~\ref{lem one focus frequency}, the positive branch
is uniquely parametrized by \(\omega\), and the radial
linearization is invertible.

\emph{Small frequencies.}
Put \(\delta=n/2-2/(q-1)>0\), \(b_p=(p-q)/(q-1)\), and
\(d\sigma_\omega(p)=\omega^{b_p}\,d\nu(p)\).
With \(u_\omega=\omega^{1/(q-1)} W_{q,\sigma_\omega}
(\sqrt\omega\,\cdot)\) the equation for \(W_{q,\sigma}\)
has unit frequency, focusing power \(q\) and defocusing
measure \(\sigma\). Apply the implicit function theorem in the weighted space
of continuous radial functions with weight
\(\phi(r)=(1+r)^{-(n-1)/2}e^{-r}\), using signed measures
on the fixed compact support with the total variation norm.
Specifically, use the equation
\[
 W=(-\Delta+1)^{-1}
       \left[W^q-\int W^p\,d\sigma(p)\right]
\]
on the open set where \(W/\phi\) is bounded above and
away from zero. As shown in the proof of
Corollary~\ref{cor LN higher uniform}, the resolvent
on sources \(O(\phi^{1+\gamma})\) is compact into the space
with norm \(\|W/\phi\|_\infty\); the pure-power linearization
is invertible there. The power-map derivatives in this open
set have the same source bounds up to order two. Indeed,
an increment divided by \(W\) is uniformly bounded by its
weighted norm, and exponent derivatives introduce only
logarithms, which are absorbed by a smaller \(\gamma>0\).
The power maps are in fact smooth on this weighted open
set by the same estimates at each fixed derivative order.
The mass has bounded derivatives through order three near
\((q_c,0)\). The positive profiles
given by this construction lie on the unique branch.
If \(W_q=W_{q,0}\) and
\(C_q=Q(W_q)\), the derivative of the rescaled mass along
a unit atom at \(p\) is
\[
 A(q,p)=\Big(\frac{1}{q-1}-\frac{n}{2(p+1)}\Big)
          \int_{\mathbb R^n} W_q^{p+1}.
\]
Indeed, writing $L_q=-\Delta+1-qW_q^{q-1}$ and $Z_p=\partial_\sigma W_{q,0}[\delta_p]$ (the derivative in the direction of a unit atom),
\[
 L_q\left(\frac{W_q}{q-1}+\frac{x\cdot\nabla W_q}{2}\right)=-W_q,
 \qquad L_q Z_p=-W_q^p.
\]
Self-adjointness and integration by parts yield
\[
 \langle W_q,Z_p\rangle
 =\int W_q^p\left(\frac{W_q}{q-1}+\frac{x\cdot\nabla W_q}{2}\right)
 =A(q,p).
\] In particular, \(A\)
has a positive lower bound near \(q_c\) on the compact
defocusing support. Set \(S=\int\omega^{b_p}\,d\nu(p)\)
and \(D=\omega\partial_\omega\). The rescaled mass
\(C=\omega^\delta M(\omega)\) satisfies
\[
 D^j C=\mathbf 1_{\{j=0\}} C_q+
           \int b_p^j A(q,p)\omega^{b_p}\,d\nu(p)+O(S^2),
 \qquad j=0,1,2.
\]
The chain rule applies since the $b_p$ are uniformly bounded:
\[
 d(D^j\sigma_\omega)(p)=b_p^j\omega^{b_p}\,d\nu(p),
 \qquad \|D^j\sigma_\omega\|\le CS\quad(j=1,2).
\] Thus
\[
 D\log M=-\delta+C_q^{-1}
             \int b_p A(q,p)\omega^{b_p}\,d\nu(p)+O(S^2),
 \qquad D^2\log M>0
\]
at all sufficiently small frequencies, uniformly as \(q\to q_c\).
Indeed,
\[
 D^2\log M=C_q^{-1}\int b_p^2 A(q,p)\omega^{b_p}\,d\nu(p)+O(S^2)
 \ge cS+O(S^2)>0.
\] Fix a sufficiently small
\(\omega_0>0\) in this range and below \(\omega_*\) for all
\(q\) close to \(q_c\). There is exactly one zero of \(M'\)
in \((0,\omega_0)\), since \(D\log M\) tends to \(-\delta\)
at zero and is positive at \(\omega_0\) by continuity
from the critical case. This zero is nondegenerate.

\emph{Frequencies bounded away from zero.}
Use Lemma~\ref{lem separated pohozaev} with
\(K_\#\) in place of \(K\). Since \(q_1=q<4\),
\(K_\#>0\) everywhere. On the collar and tail used
below it will satisfy the stronger estimate \(K_\#\gtrsim ry\).

The potential coefficient of \(\eta^2\) in
\eqref{eq radial mass tangent} is
\[
 \frac{ry}{4}\left[
     P(u)-n(q-q_c)(q-1)u^{q-1}\right],\qquad
 P(t)=\int n(p-q_c)(p-1)t^{p-1}\,d\nu(p).
\]
For $\omega\ge\omega_0$, the origin inequality and mechanical energy give
\[
 a(u(0))>\omega,\qquad 0<c\le u(0)\le C,
 \qquad \omega+\|u'\|_\infty\le C.
\]
Choose $\tau>0$ with $2\tau<c$ and $\sup_{0<t\le2\tau}a(t)\le\omega_0/2$.
Then
\[
 u^{q-1}\le CP(u)\quad(u\ge\tau),\qquad
 u(R)=\tau,\quad R\ge r_*,\quad
 \tau\le u(r)\le2\tau\quad(R-\ell\le r\le R),
\]
where $\ell>0$ is fixed and $R-\ell\ge r_*/2$ by the peak and derivative bounds.
Harnack's inequality on each fixed ball gives $\inf_{B_A}u\ge c_A>0$ uniformly; hence $R-\ell\to\infty$ uniformly as $\tau\downarrow0$.
For $s\ge r\ge R-\ell$, put
\[
 \mathcal D=-\partial_s^2-\frac{n-1}{s}\partial_s+\omega-a(u(s)),
 \qquad \frac{\omega_0}{2}\le\omega-a(u(s))\le C.
\]
With $k=\sqrt{\omega_0/2}$ and $K_0$ sufficiently large,
\[
 \mathcal D(e^{-k(s-r)})\ge0,\qquad
 \mathcal D(e^{-K_0(s-r)})\le0.
\]
Exterior comparison and differentiation at $s=r$ yield
\[
 e^{-K_0(s-r)}\le\frac{u(s)}{u(r)}\le e^{-k(s-r)},
 \qquad k\le y(r)\le K_0,
 \qquad K_\#\ge\frac{(n+2-2ry)^2}{16}\gtrsim ry.
\]

Set \(\rho=r^n u^2\). For \(r\ge s\ge R\),
\(\sqrt{\rho(r)/\rho(s)}
\le(1+(r-s)/r_*)^{n/2}e^{-k(r-s)}\).
Write \(\eta(r)=\eta(R)+\int_R^r\eta'(s)\,ds\) and apply
Young's convolution inequality to this kernel. It follows
that \(\int_R^\infty \rho\eta^2\,dr\) is bounded by a
constant times
\(\rho(R)\eta(R)^2+\int_R^\infty\rho(\eta')^2\,dr\).
On the collar, \(\rho\) is comparable to \(\rho(R)\),
and the trace inequality bounds \(\rho(R)\eta(R)^2\)
by a constant times \(\int_{R-\ell}^R\rho(\eta^2+(\eta')^2)\,dr\).
Since \(y\ge k\), \(P(u)\) has a positive lower bound
on the collar, and \(K_\#\gtrsim ry\) there and in the tail,
these estimates and the core bound give
\[
 \int_0^\infty w\,ry\,u^{q-1}\eta^2
  \le C\left(\int_0^\infty wK_\#(\eta')^2+
             \int_0^R w\,ry\,P(u)\eta^2\right).
\]
For \(q-q_c\) small, the form is strictly positive on
the radial mass tangent space. The estimate retains a positive
\((\eta')^2\) term throughout the half-line and a positive
\(\eta^2\) term on the core \((0,R)\), so vanishing of the
form forces \(\eta=0\) by the density argument following
Lemma~\ref{lem radial mass tangent}. The spectral argument
there gives \(M'>0\) on \([\omega_0,\omega_*)\).

At zero the rescaling gives \(M\to\infty\).
At \(\omega_*\) a sequence with bounded mass would be
bounded in \(H^1\), by testing the equation and using the
uniform amplitude bound. The equation and the uniform
lower bound on \(u(0)\) give a nonzero centered limit
along a subsequence. That limit would be a positive
\(H^1\) solution at the excluded endpoint. Hence
\(M\to\infty\) there as well. Positive solutions at
nonpositive frequencies are excluded by the tail
arguments of Theorem~\ref{thm LN mixtures low dim}.
This gives the exact count.

\emph{Minimizers and the threshold gap.}
Write \(\mathcal E(\omega)=E(u_\omega)\). Then
\(\mathcal E'=-\omega M'\) and \(\mathcal E(0+)=0\)
by the rescaling. Thus the lower-frequency states have
positive energy, including the turning profile.
Theorem~\ref{thm higher competing} gives a zero-energy
minimizer at \(c_{\rm g}\), and positive representatives
of minimizers follow from taking absolute values and
the strong maximum principle. Its frequency must be on
the increasing mass branch, where \(\mathcal E\) decreases
strictly. This proves uniqueness at the threshold and for
every larger mass, since the lower-frequency profile
has positive energy.

For the asymptotic formulas, let \(b_0(q)=b_{p_-}\).
The relation \(D\log M(\omega_{\rm m})=0\) implies
\(S(\omega_{\rm m})\asymp\delta\). The bounds by the
smallest and largest powers of \(\omega_{\rm m}\) then
give 
\[
 \delta|\log\omega_{\rm m}|\to0.
\]

The probability measure proportional to
\(b_p A(q,p)\omega_{\rm m}^{b_p}\,d\nu(p)\)
concentrates at \(p_-\). Indeed for any fixed distance
above \(p_-\), its weight is exponentially smaller in
\(|\log\omega_{\rm m}|\) than the weight in a narrower
neighborhood of \(p_-\), which has positive \(\nu\)-measure.
Consequently, uniformly for \(t\) in compact subsets of
\((0,\infty)\),
\[
 \frac{D\log M(t\omega_{\rm m})}{\delta}\longrightarrow
 t^{b_-}-1,\qquad M(t\omega_{\rm m})\longrightarrow c_{\mathrm{ref}} .
\]
Integrating \(-\omega M'\) from zero with the expansions
above gives
\[
 \mathcal E(\omega)=\omega^{1-\delta}\left[
     \frac{\delta C_q}{1-\delta}
     -\int\frac{b_p-\delta}{1+b_p-\delta}
       A(q,p)\omega^{b_p}\,d\nu(p)+O(S^2)\right].
\]
The error estimate follows from \(S(s)\le S(\omega)\)
for \(0<s<\omega\) and \(\delta<1\).
At \(\omega=t\omega_{\rm m}\), division by
\(C_q\delta\omega^{1-\delta}\) gives the limit
\(1-t^{b_-}/(1+b_-)\), by the same concentration.
The unique zero above \(\omega_{\rm m}\) therefore satisfies

\[
 \omega_{\rm g}/\omega_{\rm m}\to(1+b_-)^{1/b_-}.
\]

Integration of \(D M/\delta\) over logarithmic frequency
from \(\omega_{\rm m}\) to \(\omega_{\rm g}\) gives
\[
 \frac{c_{\rm g}-c_{\rm m}}{\delta}\longrightarrow
 c_{\mathrm{ref}}\int_1^{(1+b_-)^{1/b_-}}(t^{b_-}-1)\,\frac{dt}{t}
 =c_{\mathrm{ref}}\left(1-\frac{\log(1+b_-)}{b_-}\right).
\]
Since \(\delta/(q-q_c)\to 2/(q_c-1)^2=n^2/8\),
the equivalent linear expansion follows.
\end{proof}

\endgroup

For example, in dimension two, if the defocusing support
starts at the quintic power, then \(\omega_{\rm g}/\omega_{\rm m}\to 2\)
and \(c_{\rm g}-c_{\rm m}=\tfrac12 c_{\mathrm{ref}}(1-\log2)(q-3)+o(q-3)\).

\paragraph{A continuous mixture in dimension four.}
Let \(d\nu(p)=\mathbf 1_{[4,5]}(p)\,dp\), so that
\[
 f(t)=t^q-\frac{t^5-t^4}{\log t}\quad(t>0,\ t\ne1),
 \qquad f(1)=0.
\]
The defocusing support lies strictly above the Sobolev
exponent \(3\). For \(q>2\) sufficiently close to \(2\),
Theorem~\ref{thm mixture LN fold} gives exactly two positive
normalized solutions above the minimum mass, one at it,
and uniqueness of the energy minimizer at and above
the larger attainment threshold.

\subsection{Uniform turning point for the double power and its logarithmic limit}
\label{sec uniform double fold}

The small-frequency expansion in Theorem~\ref{thm mixture LN fold}
uses a fixed separation between the focusing and defocusing
exponents. For two powers the separation can approach zero
at the same time as the focusing exponent approaches criticality.
An amplitude parametrization treats these limits together.

\begin{theorem}[Uniform near-critical mass minimum]
\label{thm uniform double fold}
Let \(n=2\) or \(3\), \(q_c=1+4/n\), and fix
\(q_c<P<\infty\). There is \(\eta_0>0\), depending only on
\(n\) and \(P\), such that for every \(q_c<q<q_c+\eta_0\)
and \(q<p\le P\), the positive branch of
\[
 -\Delta u+\omega u=u^q-u^p
\]
has a unique critical frequency, a nondegenerate global
minimum of mass. The result has no lower bound on \(p-q\).
The number of positive normalized solutions up to translation is zero
below the minimum mass, one at the minimum, and two above it.

The same single-minimum conclusion holds for the logarithmic
limit, whose frequency we denote by \(\varpi\):
\[
 -\Delta u+\varpi u=-u^q\log u,\qquad q_c<q<q_c+\eta_0 .
\]
If \(\varpi_{\rm m}(q)\) is its turning frequency, then
\[
 \lim_{q\downarrow q_c}(q-q_c)\log\varpi_{\rm m}(q)
       =-(q_c-1).
\]
For the original double power, along \(q\downarrow q_c\),
\(p-q\downarrow0\), and \((p-q)/(q-q_c)\to s\in[0,\infty]\),
\[
 (q-q_c)\log\!\left(\frac{\omega_{\rm m}}{p-q}\right)
 \longrightarrow -(q_c-1)\frac{\log(1+s)}{s},
\]
where the last ratio is continued by \(1\) at \(s=0\) and
by \(0\) at \(s=\infty\).
\end{theorem}

\begin{proof}
Write \(\varepsilon=p-q\) and use the divided
nonlinearity \(f_\varepsilon(t)=t\,a_\varepsilon(t)\), where
\[
 a_\varepsilon(t)=t^{q-1}\frac{1-t^\varepsilon}{\varepsilon},
 \qquad a_0(t)=-t^{q-1}\log t,\qquad t>0.
\]
We use the odd extension of \(f_\varepsilon\).
For \(\varepsilon>0\) the change of variables
\(u_\omega(x)=v_{\omega/\varepsilon}(\sqrt{\varepsilon}\,x)\)
reduces the equation to
\(-\Delta v+\varpi v=f_\varepsilon(v)\) with
\(\varpi=\omega/\varepsilon\). It multiplies the mass by
the constant \(\varepsilon^{-n/2}\), so preserves turning points
and the sign of the slope.

For positive frequencies both the double power and the
logarithmic limit give unique centered positive decreasing
profiles on their full admissible interval
\((0,\varpi_*)\), where
\(\varpi_*=\max_{t>0}2\int_0^t f_\varepsilon(s)\,ds/t^2\).
For the log case, at \(t=e^x\) factor
\(a_0(e^x)-\varpi=e^{(q-1)x}H(x)\) with
\(H(x)=-x-\varpi e^{-(q-1)x}\).
This \(H\) is strictly concave, tends to \(-\infty\) at both
ends, and is positive somewhere when \(\varpi<\varpi_*\).
Thus \(H'/H\) is strictly decreasing between its two zeros
with infinite limits of opposite signs. Below the lower
zero \(a_0\) is increasing, since \(a_0'\) changes sign once
from positive to negative. As in Lemma~\ref{lem one focus frequency},
these facts verify the criterion of Lewin and Rota Nodari
\cite[Theorem 1]{Lewin-Nodari-2020}, giving uniqueness and
radial invertibility. The positive primitive condition gives
existence, and Pohozaev excludes the upper endpoint.

\emph{Small-frequency parametrization.}
Let \(A\) denote the smaller root of \(a_\varepsilon(A)=\varpi\)
and introduce
\[
 \begin{aligned}
 z&=\frac{\varepsilon A^\varepsilon}{1-A^\varepsilon},
 \qquad A=\left(\frac{z}{z+\varepsilon}\right)^{1/\varepsilon}
       &&(\varepsilon>0),\\
 z&=-\frac{1}{\log A},\qquad A=e^{-1/z}
       &&(\varepsilon=0).
 \end{aligned}
\]
In both cases \(\varpi=A^{q-1}/(z+\varepsilon)\),
\(d z/d\log A=z(z+\varepsilon)\), and
\(d\log\varpi/d\log A=q-1-z\).
In the rescaling \(v_\varpi(x)=A W(\sqrt\varpi\,x)\)
the unit-frequency equation is
\[
 -\Delta W+W=|W|^{q-1}W
       +z|W|^{q-1}W\,\frac{1-|W|^\varepsilon}{\varepsilon}.
\]
The difference quotient has the logarithmic interpretation
at zero exponent difference. The radial implicit function theorem
gives a \(C^2\) branch near \(z=0\), uniformly for \(q\) near \(q_c\)
and \(0\le\varepsilon\le P-q_c\).
Indeed the limiting profile at \(z=0\) is the pure-power state
\(W_q\), and the perturbation can be written as an average of
\(-|W|^{q+\theta\varepsilon-1}W\log|W|\) for \(0\le\theta\le1\).
The power maps with the logarithmic factors are \(C^2\) from
radial \(H^2\) into \(L^2\), uniformly on these compact parameter
ranges since \(q\) stays above \(2\). Positivity follows by
testing with the negative part, which is small in \(L^\infty\),
and the strong maximum principle. The rescaled state is therefore
on the unique positive branch.

Set \(C(q,\varepsilon,z)=Q(W)\), \(\eta=q-q_c\), and
\(\mathcal M(\varpi)=Q(v_\varpi)\). Then
\begin{equation}\label{eq uniform log slope}
 \frac{d}{d\log A}\log\mathcal M
   =\frac n2(z-\eta)+z(z+\varepsilon)\frac{C_z}{C}.
\end{equation}
Its \(z\)-derivative at \(q=q_c,z=0\) is uniformly
strictly positive. To see this when \(\varepsilon>0\),
let \(C_c=Q(W_{q_c})\) and define
\[
 H_s=\left(\frac1{q_c-1}-\frac{n}{2(s+1)}\right)
          \int W_{q_c}^{s+1}.
\]
The pure-power scaling identity in the proof of
Theorem~\ref{thm mixture LN fold} gives

\[
 \varepsilon C_z(q_c,\varepsilon,0)=H_p-H_{q_c}.
\]

Also \(H_{q_c}=2C_c/(q_c-1)=nC_c/2\), either by scaling the
coefficient of the pure critical power or by Pohozaev.
Thus the derivative is \(H_p/C_c>0\).
At \(\varepsilon=0\) the derivative is \(n/2\), the continuous
limit of this formula. Compactness of the exponent range gives
a uniform positive lower bound.

Choose \(z_0>0\) small so that the derivative of
\eqref{eq uniform log slope} stays strictly positive on
\([0,z_0]\) and \(z_0<q-1\), uniformly for \(q\) sufficiently
close to \(q_c\). At \(z=0\) the right side is \(-n\eta/2\).
At \(z=z_0\) it is positive by the uniform slope bound and
smallness of \(\eta\). Since \(\varpi\) strictly increases
with \(z\) on this interval, there is a unique nondegenerate
mass minimum there. At fixed \(z_0\) the corresponding
frequency \(\varpi_0(q,\varepsilon)\) has a positive lower
bound by the explicit formula for \(A\), including its
continuous extension at \(\varepsilon=0\).

\emph{Frequencies above the small-frequency interval.}
Use the radial form \eqref{eq radial mass tangent} with
\(a=a_\varepsilon\). The coefficients satisfy \(K\ge k_0 ry\)
with \(k_0>0\) independent of \(\varepsilon\) and of \(q\)
close to \(q_c\). This is the inverse-square estimate in dimensions two
and three: where \(a_\varepsilon'\ge0\) the first integral
for \(r^{(n-1)/2}v\) gives
\[
 K\ge \frac{n+1}{4}-\frac{(q+1)(n-1)}8+ry+\frac{5-q}{4}r^2y'.
\]
For \(n=2\) use \(r^2y'\ge-1/2\); for \(n=3\)
use \(r^2y'\ge-1\) and \(ry>1\) if \(a_\varepsilon(v)<\varpi\).
If \(n=3\) and \(a_\varepsilon(v)\ge\varpi\), use
\(r^2y'\ge (ry)^2-2ry\). In the last case the lower
bound is \(d(ry)^2-2C ry+C\), where \(d=(5-q)/4\)
and \(C=(3-q)/4>0\), so it is at least
\(2(\sqrt{dC}-C)ry\). Where \(a_\varepsilon'\le0\),
the first-zero argument in Lemma~\ref{lem separated pohozaev}
gives \(y'>0\). The estimate uses the one sign change of \(a_\varepsilon'\) and
\(\int_0^t s^2a_\varepsilon'(s)\,ds
 \ge t^3a_\varepsilon'(t)/(q+1)\), which hold also at
\(\varepsilon=0\), by the explicit log derivative and
passage to the limit in the latter inequality.
The mass-tangent potential takes the form
\[
 -\frac r4(B(v))'=\frac{nry}{4}
       \big[(p-1)v^{p-1}-\eta\,v a_\varepsilon'(v)\big],
 \qquad p=q+\varepsilon .
\]
This identity remains valid at \(\varepsilon=0\).

The estimate at frequencies bounded away from zero in
Theorem~\ref{thm mixture LN fold} can now be used uniformly.
In detail, \(a_\varepsilon(v(0))>\varpi\) gives \(v(0)<1\)
and a uniform positive lower bound on \(v(0)\), since
\(a_\varepsilon(t)\le t^{q-1}|\log t|\) for \(0<t<1\).
This inequality also bounds \(\varpi\), and mechanical
energy gives a uniform bound on \(|v'|\).
Choose the fixed level \(\tau\) using the same uniform
small-amplitude bound on \(a_\varepsilon\). On \(v\ge\tau\)
one has \(|v a_\varepsilon'(v)|\le C v^{p-1}\).
On the tail \(v<\tau\) this factor is uniformly bounded by
\(C v^{q-1}(1+|\log v|)\), hence by a constant.
The exponential comparison gives the same upper and lower
bounds on \(y\) on the collar and tail as in that theorem.
With \(\rho=r^n v^2\), its weighted tail and trace
inequality therefore gives
\[
 \int_0^\infty w\,ry\,|v a_\varepsilon'(v)|\eta_h^2\,dr
 \le C\left[\int_0^\infty wK(\eta_h')^2\,dr+
            \int_0^R w\,ry\,v^{p-1}\eta_h^2\,dr\right].
\]
Here \(\eta_h\) is the transform of a tangent vector
\(h\), and \(v(R)=\tau\). On the collar
\([\tau,2\tau]\), the positive factor \(v^{p-1}\) is bounded
below uniformly because \(p\le P\).
Taking \(q-q_c\) sufficiently small absorbs the adverse
potential and gives strict constrained positivity. Thus
\(\mathcal M'>0\) for \(\varpi\ge\varpi_0(q,\varepsilon)\).

At the lower endpoint, \(A^2\varpi^{-n/2}
=A^{-n\eta/2}(z+\varepsilon)^{n/2}\) tends to infinity,
including at \(\varepsilon=0\). At the upper endpoint the
mass also tends to infinity. Bounded mass along a sequence
would give bounded \(H^1\) norms by testing the equation,
as well as a nonzero centered limit by the positive
lower bound on the peaks and local elliptic compactness.
This would give a profile at the excluded upper endpoint.
The exterior Dirichlet eigenfunction test excludes negative
frequencies. At zero frequency for the logarithmic law,
testing and Pohozaev give
\(0=A_q\|\nabla v\|_2^2+n\int v^{q+1}/(q+1)^2\), which is
impossible. For two powers use the same Pohozaev argument
as in Theorem~\ref{thm LN mixtures low dim}.
The two endpoint limits and the slope signs give the counts.

The uniform positive derivative in \eqref{eq uniform log slope}
gives \(z_{\rm m}=O(\eta)\). Substitution back into that identity
yields 
\[
 z_{\rm m}=\eta+O(\eta(\eta+\varepsilon)).
\]

For the logarithmic equation, \(\varpi=e^{-(q-1)/z}/z\),
so 
\[
 \eta\log\varpi_{\rm m}\to-(q_c-1).
\]

For \(\varepsilon>0\), put \(\xi=\varepsilon/z_{\rm m}\).
The exact frequency formula gives
\[
 \eta\log\varpi_{\rm m}
   =-(q-1)\frac{\eta}{z_{\rm m}}\frac{\log(1+\xi)}{\xi}
     -\eta\log(z_{\rm m}+\varepsilon).
\]
As \(\eta,\varepsilon\to0\), the second term vanishes,
\(z_{\rm m}/\eta\to1\), and \(\xi\to s\) in the extended
half-line. This proves the joint limit.
\end{proof}

\subsection{Stability and spectrum at the mass minimum}

The mass slope now classifies the waves on either side
of the minimum. For the flow results in this subsection we restrict to
Sobolev-subcritical defocusing mixtures in dimensions two
and three. At the turning point the slope vanishes.
The change in the linearized spectrum and the orbital
instability at that frequency require separate arguments.

\begin{theorem}[Instability at the mass minimum]
\label{thm mixture fold dynamics}
Under the hypotheses of Theorem~\ref{thm mixture LN fold},
assume additionally \(n\in\{2,3\}\) and
\(\sup\operatorname{supp}\nu<2^\ast-1\).
Consider the complex Schr\"odinger flow
\[
 i\partial_t\psi=-\Delta\psi-|\psi|^{q-1}\psi+
             \int|\psi|^{p-1}\psi\,d\nu(p).
\]
The standing wave \(e^{i\omega t}u_\omega\) is orbitally stable
in \(H^1\), modulo phase and translation, if
\(\omega>\omega_{\rm m}\). It is orbitally unstable if
\(\omega\le\omega_{\rm m}\).
In particular, the higher-frequency states with
\(c_{\rm m}<Q(u_\omega)<c_{\rm g}\) are stable despite
having positive energy.

At \(\omega=\omega_{\rm m}\) the linearized spectrum
is contained in the imaginary axis, and zero has a radial
Jordan chain of length four. For \(\omega<\omega_{\rm m}\)
sufficiently close to \(\omega_{\rm m}\), the linearization has a
positive real radial eigenvalue \(\gamma(\omega)\). With
\(z=\partial_\omega u_{\omega_{\rm m}}\) and
\[
 D_{\rm m}=\langle (L_{-,{\rm m}}|_{u_{\omega_{\rm m}}^\perp})^{-1}
                  z,z\rangle>0,\qquad
 L_{-,{\rm m}}=-\Delta+\omega_{\rm m}
                -f(u_{\omega_{\rm m}})/u_{\omega_{\rm m}},
\]
this eigenvalue satisfies
\[
 \begin{split}
 \gamma(\omega)&\sim
     \left(\frac{M''(\omega_{\rm m})}{D_{\rm m}}\right)^{1/2}
                    (\omega_{\rm m}-\omega)^{1/2},\\
 \gamma&\sim
     \frac{(2M''(\omega_{\rm m}))^{1/4}}{\sqrt{D_{\rm m}}}
                    (c-c_{\rm m})^{1/4}
 \end{split}
\]
on the lower-frequency branch as \(c\downarrow c_{\rm m}\).
\end{theorem}

\begin{proof}
\emph{Spectral hypotheses.}
The flow is locally well posed in \(H^1\) with conservation
of \(E\) and \(Q\) by energy-subcritical Schr\"odinger theory
\cite{Cazenave-book}. The compact power support gives the
subcritical growth bounds for the nonlinearity and its
first derivative. The bound \(F(t)\le C t^2\) gives a
global \(H^1\) bound by conservation, so the flow is global.
The real and imaginary Hessian blocks of \(E+\omega Q\) are
\[
 L_+=-\Delta+\omega-f'(u_\omega),\qquad
 L_-=-\Delta+\omega-f(u_\omega)/u_\omega .
\]
The positive null function \(u_\omega\) gives \(L_-\ge0\)
and a simple kernel by the ground-state transform.
Both blocks have essential spectrum \([\omega,\infty)\).

By Lemma~\ref{lem one focus frequency}, $\ker L_{+,\mathrm{rad}}=\{0\}$.
The unit-frequency rescaling of Theorem~\ref{thm mixture LN fold} gives convergence of the potentials in $L^\infty$ to the pure-power potential. The Nehari minimum and the test with $W_q$ give index one for the limiting Hessian. Norm-resolvent continuity and radial invertibility imply
\[
 n_-(L_{+,\mathrm{rad}})=1\qquad(0<\omega<\omega_*).
\]
In the spherical harmonic sectors,
\[
 L_{+,1}(-u_\omega')=0,\quad -u_\omega'>0,\qquad
 L_{+,j}=L_{+,1}+\frac{j(j+n-2)-(n-1)}{r^2}\quad(j\ge2).
\]
Sturm theory gives $L_{+,1}\ge0$; higher sectors are strictly positive. Thus
\[
 n_-(L_+)=1,\qquad \ker L_+=\operatorname{span}\{\partial_j u_\omega:1\le j\le n\}.
\]
\emph{Orbital stability and instability.} Set $d(\omega)=(E+\omega Q)(u_\omega)$. Then
\[
 d'=M,\qquad d''=M',\qquad
 \langle u_\omega,L_{+,\mathrm{rad}}^{-1}u_\omega\rangle=-M'.
\]
For $M'>0$, the mass constraint removes the negative direction, giving coercivity modulo translations and phase and orbital stability by \cite{GSS-one}. For $M'<0$, the radial phase-invariant Hessian has index one and the negative slope gives instability by \cite{GSS-two}.

At \(\omega_{\rm m}\), \(d''=0\) and
\(d'''=M''(\omega_{\rm m})>0\). We check the branch
regularity required for the degenerate instability
criterion of Maeda~\cite[Corollary~2]{Maeda-degenerate}.
The radial implicit function theorem gives
\(u_\omega\) of class \(C^2\) in \(H^2\) since \(q>2\).
For \(2<q<3\), the third derivative of \(f\) is singular
at zero, but can be differentiated along the positive
branch as follows. Fix \(k<\sqrt{\omega_{\rm m}}<K\)
sufficiently close to \(\sqrt{\omega_{\rm m}}\) so that
\(3k-(3-q)K>0\). On a small frequency interval and
outside a fixed ball, radial exponential barriers give
\(C^{-1}e^{-Kr}\le u_\omega\le C e^{-kr}\) and
\(|\dot u_\omega|\le C e^{-kr}\), where the dot denotes
frequency differentiation. For the latter estimate,
apply the barriers to \(L_+\dot u_\omega=-u_\omega\),
using first an upper bound on \(u_\omega\) with a
decay rate slightly above \(k\). The coefficients tend
uniformly to \(\omega\) by local \(H^2\) continuity
and decay, so the barriers can be chosen uniformly.
The same bounds work for \(q\ge3\), with no singular
factor to control. In particular \(f'''(u_\omega)\dot
u_\omega^3\) is continuous into \(L^2\) by an integrable
exponential bound and positivity on bounded radial intervals.
Differentiating
\(L_+\ddot u_\omega=-2\dot u_\omega+f''(u_\omega)\dot
u_\omega^2\) in \(L^2\), using the uniform bound to justify
differentiation by dominated convergence, proves
\(C^3\) regularity into \(H^2\).

{\color{black}Apply Maeda's criterion in the radial
complex \(H^1\) space, where the phase direction is the entire
kernel. Phase rotations have bounded generator, and the
spectral gap on the positive subspace gives \(H^1\) coercivity
there by boundedness of the potentials. Maeda uses the opposite
sign for the multiplier, so the third derivative is still
nonzero. The required pairing of the profile with the inverse
symplectic operator applied to its second frequency derivative
vanishes. Both functions before applying the symplectic
operator are real, and that operator is multiplication by
a purely imaginary scalar in this setting.} This gives orbital instability at the
mass minimum. Radial instability also gives instability
modulo translations in the full space. Indeed if a
radial sequence approaches translates and phase
rotations of \(u_\omega\), reflection in the origin
shows that the translates at opposite shifts must
approach one another in \(H^1\). Strict decrease and
decay of \(u_\omega\) force those shifts to tend to zero.

\emph{Spectrum at the turning point and growth just below it.}
Write \(P_\omega\) for the \(L^2\) projection onto
\(u_\omega^\perp\). The real Hessian form is nonnegative
on this space at the turning point, by continuity of the
coercive constrained form from above (including the
translation directions with value zero).
The linearized evolution in real and imaginary parts is
\(\partial_t(a,b)=(L_-b,-L_+a)\).
For an eigenvalue \(\lambda\ne0\), one has
\(a\perp u_\omega\) and
\[
 P_\omega L_+a=-\lambda^2 G_\omega a,\qquad
 G_\omega=(L_-|_{u_\omega^\perp})^{-1}P_\omega .
\]
At the turning point the constrained nonnegativity
and strict positivity of \(G_\omega\) on \(u_\omega^\perp\)
imply \(-\lambda^2\ge0\). The remaining spectrum off the
imaginary axis could only consist of eigenvalues, by
relative compactness of the decaying potentials with
respect to the free linearized operator. Thus there is
no spectrum off that axis at \(\omega_{\rm m}\).
At the minimum write \(u=u_{\omega_{\rm m}}\) and \(G=G_{\omega_{\rm m}}\).
The following radial vectors, in order, form a Jordan chain at zero:
\[
 (0,u),\qquad (z,0),\qquad (0,Gz),\qquad (-L_+^{-1}Gz,0).
\]
Here \(L_+z=-u\) and \(\langle u,z\rangle=0\).
The real component of the fourth vector has pairing
\(D_{\rm m}\) with \(u\), by self-adjointness and
\(L_+^{-1}u=-z\). It cannot belong to the range of \(L_-\),
so the chain stops there. Since the radial kernel is
one-dimensional, this is the whole radial generalized
zero eigenspace. The linearized evolution on this space
has polynomial growth of degree at most three.

In the radial sector, \(L_+\) is invertible near
\(\omega_{\rm m}\). The generalized constrained
eigenvalue equation \(P_\omega L_+a=\zeta G_\omega a\)
near \(\zeta=0\) reduces to
\[
 \Phi(\zeta,\omega)=
 \langle u_\omega,(L_+-\zeta G_\omega)^{-1}u_\omega\rangle=0.
\]
In fact its nonzero eigenvector is proportional to
\((L_+-\zeta G_\omega)^{-1}u_\omega\), and \(\Phi=0\)
imposes tangency. Here \(\Phi(0,\omega)=-M'(\omega)\)
and \(\partial_\zeta\Phi(0,\omega_{\rm m})=D_{\rm m}\).
The inverses depend continuously differentiably on
\(\omega\) by continuous differentiability of the
potentials and projection and the local spectral gap for
\(L_-\) on the complement of its kernel.
The implicit function theorem gives
\(\zeta(\omega)=M''(\omega_{\rm m})(\omega-\omega_{\rm m})
/D_{\rm m}+o(|\omega-\omega_{\rm m}|)\).
When \(\zeta<0\), this yields a real eigenvalue
\(\gamma=\sqrt{-\zeta}>0\) of the flow. Indeed the first
equation determines \(b\) as \(\gamma G_\omega a\) up
to a multiple of \(u_\omega\), and the second equation
determines that multiple. Finally
\(M(\omega)-c_{\rm m}\sim M''(\omega_{\rm m})
(\omega-\omega_{\rm m})^2/2\), giving the two stated rates.
\end{proof}

\begingroup\color{black}
\subsection{The double-power mass curve in higher dimensions}
\label{sec LN higher}

\begin{theorem}[Lewin--Rota Nodari monotonicity and near-critical turning]
\label{thm LN higher}
Let \(n\ge4\) and consider the positive branch of
\(-\Delta u+\omega u=u^q-u^p\), with \(p>q>1\).
\begin{itemizeminus}
\item If \(1<q\le q_c=1+4/n\), then \(M'(\omega)>0\)
at every admissible frequency for every \(p>q\).
The positive normalized solution is unique up to translation
at every \(c>0\) when \(q<q_c\). When \(q=q_c\), it is
unique at every \(c>c_{\mathrm{ref}}=Q(W_{q_c})\), and there
is none at or below \(c_{\mathrm{ref}}\).
\item Fix \(p>q_c\). For \(q>q_c\) sufficiently
close to \(q_c\), the mass curve has exactly one critical
point, a nondegenerate minimum. The exact count of positive
normalized solutions up to translation is zero below the
minimum mass, one at that mass, and two above it.
\end{itemizeminus}
\end{theorem}

\begin{proof}
Apply Theorem~\ref{thm LN mixtures low dim} when \(q\le q_c\)
and Theorem~\ref{thm mixture LN fold} with \(\nu=\delta_p\)
when \(q>q_c\) is sufficiently close to \(q_c\).
\end{proof}
\begin{corollary}[Uniform coalescence in higher dimensions]
\label{cor LN higher uniform}
Let \(n\ge4\) and \(q_c<P<\infty\) be fixed.
The conclusions of Theorem~\ref{thm uniform double fold}
extend to this dimension. In particular, the one-minimum
result holds for \(q>q_c\) sufficiently close to \(q_c\)
uniformly for \(q<p\le P\), including the logarithmic limit
of the divided equation.
\end{corollary}

\begin{proof}
Use \(\varepsilon=p-q\), the divided nonlinearity
\(f_\varepsilon(t)=t a_\varepsilon(t)\) and its frequency
\(\varpi\) as in Theorem~\ref{thm uniform double fold}.
At low frequency its rescaled profile equation has
right-hand side
\[
 V^q+z V^q\frac{1-V^\varepsilon}{\varepsilon}
\]
on positive profiles, with the logarithmic extension at
\(\varepsilon=0\). We give the weighted-space details needed in higher dimensions.
Set
\(\phi(r)=(1+r)^{-(n-1)/2}e^{-r}\) and let \(X\) be the space
of continuous radial functions with norm
\(\|v/\phi\|_\infty\). For a small \(\gamma>0\), let \(Y_\gamma\)
be the corresponding space with weight \(\phi^{1+\gamma}\).
The radial resolvent \(G=(-\Delta+1)^{-1}\) maps
\(Y_\gamma\) boundedly into \(H^1\) and compactly into \(X\).
Indeed, variation of constants on $r\ge1$ uses $g_\pm(r)\asymp r^{-(n-1)/2}e^{\pm r}$ and gives
\[
 Gh=c_hg_-+o(\phi),\qquad |c_h|\le C\|h\|_{Y_\gamma},
\]
with uniform remainder on bounded source sets: the tail integrals are bounded by a polynomial times $e^{-(1+\gamma)r}$. The maximum principle bounds the value at $r=1$; local elliptic compactness and the uniform remainder yield compactness in $X$.
For sufficiently small $\delta,\gamma>0$, exterior barriers and the resolvent give
\[
 W_{q_c}=O(e^{-(1-\delta)r}),\qquad W_{q_c}^{q_c}\in Y_\gamma,
 \qquad c\phi\le W_{q_c}\le C\phi.
\]
The lower bound uses comparison with $g_-$ since $(-\Delta+1)W_{q_c}>0$.
On a relative neighborhood $c\phi\le V\le C\phi$, write
\[
 V-G[\mathcal N(V)]=0,\qquad
 D_V(V-G[\mathcal N(V)])\big|_{W_{q_c}}=I-G[q_cW_{q_c}^{q_c-1}\,\cdot].
\]
The compact term maps into $H^1$; radial nondegeneracy makes the kernel trivial. Fredholm's alternative gives a bounded inverse.

The difference quotient is the average of
\(-V^{q+\theta\varepsilon}\log V\) for \(0\le\theta\le1\).
Derivatives in the profile variable introduce ratios of
increments to \(V\) and exponent derivatives introduce
logarithms. The margin \(q>1\) gives the uniform bounds
in the stronger source weight used in that proposition.
This gives a twice continuously differentiable rescaled
mass, uniformly on the compact exponent range near
\(q=q_c\). The mass identity \eqref{eq uniform log slope}
and its strictly positive derivative at \(z=0\), as computed
in Theorem~\ref{thm uniform double fold}, now give one
small-frequency minimum and the same formula
\(z_{\rm m}=\eta+O(\eta(\eta+\varepsilon))\), where
\(\eta=q-q_c\).

At frequencies above this interval, \(\varpi\) is bounded
away from zero uniformly. The local Pohozaev sign proof
of Lemma~\ref{lem separated pohozaev} applies for
\(\varepsilon>0\) after the common division by
\(\varepsilon\). For \(\varepsilon=0\), the function
\(S=a_0+\tfrac n2(G-a_0)\), with
\(G(t)=2\int_0^t f_0(s)\,ds/t^2\), is
\[
 S(t)=t^{q-1}\left(-A_q\log t+\frac{n}{(q+1)^2}\right),
 \qquad A_q=\frac n{q+1}-\frac{n-2}{2}>0 .
\]
It has one maximum, as do \(G\) and \(a_0\). At the
maximum of \(G\) and at the larger root of \(a_0(t)=\varpi\)
the same strict comparisons with \(\varpi\) yield
\(\Pi>0\). The inequality
\(a_\varepsilon(u)-G(u)\ge u a_\varepsilon'(u)/(q+1)\)
on the region \(a_\varepsilon'(u)\ge0\) follows by
integration of the two powers and by passage to the limit
at \(\varepsilon=0\). Thus the first square completion in
Lemma~\ref{lem separated pohozaev} gives
\(K_\#\ge (n+2-2b)^2/16\), including the log limit.

With \(p=q+\varepsilon\) the potential term is
\[
 \frac{nb}{4}\bigl[(p-1)u^{p-1}
                          -\eta u a_\varepsilon'(u)\bigr].
\]
The tail absorption proof of Theorem~\ref{thm mixture LN fold}
is uniform here. In fact \(0<u<1\), and
\(a_\varepsilon(t)\) and \(t a_\varepsilon'(t)\) are
bounded by \(Ct^{q-1}(1+|\log t|)\) on \((0,1)\).
These bounds give uniform peak and collar estimates
at \(\varpi\) bounded away from zero. On a fixed amplitude
collar the positive coefficient \((p-1)u^{p-1}\) is
uniformly bounded below, since \(q_c\le p\le P\).
The same weighted tail estimate therefore absorbs the term
with factor \(\eta\). This gives strict mass slope outside
the low-frequency interval.

The two frequency endpoints have infinite mass by
the small-frequency formula and the upper-endpoint
compactness argument of Theorem~\ref{thm uniform double fold}.
For the latter, bounded masses would give a nonzero
\(H^1\) profile at the excluded upper endpoint, using the
uniform amplitude bound and testing the equation.
Negative frequencies are excluded by the exterior
eigenfunction test. At zero frequency for the log law,
testing and Pohozaev would give
\[
 0=A_q\|\nabla u\|_2^2+
                   \frac{n}{(q+1)^2}\int u^{q+1},
\]
which is impossible. For the two powers the corresponding
exclusion follows by the same Pohozaev calculation as in
Theorem~\ref{thm LN mixtures low dim}.
The endpoint behavior and the slope signs give the same
global count.
\end{proof}

\endgroup

\begingroup\color{black}
\subsection{A quantitative single-minimum range for unbounded defocusing powers}

\begin{theorem}[An exponential width for the single-minimum range]
\label{thm exponential single minimum wedge}
Let \(n\ge2\) and \(q_c=1+4/n\). There are constants
\(a_n>0\), \(K_n>0\), depending only on \(n\), such that the
double-power mass curve has exactly one critical frequency
\(\omega_{\rm m}\), a nondegenerate global minimum, whenever
\begin{equation}\label{eq exponential single minimum wedge}
 p>q,\qquad 0<q-q_c\le a_n e^{-K_n p}.
\end{equation}
The number of positive normalized solutions up to translation
is zero below the minimum mass, one at the minimum, and two
above it.

In the range \eqref{eq exponential single minimum wedge},
let \(p\to\infty\), let \(W_q\) be the unit-frequency pure-power
profile, and set
\[
 \begin{gathered}
 \delta=\frac n2-\frac2{q-1},\qquad
 b_p=\frac{p-q}{q-1},\qquad C_q=Q(W_q),\\
 A(q,p)=\left(\frac1{q-1}-\frac n{2(p+1)}\right)
                  \int W_q^{p+1}.
 \end{gathered}
\]
Then
\begin{equation}\label{eq large p turning equivalent}
 \omega_{\rm m}^{b_p}\sim\frac{\delta C_q}{b_p A(q,p)}.
\end{equation}
In particular, if \(-p^{-1}\log(q-q_c)\to\alpha\in(0,\infty]\),
then
\[
 \omega_{\rm m}\longrightarrow
       W_{q_c}(0)^{-(q_c-1)}e^{-(q_c-1)\alpha},
\]
with value \(0\) for \(\alpha=\infty\).
\end{theorem}

\begin{proof}
Choose a fixed interval \(q_c\le q\le q_1\) with
\(q_1<\min\{4,2^\ast-1\}\). The estimates below are uniform
for \(q\) in a possibly smaller such interval and
\(p\ge P_0>q_1+1\), where \(P_0\) is fixed. Constants within
this proof may depend on \(n,q_1,P_0\). We fix the latter
two parameters in terms of \(n\).

\emph{The low-frequency region.}
Put \(\sigma=\omega^{b_p}\) and rescale
\(u_\omega(x)=\omega^{1/(q-1)}U_\sigma(\sqrt\omega x)\).
Then
\[
 -\Delta U_\sigma+U_\sigma=U_\sigma^q-\sigma U_\sigma^p,
 \qquad M(\omega)=\omega^{-\delta}C(\sigma),\quad
 C(\sigma)=Q(U_\sigma).
\]
Use the exponential weight
\(\phi(r)=(1+r)^{-(n-1)/2}e^{-r}\) and the spaces \(X,Y_\gamma\)
with weights \(\phi,\phi^{1+\gamma}\) from the proof of
Corollary~\ref{cor LN higher uniform}. The pure-power profiles
near \(q_c\) are uniformly comparable to \(\phi\). The derivatives
at \(W_q\) of \(U-G[U^q]\), where \(G=(-\Delta+1)^{-1}\), are
uniformly invertible on \(X\). This follows by continuity from
the radial nondegeneracy at \(q_c\).

On a fixed relative $X$-ball about $W_q$, the power maps satisfy
\[
 \|D^j(U^p)\|_{\mathcal L^j(X,Y_\gamma)}\le Ce^{Cp},
 \qquad \|D^j(U^q)\|_{\mathcal L^j(X,Y_\gamma)}\le C,
 \quad j=0,1,2.
\]
Here $|h|\le\|h\|_X\phi$, and the factors $p,p(p-1)$ are absorbed into $e^{Cp}$.
Put $F_\sigma(U)=U-G[U^q-\sigma U^p]$ and $B_q=D F_0(W_q)^{-1}$. Choose a fixed radius $a>0$ so that
\[
 \sup_{\|U-W_q\|_X\le a}\|I-B_q D F_0(U)\|\le\tfrac14.
\]
For $0\le\sigma\le ce^{-C_0p}$, reducing $c$ if needed,
\[
 \|B_q F_\sigma(W_q)\|_X\le a/2,\qquad
 \sup_{\|U-W_q\|_X\le a}\|I-B_q D F_\sigma(U)\|\le\tfrac12.
\]
The contraction $U\mapsto U-B_qF_\sigma(U)$ gives a positive solution and a uniformly bounded inverse derivative. Radial uniqueness identifies it with the branch.

Differentiating the fixed-point equation twice in \(\sigma\)
and applying the uniform inverse bound gives, with some
\(C_1>0\),
\[
 |C'(\sigma)|+|C''(\sigma)|\le C e^{C_1p},\qquad C(0)=C_q.
\]
Here the quadratic terms in the first profile derivative
are again bounded by an exponential in \(p\).
The linearized scaling identity in the proof of
Theorem~\ref{thm mixture LN fold} gives \(C'(0)=A(q,p)\).
This is bounded below by a positive constant for \(p\ge P_0\):
the coefficient in parentheses is uniformly positive,
and \(W_q\) is uniformly larger than one on a fixed ball
about the origin. The last property follows from
\(W_{q_c}(0)>1\), by the equation at its maximum and
continuity in \(q\).

Choose \(L>0\) sufficiently large. For
\(0\le\sigma\le e^{-Lp}\), \(C\) is bounded above and below
by positive constants, \(C'(\sigma)\ge c>0\), and
\[
 \frac{d}{d\sigma}\left(\sigma\frac{C'(\sigma)}{C(\sigma)}\right)
   =\frac{C'}{C}
       +\sigma\left(\frac{C''}{C}-\frac{(C')^2}{C^2}\right)
   \ge c_1>0 .
\]
These inequalities follow from \(\sigma e^{2C_1p}\) being
uniformly small. Increasing \(L\) also gives, uniformly
on this interval as \(p\to\infty\),
\(C(\sigma)=C_q(1+o(1))\) and
\(C'(\sigma)=A(q,p)(1+o(1))\).
Since \(c_2p\le b_p\le C_2p\) for \(p\ge P_0\), choose
\(\omega_0\in(0,1)\) small and fixed so that
\(\omega_0^{b_p}\le e^{-Lp}\). We can also ensure
\(\omega_0<\omega_*\) uniformly, by evaluating
\(2F(t)/t^2\) at \(t=1/2\).
The logarithmic slope
\[
 \frac{\omega M'(\omega)}{M(\omega)}
       =-\delta+b_p\,\sigma\frac{C'(\sigma)}{C(\sigma)}
\]
is strictly increasing as a function of \(\sigma\) in the
low-frequency region. Its limit at zero is \(-\delta<0\).
At \(\omega_0\) the positive term is at least
\(c_3 b_p\omega_0^{b_p}\ge c_4 e^{-K_0p}\) for some \(K_0>0\).
Consequently there is exactly one zero on \((0,\omega_0)\),
and it is nondegenerate, if
\(\delta\le \tfrac12 c_4 e^{-K_0p}\).

\emph{The rest of the frequency interval.}
Let \(u=u_\omega\), \(\omega\ge\omega_0\).
The origin inequality and mechanical energy give, uniformly in $p$,
\[
 u(0)^{q-1}-u(0)^{p-1}>\omega,\qquad
 0<u<1,\quad u(0)\ge c_5,\quad \omega\le1,\quad |u'|\le C.
\]
Lemma~\ref{lem separated pohozaev} gives $K_\#>0$ and $K_\#\ge(n+2-2ry)^2/16$. The coefficient of $\eta^2$ is
\[
 \frac{ry}{4}[P_p(u)-n(q-q_c)(q-1)u^{q-1}],\qquad
 P_p(t)=n(p-q_c)(p-1)t^{p-1}.
\]
As in Theorem~\ref{thm mixture LN fold}, choose $\tau>0$ small and $R$ with $u(R)=\tau$. Since $a(t)=t^{q-1}-t^{p-1}$ is uniformly bounded and $a(t)\le\omega_0/2$ on $[0,2\tau]$, Harnack's inequality and the gradient bound give a uniformly large $R$ and a fixed collar $[R-\ell,R]$. Exterior comparison yields
\[
 \tau\le u\le2\tau\quad(R-\ell\le r\le R),\qquad
 0<k\le y(r)\le K_0,\quad K_\#\gtrsim ry\quad(r\ge R-\ell).
\]
All constants are independent of $p$.

On the core and the collar, \(P_p(u)\ge c_6\tau^{p-1}\).
The trace estimate on the collar and the weighted
tail inequality of Theorem~\ref{thm mixture LN fold}
therefore give
\[
 \int_0^\infty w\,ry\,u^{q-1}\eta^2\,dr
 \le C\tau^{-(p-1)}
       \left(\int_0^\infty wK_\#(\eta')^2\,dr+
             \int_0^R w\,ry\,P_p(u)\eta^2\,dr\right).
\]
Indeed the derivative cost has a uniform coefficient,
whereas controlling the collar trace by the positive
potential costs at most \(C\tau^{-(p-1)}\).
The same bound controls the core because \(u^{q-1}\le1\).
It follows that the adverse term in the quadratic form
is absorbed with a strict margin for
\(q-q_c\le c_7\tau^{p-1}\). The remaining derivative and
core terms imply strict positivity on the radial mass tangent
space by the density argument following
Lemma~\ref{lem radial mass tangent}. The slope is therefore
positive for all \(\omega\in[\omega_0,\omega_*)\).

Since \(\delta\) is comparable to \(q-q_c\), both frequency
estimates hold in \eqref{eq exponential single minimum wedge}
with constants depending only on \(n\). For \(p\le P_0\)
reduce \(a_n\) and apply Theorem~\ref{thm uniform double fold}
and Corollary~\ref{cor LN higher uniform}.
At both frequency endpoints the mass tends to infinity.
At zero this follows from the pure-power rescaling, since
\(q_c<q<q_1<2^\ast-1\); the other endpoint follows from
\cite[Theorem~4]{Lewin-Nodari-2020}.
Nonpositive frequencies are excluded as in
Theorem~\ref{thm mixture LN fold}. This proves the exact
solution counts.

Finally at the low-frequency zero,
\(\delta=b_p\omega_{\rm m}^{b_p}C'(\sigma_{\rm m})/C(\sigma_{\rm m})\).
The uniform estimates for \(C,C'\) give
\eqref{eq large p turning equivalent}. The pure-power
profiles converge uniformly to \(W_{q_c}\), and their
masses are bounded. Bounding the integral of \(W_q^{p+1}\)
above by \(W_q(0)^{p-1}\|W_q\|_2^2\) and below by
its integral on a small fixed ball gives

\[
 p^{-1}\log A(q,p)\to\log W_{q_c}(0).
\]

Taking logarithms in \eqref{eq large p turning equivalent}
and using \(b_p/p\to1/(q_c-1)\) finishes the proof.
\end{proof}
\endgroup

\section{Constraints on interior critical frequencies}

\begingroup\color{black}
\subsection{An exact slope criterion in every dimension}

\begin{theorem}[Projected slope for \(n\ge2\)]
\label{thm all dim slope criterion}
Let \(1<q<p\) and let \(u=u_\omega\) be the centered positive
double-power profile at any admissible frequency. Write
\(\mathfrak q(h,k)=\langle L_+h,k\rangle\) in the radial sector,
\(\mathfrak q(h)=\mathfrak q(h,h)\),
\(Y=x\cdot\nabla u\), \(D=Y+nu/2\), and \(T=\|\nabla u\|_2^2\).
Set
\[
 \begin{gathered}
 \mathcal H=\{h\in H^1_{\rm rad}:\langle u,h\rangle=0,\
                                 \mathfrak q(Y,h)=0\},\\
 S=\sup_{0\ne h\in\mathcal H}\frac{\mathfrak q(D,h)^2}{T\mathfrak q(h)},
 \qquad
 V=2-\ell_q+
     \frac{(\ell_p-\ell_q)\ell_p}{p+1}
                       \frac{\int u^{p+1}}{T},
 \qquad \ell_s=\tfrac n2(s-1).
 \end{gathered}
\]
Then \(\mathfrak q\) is coercive on \(\mathcal H\), \(S>0\), and
\begin{equation}\label{eq all dim projected slope}
 M'(\omega)=\frac{n^2 M(\omega)^2}{T}
                 \frac{V-S}{4+(n-2)(V-S)},
 \qquad 4+(n-2)(V-S)>0 .
\end{equation}
Thus every turning point satisfies \(V=S>0\). In particular,
if \(q>1+4/n\), then every turning point satisfies
\begin{equation}\label{eq all dim strict virial}
 \frac{\int u^{p+1}}{T}>
     \frac{(\ell_q-2)(p+1)}{(\ell_p-\ell_q)\ell_p}.
\end{equation}
The criterion holds also for Sobolev-supercritical focusing
powers at positive frequencies.
\end{theorem}

\begin{proof}
The radial \(L_+\) is invertible and has exactly one negative
direction. The nondegeneracy follows from
\cite[Theorem~2]{Lewin-Nodari-2020}. For the index one may
use the variational characterization and index argument in
\cite[Lemma~4.1 and Section~4.5]{Lewin-Nodari-2020}.
Write \(z=\partial_\omega u_\omega\), so \(L_+z=-u\).
The dilation identities and the second derivative under
mass-preserving scaling give
\[
 \begin{gathered}
 \mathfrak q(Y)=-(n-2)T,\qquad
 \mathfrak q(Y,D)=2T,\qquad \mathfrak q(D)=TV,\\
 \mathfrak q(Y,z)=nM,\qquad
 \mathfrak q(D,z)=0,\qquad \mathfrak q(z)=-M'.
 \end{gathered}
\]
Here \(M=Q(u)\), and the formula for \(V\) uses the first
variation under the same mass-preserving scaling.

For \(n>2\), let \(\mathcal K=\{h:\mathfrak q(Y,h)=0\}\).
Since \(\mathfrak q(Y)<0\), the form is coercive on
\(\mathcal K\). Indeed, decompose \(h\) and \(Y\) into the
negative eigenspace and the positive spectral subspace.
By Cauchy--Schwarz, the negative contribution to
\(\mathfrak q(h)\) for \(h\in\mathcal K\) is bounded by its
positive contribution times the ratio of the positive to the
absolute negative contribution of \(Y\). This ratio is
strictly less than one, and the positive spectral gap and
bounded potential give \(H^1\) coercivity.
Set \(D^\sharp=D+2Y/(n-2)\) and
\(z^\sharp=z+nMY/((n-2)T)\). Both belong to \(\mathcal K\).
On \(\mathcal K\), \(\mathfrak q(z^\sharp,h)=-\langle u,h\rangle\),
so the \(\mathfrak q\)-orthogonal complement of
\(\mathcal H\) in \(\mathcal K\) is spanned by \(z^\sharp\).
The projection of \(D^\sharp\) onto \(\mathcal H\) has
squared norm \(TS\). Subtracting this projection and
using \(\mathfrak q(D^\sharp,z^\sharp)=2nM/(n-2)\) gives
\[
 T\left(\frac4{n-2}+V-S\right)
 =\frac{(2nM/(n-2))^2}{n^2M^2/((n-2)T)-M'},
\]
with positive denominator. This gives
\eqref{eq all dim projected slope}.

For \(n=2\), \(Y\) is a nonzero null direction and
\(\langle u,Y\rangle=-2M\ne0\).
The form is nonnegative on the form-orthogonal complement
of \(Y\) and its radical there is the span of \(Y\).
Indeed, write the radial form as one negative square and
a positive form on the positive spectral subspace. Then
the assertion follows from Cauchy--Schwarz on that positive
subspace, with equality precisely for multiples of \(Y\).
The space \(\mathcal H\) intersects that radical trivially,
and the restriction is coercive. To verify the latter claim,
suppose a sequence in \(\mathcal H\) of unit \(H^1\) norm
has form norm tending to zero. Its weak limit belongs to
\(\mathcal H\) and, by compactness of multiplication by the
decaying potential in the form, has nonpositive form value.
It is therefore zero. The potential term then tends to zero
along the sequence, which contradicts unit norm because
\(\omega>0\).

Now
\[
 H=D-\tfrac{T}{M}z-\tfrac{T M'}{2M^2}Y
\]
belongs to \(\mathcal H\). It represents the functional
\(\mathfrak q(D,\cdot)\) on \(\mathcal H\), because its
difference from \(D\) is a linear combination of \(z\) and \(Y\).
The vector \(D-\tfrac{T}{M}z\) is form-orthogonal to \(Y\),
so the last term in \(H\) contributes zero to its squared
form norm. Thus \(TS=\mathfrak q(H)=TV-(T/M)^2 M'\),
which is \eqref{eq all dim projected slope} for \(n=2\).

For strictness in both cases put \(a(t)=t^{q-1}-t^{p-1}\)
and \(B(t)=4a(t)-nt a'(t)\). Let \(\phi(u)\) be the residual
of \(B(u)\) after projection onto \(1,a(u)\) in \(L^2(u^2\,dx)\).
The identities \(L_+Y=2u(a(u)-\omega)\) and
\(L_+D=u(B(u)/2-2\omega)\) give \(h=u\phi(u)\in\mathcal H\)
and \(\mathfrak q(D,h)=\tfrac12\int u^2\phi(u)^2>0\).
The strict inequality follows because \(1,a,B\) are linearly
independent for \(p>q\).
This gives \(S>0\) and \eqref{eq all dim strict virial}.
\end{proof}
\endgroup

\begingroup\color{black}
\subsection{Spectral constraints and amplitude bounds at turning points}

\begin{corollary}[Necessary conditions at critical frequencies]
\label{cor spectral turning amplitude}
Let $n\ge2$, $1+4/n<q<p$, and suppose $M'(\omega)=0$ at an admissible
frequency. Put $u=u_\omega$, $z=\partial_\omega u_\omega$, and
\[
 B_q=\int u^{q+1},\qquad B_p=\int u^{p+1},\qquad
 R_{n,q,p}=\frac{(q-1)[n(q-1)-4](p+1)}
 {(p-1)[n(p-1)-4](q+1)}.
\]
Then
\begin{equation}\label{eq turning amplitude ratio}
 \frac{B_p}{B_q}>R_{n,q,p},\qquad
 \|u\|_\infty>R_{n,q,p}^{1/(p-q)}.
\end{equation}
Moreover, on the real radial mass tangent space
$\mathcal T=\{h\in H^1_{\rm rad}:\langle u,h\rangle=0\}$,
\[
 \mathfrak q(h)\ge0,\qquad
 \{h\in\mathcal T:\mathfrak q(h)=0\}=\operatorname{span}\{z\}.
\]
The frequency derivative satisfies the exact moment identities
\begin{equation}\label{eq turning power moments}
 \int u^p z=\frac{n(q-1)-4}{2(p-q)}M,\qquad
 \int u^q z=\frac{n(p-1)-4}{2(p-q)}M.
\end{equation}
\end{corollary}

\begin{proof}
With $a=n(q-1)/2$, $b=n(p-1)/2$, the mass-preserving
Pohozaev identity reads
\[
 T=\frac{a}{q+1}B_q-\frac{b}{p+1}B_p.
\]
Substitution in \eqref{eq all dim strict virial} gives
\[
 \frac{b(b-2)}{p+1}B_p>\frac{a(a-2)}{q+1}B_q.
\]
Since $B_p\le\|u\|_\infty^{p-q}B_q$, this proves
\eqref{eq turning amplitude ratio}.

For the spectral assertion, $L_+z=-u$ and $\langle u,z\rangle=0$ imply
$\mathfrak q(z,h)=0$ for $h\in\mathcal T$. If some $h\in\mathcal T$
satisfied $\mathfrak q(h)<0$, choose a radial $k$ with
$\mathfrak q(z,k)\ne0$ and subtract a multiple of $h$ to arrange
$\mathfrak q(h,k)=0$. The form on $\operatorname{span}\{z,k\}$ has matrix
\[
 \begin{pmatrix}0&\mathfrak q(z,k)\\
 \mathfrak q(z,k)&\mathfrak q(k)\end{pmatrix},
\]
whose determinant is negative. Together with $h$ this gives two
negative directions, contradicting the radial index one. Thus $\mathfrak q|_{\mathcal T}\ge0$. By polarization and radial invertibility,
\[
 h\in\mathcal T,\quad \mathfrak q(h)=0
 \ \Longrightarrow\ L_+h=\mu u\ \Longrightarrow\ h=-\mu z.
\]
Conversely, $z\in\mathcal T$ and $\mathfrak q(z)=-\langle u,z\rangle=0$.

Finally, put $A_j=\int u^jz$ for $j=q,p$. Pairing $L_+z=-u$ with
$u$ and with $2u/(q-1)+x\cdot\nabla u$ gives
\[
 \begin{aligned}
 (q-1)A_q-(p-1)A_p&=2M,\\
 \omega M'&=\left(\frac2{q-1}-\frac n2\right)M
             +\frac{p-q}{q-1}A_p.
 \end{aligned}
\]
Setting $M'=0$ yields \eqref{eq turning power moments}.
\end{proof}

\begin{remark}
The ratio bound in \eqref{eq turning amplitude ratio} is equivalent to the strict virial bound; its amplitude consequence excludes small-amplitude turning points. Differentiating $L_+z=-u$ gives
\[
 M''=3\|z\|_2^2-\int
 \bigl(q(q-1)u^{q-2}-p(p-1)u^{p-2}\bigr)z^3.
\]
Indeed, writing $y=\partial_\omega^2u$, one has
\[
 L_+y=-2z+f''(u)z^2,\qquad
 M''=\|z\|_2^2-\langle z,L_+y\rangle.
\]
The differentiations are local in $\omega>0$; radial invertibility and exponential decay justify the pairings. If both endpoint masses diverge, the implication
\[
 M'(\omega)=0\ \Longrightarrow\ M''(\omega)>0
\]
would yield a unique nondegenerate global minimum. This implication remains open in the general supercritical regime.
\end{remark}

\subsection{A frequency bound for the increasing branch}

\begin{theorem}[An explicit exclusion of high-frequency turning points]
\label{thm explicit upper general}
Let \(n\ge2\), \(q_c=1+4/n<q<5\), and
\(p>q\). Write \(a(t)=t^{q-1}-t^{p-1}\),
\[
 G(t)=\frac{2t^{q-1}}{q+1}-\frac{2t^{p-1}}{p+1},
 \qquad \omega_*=\max_{t>0}G(t).
\]
Let \(t_G\) maximize \(G\), and put
\[
 t_0=\left(\frac{q-q_c}{p-q_c}\right)^{1/(p-q)},\qquad
 \gamma=\frac{(q-1)(5-q)}{(q+1)n(q-q_c)}.
\]
Then \(t_0<t_G\). Choose any \(t_1\in(t_0,t_G)\).
At an admissible frequency \(\omega>G(t_1)\) one has \(M'(\omega)>0\)
if
\begin{equation}\label{eq explicit high criterion}
 \frac{2(n-1)\sqrt{\omega-G(t_0)}}{\omega_*-\omega}
     \int_{t_0}^{t_1}t\sqrt{\omega-G(t)}\,dt
 \ \ge\ 1+\frac{1}{2\gamma}.
\end{equation}
In particular \(M'(\omega)>0\) for
\(\omega_{\rm hi}\le\omega<\omega_*\), where
\begin{equation}\label{eq explicit high cutoff}
 \begin{aligned}
 \omega_{\rm hi}&=\omega_*-\min\left\{\frac{d_1}{2},
 \frac{(n-1)(t_1^2-t_0^2)\sqrt{d_0 d_1}}
      {2(1+1/(2\gamma))}\right\},\\
 d_i&=\omega_*-G(t_i),\qquad i=0,1 .
 \end{aligned}
\end{equation}
The bound involves only the exponents and the choice of \(t_1\).
\end{theorem}

\begin{proof}
Write \(B(t)=4a(t)-nt a'(t)\). Its positive zero is \(t_0\).
The identity \(t_G^{p-q}=(q-1)(p+1)/((p-1)(q+1))\)
gives \(t_0<t_G\), since the function
\((s-q_c)(s+1)/(s-1)\) is strictly increasing for \(s>q_c\).
Also \(B'(t)>0\) for \(t\ge t_0\) and \(B(t)<0\) for
\(0<t<t_0\).

Use the second square completion from the proof of
Theorem~\ref{thm LN mixtures low dim}. In the notation of
Lemma~\ref{lem separated pohozaev}, its coefficient is
\[
 K_2=\frac{6\dot b-r^2u a'(u)}4,\qquad b=-ru'/u.
\]
The Pohozaev estimate gives \(\dot b>0\) and
\(r^2u a'(u)\le(q+1)\dot b\) where \(a'(u)\ge0\).
Thus \(K_2>0\) everywhere for \(q<5\). On \(0<u\le t_0\),
the same estimate gives the more precise bound
\[
 4K_2\ \ge\ r^2\bigl[6(a(u)-G(u))-u a'(u)\bigr]
              \ \ge\ \gamma r^2|B(u)|.
\]
For the last inequality, divide the bracket and \(-B(u)\)
by \(u^{q-1}\). Each is affine in \(s=u^{p-q}\).
At \(s=0\) the two sides of the comparison are equal by
the definition of \(\gamma\). At \(u=t_0\), the bracket
is strictly positive. If \(a'(t_0)\ge0\), this follows
from \(a-G\ge t a'/(q+1)\) and \(a(t_0)>G(t_0)\).
If \(a'(t_0)<0\), it follows from \(a(t_0)>G(t_0)\).
The comparison then holds on the entire interval.

Let \(R\) be the radius where \(u(R)=t_0\). On \(r<R\)
the potential term \(-r(B(u))'/4\) in the radial
mass-tangent form is positive. On \(r>R\), integrate that
term by parts with \(x=\log r\), \(X=\dot\eta\) and
\(\mathcal W=w/r\). The boundary term vanishes because
\(B(t_0)=0\) and the tangent tests have compact support.
The tail potential becomes
\[
 \int_{\log R}^\infty\mathcal W r^2
       \left[\frac{B(u)(n-2b)}4\eta^2+
                    \frac{B(u)}2\eta X\right]dx.
\]
Completing a square with \(K_2 X^2\) leaves the coefficient
\[
 \frac{r^2|B(u)|(2b-n)}4
                 -\frac{r^4B(u)^2}{16 K_2}
\]
in front of \(\eta^2\). If \(b(R)\ge n/2+1/(2\gamma)\),
this coefficient is positive for \(r>R\), since \(b\)
is strictly increasing. Together with the positive core
term this gives strict positivity of the radial tangent
form by the density argument following
Lemma~\ref{lem radial mass tangent}. Hence \(M'>0\).

It remains to bound \(b(R)\) using only the frequency.
The mechanical energy
\(e=\tfrac12u'^2+\tfrac12u^2(G(u)-\omega)\) satisfies
\(e'=-(n-1)u'^2/r\) and \(e(\infty)=0\).
In particular \(G(u(0))>\omega\), so \(u(0)>t_1\).
The equation at the origin gives \(a(u(0))>\omega>0\)
and hence \(u(0)<1\). Therefore
\[
 \frac{\omega_*-\omega}{2}\ge e(0)
  \ge\frac{n-1}{R}\int_{t_0}^{t_1}t\sqrt{\omega-G(t)}\,dt .
\]
Here the lower bound integrates the dissipation over the
layer \(t_0\le u\le t_1\), using \(u'^2\ge u^2(\omega-G(u))\).
The strict positivity of the local Pohozaev function gives
\(b(R)^2-(n-2)b(R)>R^2(\omega-G(t_0))\), and consequently
\[
 b(R)>\frac{n-2}{2}+R\sqrt{\omega-G(t_0)}.
\]
The criterion \eqref{eq explicit high criterion} now implies
the required bound for \(b(R)\). If
\(\omega_*-\omega\le d_1/2\), the two square-root factors in
\eqref{eq explicit high criterion} are bounded below by
\(\sqrt{d_0/2}\) and \(\sqrt{d_1/2}\), respectively. Integrating
\(t\) explicitly gives \eqref{eq explicit high cutoff}.
\end{proof}

\subsection{An explicit interior interval for all critical frequencies}

\begin{theorem}[Low-frequency exclusion and compactness of the critical set]
\label{thm explicit lower general}
Let \(n\ge3\), \(q_c<q<q_{\mathrm S}\), and \(p>q\).
With \(\ell_s=n(s-1)/2\), put
\[
 A_s=\frac{\ell_s}{s+1},\qquad
 b=\frac{\ell_q-2}{(\ell_p-\ell_q)A_p},\qquad
 a_0=\left(\frac{A_q b}{1+A_p b}\right)^{1/(p-q)}.
\]
Define
\[
 \theta_s=\frac{2n-(n-2)(s+1)}4,\qquad
 \kappa=2\theta_q,\qquad
 C_n=\frac{(n-2)|\mathbb S^{n-1}|n^{(n-2)/2}}4,
\]
and put \(H_0=\frac{n-2}{2n}(C_n a_0^\kappa)^{-2/(n-2)}\).
Fix any nonnegative Schwartz function \(v\) with
\(\int|\nabla v|^2=1\), and write
\(J_s=\int v^{s+1}/(s+1)\) and \(Q(v)=\frac12\int v^2\).
An explicit lower cutoff is
\begin{equation}\label{eq general low frequency cutoff}
 \begin{aligned}
 x_0&=\max\left\{1,
        \left(\frac{4J_p}{J_q}\right)^{1/(\theta_q-\theta_p)},
        \left(\frac{2H_0}{J_q}\right)^{1/\theta_q}\right\},\
 \omega_{\rm lo}&=\frac{J_q}{4Q(v)}x_0^{\theta_q-1}.
 \end{aligned}
\end{equation}
Then \(M'(\omega)<0\) for \(0<\omega\le\omega_{\rm lo}\).
In particular every critical frequency belongs to
\((\omega_{\rm lo},\omega_{\rm hi})\), where
\(\omega_{\rm hi}\) is given by \eqref{eq explicit high cutoff}.
There is at least one critical frequency.
For a choice depending only on \(n\), take
\(v(x)=(n\pi^{n/2}/2)^{-1/2}e^{-|x|^2/2}\). Then
\[
 Q(v)=\frac1n,\qquad
 J_s=\frac{(2\pi/(s+1))^{n/2}}
           {(s+1)(n\pi^{n/2}/2)^{(s+1)/2}}.
\]
\end{theorem}

\begin{proof}
Write \(T=\|\nabla u_\omega\|_2^2\),
\(P_s=\int u_\omega^{s+1}\), and \(a=u_\omega(0)\).
The mass-preserving Pohozaev identity is
\(T=A_qP_q-A_pP_p\). Since \(P_p\le a^{p-q}P_q\), when
\(a\le a_0\) we obtain
\[
 \frac{P_p}{T}\le
 \frac{a^{p-q}}{A_q-A_p a^{p-q}}\le b .
\]
Theorem~\ref{thm all dim slope criterion} then implies
\(M'<0\), including at equality.

To bound the peak, use the radial equation
\((r^{n-1}u')'\ge -a^q r^{n-1}\), which follows from
\(0<u\le a\). Integration gives \(u(r)\ge a-a^qr^2/(2n)\).
Thus at \(R=\sqrt n\,a^{-(q-1)/2}\), one has \(u(R)\ge a/2\).
Cauchy--Schwarz on \([R,\infty)\) yields
\[
 T\ge (n-2)|\mathbb S^{n-1}|R^{n-2} u(R)^2\ge C_n a^\kappa .
\]
Since \(\kappa>0\), it suffices to show \(T\le C_n a_0^\kappa\).

For this purpose let \(F(t)=t^{q+1}/(q+1)-t^{p+1}/(p+1)\)
for \(t\ge0\), and set
\[
 H(\omega)=\sup_{\int |\nabla w|^2=1}
        \int \bigl(F(|w|)-\omega |w|^2/2\bigr),
 \qquad w\in H^1\cap L^{p+1}.
\]
A large-ball trial at an amplitude with $F(t)>\omega t^2/2$, followed by dilation, gives $H(\omega)>0$. Write $J(w)=\int(F(|w|)-\omega |w|^2/2)$. On the gradient constraint,
\[
 \int|w|^{q+1}\lesssim \left(\int w^2\right)^{\theta_q},
 \qquad 0<\theta_q<1.
\]
Hence maximizing sequences are bounded in $H^1\cap L^{p+1}$. Modulus, rearrangement and spatial stretching give a nonnegative radial maximizing sequence with gradient norm one. Radial compactness in $L^{q+1}$ and lower semicontinuity of the negative terms give a limit $w$ with
\[
 J(w)\ge H(\omega)>0,\qquad 0<\|\nabla w\|_2^2\le1.
\]
If $a=\|\nabla w\|_2^2<1$, the stretch $w(\cdot/a^{-1/(n-2)})$ has gradient norm one and integral $a^{-n/(n-2)}J(w)>H(\omega)$, a contradiction. Thus $w$ is an optimizer. Since
\[
 (F(t)-\omega t^2/2)'=t^q-t^p-\omega t<0\quad(t\ge1),
\]
clipping at one and stretching if necessary show $0\le w\le1$.

Varying \(w\) in a compactly supported smooth direction and
restoring the constraint by spatial dilation gives
\[
 -\lambda\Delta w+\omega w=w^q-w^p,qquad
 \lambda=\frac{2nH(\omega)}{n-2}.
\]
Indeed the constraint restoration multiplies the integral
of the perturbed profile by the perturbed squared gradient norm
to the power \(-n/(n-2)\). One may take signed perturbations with
the even potential \(F(|w|)\). The bounded nonzero optimizer is
strictly positive by the strong maximum principle. By
fixed-frequency uniqueness \cite{Lewin-Nodari-2020},
\(w(\sqrt\lambda\,\cdot)=u_\omega\) up to translation. Hence
\[
 T=\left(\frac{2nH(\omega)}{n-2}\right)^{-(n-2)/2}.
\]
In particular \(H(\omega)\ge H_0\) implies the desired peak bound.

The trial \(v_\lambda(x)=\lambda^{(n-2)/2}v(\lambda x)\)
preserves the gradient norm. Writing \(x=\lambda^{-2}\), it gives
\[
 H(\omega)\ge J_q x^{\theta_q}-J_p x^{\theta_p}-\omega Q(v)x .
\]
At \(x=x_0\) the two subtracted terms are each at most
\(J_q x_0^{\theta_q}/4\) for \(\omega\le\omega_{\rm lo}\),
by \eqref{eq general low frequency cutoff}. This proves
\(H(\omega)\ge H_0\). The same trial bound would give a positive
integral at \(\omega=\omega_*\) if \(\omega_{\rm lo}\ge\omega_*\),
contradicting \(2F(t)\le\omega_*t^2\). Finally
\(q<q_{\rm S}\le5\), so Theorem~\ref{thm explicit upper general}
applies. Opposite strict slopes at the two cutoffs give the
conclusions.
\end{proof}

\begin{corollary}[Where additional critical points can arise]
\label{cor critical points continuation}
Under the hypotheses of Theorem~\ref{thm explicit lower general},
the number of critical frequencies is finite and uniformly
bounded on compact subsets of the exponent region
\(q_c<q<q_{\rm S}\), \(p>q\). In the open set of exponent
pairs for which all critical frequencies are nondegenerate,
the number is odd and locally constant. In particular, along
any continuous path in this region from the known one-minimum
range to a pair with multiple critical frequencies there must
be an interior degeneracy \(M'=M''=0\).
\end{corollary}

\begin{proof}
Use the normalized frequency \(s=\omega/\omega_*\).
The lower cutoff is continuous in \((q,p)\) for fixed \(v\).
The upper cutoff is continuous if \(t_1=(t_0+t_G)/2\)
is used in \eqref{eq explicit high cutoff}. On each compact
exponent set, these cutoffs confine all critical frequencies
to a fixed compact subinterval of \(0<s<1\).

Rescale to unit linear frequency:
\[
 U=G[(U^q-U^p)/\omega],\qquad G=(-\Delta+1)^{-1},
 \qquad U\asymp\phi=(1+r)^{-(n-1)/2}e^{-r}.
\]
The last estimate follows from exterior barriers and the positive source, as in Corollary~\ref{cor LN higher uniform}. In a relative neighborhood $\|h/U\|_\infty<1$, the binomial series
\[
 (U+h)^a=U^a\sum_{j\ge0}\binom aj(h/U)^j\quad(a=q,p)
\]
gives analyticity in the profile. Exponent derivatives add logarithms, absorbed by the stronger source weight since $q>1$. The derivative
\[
 I-\omega^{-1}G[(qU^{q-1}-pU^{p-1})\,\cdot]
\]
is invertible by compactness and radial nondegeneracy. The weighted implicit function theorem gives smooth dependence in $(s,q,p)$ and analyticity in $s$ at fixed exponents, also in $L^2$ since $\phi\in L^2$.

At fixed exponents, analyticity and the strict endpoint signs imply finitely many zeros of $g=\partial_s M$ in the compact interior interval. If $s_i$ is a zero of order $k_i$, choose disjoint intervals $I_i$ with
\[
 \inf_{I_i}|\partial_s^{k_i}g|>0,\qquad
 \inf_{I\setminus\bigcup_i I_i}|g|>0,
\]
where $I$ is the compact frequency interval. These bounds persist locally in the exponents. Rolle's theorem gives at most $k_i$ distinct zeros in $I_i$; a finite parameter cover gives the uniform count. Simple zeros persist by the implicit function theorem and alternate between minima and maxima, starting and ending with a minimum. Hence a change in count requires $M'=M''=0$ in the interior.

\end{proof}

\subsection{The full mass curve in the logarithmic limit}

\begin{theorem}[Turning points and solution counts under coalescence]
\label{thm full log transfer}
Fix \(n\ge2\) and \(q_c<q<\min\{5,2^\ast-1\}\).
For \(\varepsilon\ge0\), let \(v_{\varepsilon,\varpi}\) be
the centered positive solution for the divided nonlinearity
\[
 f_\varepsilon(t)=t^q\frac{1-t^\varepsilon}{\varepsilon}
 \quad(\varepsilon>0),\qquad f_0(t)=-t^q\log t
 \quad(t>0).
\]
Write \(\varpi_{*,\varepsilon}\) for the upper endpoint of
its frequency interval and set
\[
 m_\varepsilon(s)=Q(v_{\varepsilon,s\varpi_{*,\varepsilon}}),
 \qquad 0<s<1 .
\]
Then \(m_\varepsilon\to m_0\) in every \(C^k\) norm on compact
subintervals of \((0,1)\). All critical points lie in a common
compact subinterval for \(\varepsilon\ge0\) sufficiently small,
and \(m_\varepsilon(s)\to\infty\) at both endpoints uniformly for
such \(\varepsilon\). In particular:
\begin{itemizeminus}
\item The global minimum masses converge to the minimum of
\(m_0\). Every limit of normalized minimizing frequencies
minimizes \(m_0\). If all critical points of \(m_0\) are
nondegenerate, then for sufficiently small \(\varepsilon>0\)
each continues to exactly one critical point of the same type,
and these are all the critical points.
\item At each regular mass \(c>0\) of the logarithmic branch,
the two exponents \(q\) and \(q+\varepsilon\), for all sufficiently
small \(\varepsilon>0\), give exactly as many positive normalized
solutions at mass \(\varepsilon^{-n/2}c\) as the logarithmic
equation gives at mass \(c\), up to translation. Here regular
means \(m_0'(s)\ne0\) at every solution of \(m_0(s)=c\).
The corresponding centered profiles converge in \(H^1\)
after dividing out the spatial rescaling.
\end{itemizeminus}
\end{theorem}

\begin{proof}
Set \(a_\varepsilon(t)=f_\varepsilon(t)/t\) and
\(G_\varepsilon(t)=2t^{-2}\int_0^t f_\varepsilon(v)\,dv\).
The log-branch uniqueness and nondegeneracy argument in
Theorem~\ref{thm uniform double fold} applies to the present
fixed \(q\): the function
\(-x-\varpi e^{-(q-1)x}\) is strictly concave and its logarithmic
derivative on the positive interval is strictly decreasing.
The hypotheses on the smaller-amplitude interval follow from
monotonicity of \(a_0\) there. This gives uniqueness and radial
invertibility by \cite[Theorem~1]{Lewin-Nodari-2020}, and
\(\max G_0>\varpi>0\) gives existence. The same holds for
\(\varepsilon>0\) by fixed-frequency uniqueness of the double
power. The profiles take values in \((0,1)\) by the origin equation
and radial decrease.

The maximizer \(t_{G,\varepsilon}\) of \(G_\varepsilon\)
has the limit \(\exp[-2/(q^2-1)]\) by the explicit
double-power formula. In particular the upper frequencies
converge to \(\varpi_{*,0}=\max G_0>0\), and they depend smoothly
on \(\varepsilon\) at zero by the nondegenerate maximum.
At each interior normalized frequency, rescale so that the
linear coefficient is one and apply the weighted radial
implicit function theorem as in Corollary~\ref{cor critical points continuation}.
The nonlinear source depends smoothly on \(\varepsilon\)
at zero, using the formula
\[
 f_\varepsilon(t)=-t^q\log t\int_0^1t^{\theta\varepsilon}\,d\theta .
\]
Extra logarithms from exponent differentiation are absorbed by
the stronger source weight since \(q>1\). Radial nondegeneracy
gives the inverse, and the weighted resolvent gives dependence
in \(H^1\). Applying the argument on compact frequency
intervals proves the claimed \(C^k\) convergence of the masses.

For the lower endpoint, the weighted implicit function theorem at $W_q$ gives, for small $z,\varepsilon$,
\[
 0<c\le C(q,\varepsilon,z)=Q(W)\le C_1,
 \qquad |C_z|\le C_1.
\]
The leading term of \eqref{eq uniform log slope} is $-n(q-q_c)/2<0$, so the slope is uniformly negative for small $z$. The frequency $\varpi(z)$ is increasing there, and at fixed small $z$ it is positive and continuous in $\varepsilon$ at zero. Thus the exclusion is uniform in normalized frequency. With $\eta=q-q_c>0$,
\[
 Q(v_{\varepsilon,\varpi})=C(q,\varepsilon,z)(z+\varepsilon)^{n/2}
 (1+\varepsilon/z)^{n\eta/(2\varepsilon)},
\]

with exponential interpretation of the last factor at zero
exponent difference. Choose \(0<\varepsilon_0<\eta\).
The function \(\varepsilon\mapsto
\log(1+\varepsilon/z)/\varepsilon\) decreases for
\(\varepsilon\ge0\). Thus, for
\(0\le\varepsilon\le\varepsilon_0\), the mass is bounded below
by a positive constant times
\(z^{n/2}(1+\varepsilon_0/z)^{n\eta/(2\varepsilon_0)}\),
which tends to infinity as \(z\downarrow0\).

For the upper slope exclusion divide
\eqref{eq explicit high cutoff} by \(\varepsilon>0\).
It is then the same formula with \(G_\varepsilon\) and
\(\varpi_{*,\varepsilon}\). Its amplitude parameters satisfy
\[
 t_{0,\varepsilon}=\left(\frac{q-q_c}{q+\varepsilon-q_c}\right)^{1/\varepsilon}
 \longrightarrow e^{-1/(q-q_c)}
 < e^{-2/(q^2-1)}=t_{G,0}.
\]
Taking \(t_{1,\varepsilon}=(t_{0,\varepsilon}+t_{G,\varepsilon})/2\)
therefore gives a limiting cutoff strictly below
\(\varpi_{*,0}\). The log equation satisfies the same strict
slope bound. Indeed its local Pohozaev quantity is positive by
the proof of Corollary~\ref{cor LN higher uniform}, using
\(q<2^\ast-1\). The Riccati inequality and the pointwise
coefficient inequality in Theorem~\ref{thm explicit upper general}
pass to the limit with \(\gamma>0\) unchanged. In this limit
\(B(t)=4a_0(t)-nt a_0'(t)
=n t^{q-1}[1+(q-q_c)\log t]\) has the same sign on either
side of its positive zero and \(B'>0\) above it.
The square completion and the mechanical energy estimate
therefore give the log slope bound as well.

Suppose upper-endpoint divergence fails. Then, along a subsequence,
\[
 \varepsilon_j\to\bar\varepsilon,\quad s_j\to1,\quad
 Q(v_j)\le C,\quad \|\nabla v_j\|_2^2\le C Q(v_j),\quad v_j(0)\ge c>0,
\]
where $v_j=v_{\varepsilon_j,s_j\varpi_{*,\varepsilon_j}}$. The last two estimates follow from testing the equation, boundedness of $a_{\varepsilon_j}$ and the origin inequality. Local elliptic compactness gives a nonzero $H^1$ limit $v$ at $\varpi_{*,\bar\varepsilon}$. But Pohozaev gives
\[
 \frac{n-2}{2}\|\nabla v\|_2^2=n\int\left(\int_0^v f_{\bar\varepsilon}(t)\,dt-\frac{\varpi_{*,\bar\varepsilon}}2v^2\right)<0,
\]
a contradiction: the integrand is nonpositive, with equality at positive amplitudes only at the maximizing amplitude, and $v$ is positive and decays.
Consequently, for each fixed $c$, minimizers and intersections with level $c$ lie in a common compact interval $K\Subset(0,1)$. Uniform convergence on $K$ yields
\[
 \min m_\varepsilon\to\min m_0,\qquad
 s_\varepsilon\in\operatorname{argmin}m_\varepsilon,\ s_\varepsilon\to s_0
 \ \Longrightarrow\ s_0\in\operatorname{argmin}m_0.
\]
Simple zeros of $m_0'$ (respectively $m_0-c$) persist uniquely by the implicit function theorem. Uniform convergence and the endpoint exclusions rule out extra zeros when all limiting zeros are simple, including the empty zero set.

Finally
\(u_\omega(x)=v_{\varepsilon,\omega/\varepsilon}
(\sqrt\varepsilon\,x)\), so

\[
 Q(u_\omega)=\varepsilon^{-n/2}Q(v_{\varepsilon,\omega/\varepsilon}).
\]

The profile convergence follows from the same weighted implicit
function theorem at the limiting frequencies.
\end{proof}

\subsection{Uniform exclusion across the Sobolev exponent}

\begin{theorem}[Uniform initial decrease across the Sobolev exponent]
\label{thm uniform positive frequency near qs}
For each \(n\ge3\) there are \(\varepsilon_n>0\) and
\(s_n\in(0,1)\) such that
\[
 M'(\omega)<0
 \qquad\text{if}\qquad
 |q-q_{\rm S}|<\varepsilon_n,\quad p>q,\quad
 0<\omega\le s_n\omega_*(q,p).
\]
In particular no critical frequency can approach the zero
endpoint in normalized frequency in this entire strip, even
if \(p-q\to0\) or \(p\to\infty\).
\end{theorem}

\begin{proof}
Suppose the statement fails. Take \(q_j\to q_{\rm S}\),
\(p_j>q_j\), and \(\omega_j/\omega_*(q_j,p_j)\to0\)
with \(M_j'(\omega_j)\ge0\). Let \(u_j\) be the positive
profile and \(a_j=u_j(0)\in(0,1)\).
We use the peak test in the proof of
Theorem~\ref{thm explicit lower general}: the slope is
strictly negative if the peak is at most
\[
 a_0(q,p)=
 \left(\frac{A_q}{A_p}
               \frac{\ell_q-2}{\ell_p-2}\right)^{1/(p-q)},
 \qquad A_s=\frac{\ell_s}{s+1},\qquad
 \ell_s=\frac n2(s-1).
\]
This expression is the same cutoff written using
\(1+A_p b=(\ell_p-2)/(\ell_p-\ell_q)\).
The peak test itself uses only \(q>q_c\), so it remains
valid for \(q\ge q_{\rm S}\).

\emph{Bounded defocusing powers.}
After a subsequence, \(p_j\to p_\infty\ge q_{\rm S}\).
The peak cutoff is bounded below by a positive constant.
Indeed its logarithm is the negative divided difference of
\(s\mapsto\log(A_s(\ell_s-2))\), which extends across
\(p=q\). We therefore have \(\liminf_j a_j>0\).

Put \(d_j=\min\{1,p_j-q_j\}\) and
\(u_j(x)=U_j(\sqrt{d_j}\,x)\). Then
\[
 -\Delta U_j+\nu_j U_j=g_j(U_j),\qquad
 \nu_j=\omega_j/d_j,\qquad g_j(t)=(t^{q_j}-t^{p_j})/d_j .
\]
The functions \(g_j\) converge uniformly on \([0,1]\) to a
positive constant times \(t^{q_{\rm S}}-t^{p_\infty}\)
if \(p_\infty>q_{\rm S}\), and to
\(-t^{q_{\rm S}}\log t\) if \(p_\infty=q_{\rm S}\).
In the latter case this follows by writing the divided
difference as an average of \(-t^s\log t\).
Also \(\nu_j\to0\): the quotient \(\omega_*(q_j,p_j)/d_j\)
is bounded, since it is the supremum of
\(2t^{-2}\int_0^t g_j(v)\,dv\) over \(0<t\le1\)
and \(g_j(t)/t\) is uniformly bounded there.

The radial equation gives local compactness in \(C^1\).
The limiting profile \(U\) is nonnegative and nonincreasing,
with \(U(0)>0\). Write \(G_j(t)=\int_0^t g_j(v)\,dv\).
The mechanical energy
\[
 e_j(r)=\tfrac12 |U_j'(r)|^2+G_j(U_j(r))
                        -\tfrac12\nu_j U_j(r)^2
\]
decreases to zero and yields \(\sup_j\|U'_j\|_\infty<\infty\).
Since \(\int_0^\infty |U_j'|\le1\) and
\(e_j'=-(n-1)|U_j'|^2/r\), it also gives
\(0\le e_j(r)\le C/r\).
The limit cannot have peak one: uniqueness of the
radial initial value problem would then give \(U\equiv1\),
contradicting the energy bound as \(r\to\infty\) because
\(\int_0^1\lim_j g_j>0\).
If \(0<U(0)<1\), the limit is positive everywhere by
uniqueness at any putative zero, and decreases to zero.
In fact a positive limit less than one would force
\(-(r^{n-1}U')'\gtrsim r^{n-1}\) in the tail, since the
limiting nonlinearity is strictly positive there.

We show that neither limiting equation admits this
profile. Write \(\alpha=(n-2)/2\) and \(q_*=q_{\rm S}\).
For a limit equation \(-\Delta U=g(U)\), its local
Pohozaev function is
\[
 \Pi(r)=r^n\left(\tfrac12 U'^2+\int_0^U g(t)\,dt\right)
                       +\alpha r^{n-1}U U'.
\]
It has \(\Pi(0)=0\) and
\(\Pi'=r^{n-1}(n\int_0^U g-\alpha U g(U))>0\)
for both nonlinearities.

For \(g(t)=c(t^{q_*}-t^{p_\infty})\),
\(p_\infty>q_*\), the radial flux identity on \([r/2,r]\)
gives \(-U'(r)\gtrsim r U(r)^{q_*}\) for large \(r\).
Integration yields \(U(r)\lesssim r^{-\alpha}\).
Integrating the flux from zero using this bound also gives
\(|U'|\lesssim r^{-\alpha-1}\). Thus
\(w(s)=r^\alpha U(r)\), \(s=\log r\), and \(w'\) are bounded.
Moreover
\[
 \Pi(r)=\tfrac12(w')^2-\tfrac12\alpha^2w^2+
 \frac{c}{q_*+1}w^{q_*+1}
 -\frac{c,r^{-\alpha(p_\infty-q_*)}}{p_\infty+1}
                   w^{p_\infty+1}.
\]
This has a finite strictly positive limit by monotonicity
and boundedness. Translates of \(w\) as \(s\to\infty\)
have a locally \(C^1\) convergent subsequence, by the
equation for \(w\), with a bounded nonnegative limit on
the whole line solving \(w''-\alpha^2 w+c w^{q_*}=0\).
The limit has strictly positive conserved energy. At
positive energy the potential
\(-\alpha^2 w^2/2+c w^{q_*+1}/(q_*+1)\), on \(w\ge0\),
has exactly one turning value, and the energy quadrature
forces the trajectory to reach zero with nonzero derivative
in finite time. This is impossible for a nonnegative
entire trajectory.

For \(g(t)=-t^{q_*}\log t\), the same flux bound first gives
\(U(r)\lesssim r^{-\alpha}\). Then \(|\log U(r)|\gtrsim\log r\),
and a second integration of
\(-U'(r)\gtrsim r U(r)^{q_*}|\log U(r)|\) yields
\[
 U(r)\lesssim r^{-\alpha}(\log r)^{-\alpha/2}.
\]
In these estimates the flux bound is valid by eventual
monotonicity of \(g\) as a function of its amplitude:
for \(r/2\le t\le r\), \(g(U(t))\ge g(U(r))\) once
\(r\) is large. Monotonicity of \(g\) at small amplitude
also bounds it above by its value at the last displayed
upper bound. Integrating the flux from zero now gives

\[
 |U'|\lesssim r^{-\alpha-1}(\log r)^{-\alpha/2}.
\]

Since the primitive is
\(t^{q_*+1}(|\log t|/(q_*+1)+1/(q_*+1)^2)\) at small
\(t\), these bounds give \(\Pi(r)\to0\)
(the primitive term is \(O((\log r)^{1-n/2})\)).
This contradicts strict increase of \(\Pi\).
The bounded-power case is proved.

\emph{Unbounded defocusing powers.}
Pass to a subsequence \(p_j\to\infty\).
Here the peak cutoff tends to one, because the numerator
inside its logarithm grows at most logarithmically in \(p_j\)
while the divided difference has denominator \(p_j-q_j\).
Thus \(M_j'\ge0\) forces \(a_j\to1\). Set
\[
 u_j(x)=a_j v_j(a_j^{(q_j-1)/2}x),\qquad
 \theta_j=a_j^{p_j-q_j},\qquad \lambda_j=\omega_j/a_j^{q_j-1}.
\]
We have \(v_j(0)=1\), \(0<v_j\le1\), \(0<\theta_j<1\),
and \(\lambda_j\to0\), since \(\omega_*\le1\).
The equation is

\[
 -\Delta v_j+\lambda_j v_j=v_j^{q_j}-\theta_jv_j^{p_j}.
\]

The same radial bounds give local \(C^1\) compactness, and
the same dissipative energy estimate (now with the extra
term \(-\lambda_j v_j^2/2\)) gives \(0\le e_j(r)\le C/r\).
The constant limit one is impossible since at every fixed
radius its limiting energy would be \(1/(q_*+1)\).
Where \(v<1\), the limit solves \(-\Delta v=v^{q_*}\);
it remains positive there by uniqueness at any zero.
If the contact interval \(v=1\) ended at \(R>0\), the
critical Fowler trajectory past \(R\) would have energy
\(R^n/(q_*+1)>0\), evaluated at \(v(R)=1\), \(v'(R)=0\).
The energy quadrature just used excludes this. Consequently
\[
 v_j\longrightarrow W(r)=
 \left(1+\frac{r^2}{n(n-2)}\right)^{-(n-2)/2}
 \quad\text{locally in }C^1 .
\]
On compact annuli \(\theta_jp_jv_j^{p_j-1}\to0\) uniformly.

It remains to exhibit a smooth annular radial test \(h\)
with \(\int Wh=0\) and negative form for
\(\mathcal L=-\Delta-q_* W^{q_*-1}\).
If \(n\ge5\), \(W+\alpha W+x\cdot\nabla W\) is such a
mass-tangent negative direction before approximation:
\(\alpha W+x\cdot\nabla W\) is a kernel vector and has
pairing \(-\int W^2\) with \(W\). Approximation in \(H^1\)
by annular radial tests, with a fixed annular correction
for orthogonality, gives \(h\).
If \(n=3,4\), choose a fixed annular test of negative
form by approximating \(W\) in \(\dot H^1\).
Correct its pairing with \(W\) using a smooth radial test
\(R^{-\alpha}\chi(r/R)\) supported on \(R<r<2R\),
where \(\chi\ge0\) is nonzero. Its gradient norm is fixed
and its pairing with \(W\) grows as \(R^{(6-n)/2}\).
The correcting coefficient tends to zero, so the form
remains negative. This supplies \(h\) in these dimensions too.

Correct \(h\) by a fixed annular test with nonzero pairing
with \(W\) to obtain \(h_j\) satisfying \(\int v_jh_j=0\).
The correction tends to zero and the rescaled linearized
form on \(h_j\) converges to the negative form on \(h\).
Scaling back produces a negative mass-tangent vector.
The radial linearization has index one and no kernel.
Its inverse applied to \(u_j\) is form-orthogonal to this
negative vector, hence has strictly positive form value.
The identity \(M_j'=-\langle u_j,L_{+,j}^{-1}u_j\rangle\)
now contradicts \(M_j'\ge0\), finishing the proof.
\end{proof}

For \(n\ge4\), decrease \(\varepsilon_n\) if necessary so that
\(q_{\rm S}+\varepsilon_n<5\). Then
Corollary~\ref{cor critical points continuation} extends to
the region \(q_c<q<q_{\rm S}+\varepsilon_n\), \(p>q\).
Indeed Theorem~\ref{thm uniform positive frequency near qs}
gives the uniform lower exclusion near \(q_{\rm S}\), while
Theorem~\ref{thm explicit lower general} gives it on compact
sets strictly below \(q_{\rm S}\). The upper exclusion and
the analytic continuation argument are unchanged.

\subsection{Explicit frequency intervals for the cubic--quintic slope}

\begin{theorem}[Explicit cubic--quintic slope bounds]
\label{thm analytic cubic intervals}
Let \(M(\omega)=Q(u_\omega)\) for the positive branch of
\(-\Delta u+\omega u=u^3-u^5\) on \(\mathbb R^3\).
Then
\[
 \begin{aligned}
 M'(\omega)&<0 &&\left(0<\omega\le \frac{3267}{230200}\right),\\
 M'(\omega)&>0 &&\left(\frac{69}{400}\le\omega<\frac{3}{16}\right).
 \end{aligned}
\]
In particular at least one critical frequency exists, and
every critical frequency lies in
\((3267/230200,\,69/400)\).
\end{theorem}

\begin{proof}
Write \(T(v)=\int|\nabla v|^2\), \(N(v)=\int v^2\),
\(P(v)=\int v^4\), and \(V(v)=\int v^6\).

\emph{The lower-frequency interval.}
The fixed-gradient variational principle is
\[
 H(\omega)=\sup_{T(v)=1}
       \left(\frac{P(v)}4-\frac{V(v)}6-\frac{\omega N(v)}2\right)
       =\frac{1}{6T(u_\omega)^2}.
\]
The variational identity is the specialization of the
fixed-gradient argument in Theorem~\ref{thm explicit lower general}.
See also \cite[Section~2.1]{Killip-Oh-Pocovnicu-Visan}.

For any \(v\) with \(T(v)=1\), optimizing along the same
dilations gives
\[
 H(\omega)\ge \frac{P(v)^2}{32\omega N(v)}-\frac{V(v)}6 .
\]
Take \(\varphi(x)=(1+|x|^2)^{-2}\) and
\(v=\varphi/\sqrt{T(\varphi)}\). Polar integration gives
\[
 T(\varphi)=\frac{3\pi^2}{8},\quad
 N(\varphi)=\frac{\pi^2}{8},\quad
 P(\varphi)=\frac{33\pi^2}{1024},\quad
 V(\varphi)=\frac{4199\pi^2}{262144}.
\]
Thus
\[
 H(\omega)\ge
  \frac1{\pi^4}\left(\frac{121}{24576\omega}-\frac{4199}{82944}\right).
\]
The sharp Sobolev inequality \cite{Talenti-Sobolev} gives

\[
 V(u_\omega)/T(u_\omega)^3\le16/(27\pi^4).
\]

Hence \(\beta=V(u_\omega)/T(u_\omega)\le1/3\) whenever
\(H(\omega)\ge8/(27\pi^4)\).
The trial estimate gives this bound when
\(\omega\le3267/230200\). In the notation of
Theorem~\ref{thm all dim slope criterion}, \(V=-1+3\beta\le0\).
Since \(S>0\), this proves \(M'<0\) even at \(\beta=1/3\).

\emph{The upper-frequency interval.}
Here \(t_0=1/2\) and \(\gamma=1/2\) in
Theorem~\ref{thm explicit upper general}. The proof of that
theorem gives \(M'>0\) once \(b(R)\ge5/2\) at the radius
where \(u(R)^2=1/4\). We use the exact relation between
\(b(R)\) and \(R\) to check this condition.
Write \(s=u^2\), \(\delta=3/16-\omega\), so that
\[
 G(u)=\frac3{16}-\frac{(3/4-s)^2}{3}.
\]
For \(\omega\ge69/400\) one has \(\delta\le3/200\).
The origin inequality \(s(0)(1-s(0))>\omega\) gives
\(s(0)<39/50\), and hence \(e(0)\le117/20000\).
Moreover \(G(u(0))>\omega\) implies \(s(0)>53/100\),
since \(G(\sqrt{53/100})<69/400\) and \(G\) is increasing
up to this amplitude. Integrating mechanical dissipation
on the layer \(1/4\le s\le 53/100\) gives
\[
 R e(0)\ \ge\ \int_{11/50}^{1/2}
                \sqrt{d^2/3-3/200}\,dd .
\]
The integrand is concave. Squaring gives the following
strict lower bounds at four points:
\[
 \begin{array}{c|cccc}
 d & 11/50 & 1/4 & 3/8 & 1/2\\ \hline
 \text{lower bound} & 33/1000 & 76/1000 & 178/1000 & 261/1000 .
 \end{array}
\]
The corresponding piecewise linear interpolant has integral
\(17979/400000\).
As \(\sqrt{\omega-G(1/2)}>261/1000\), we obtain
\[
 R\sqrt{\omega-G(1/2)}
   >\frac{17979}{400000}\frac{20000}{117}\frac{261}{1000}
   =\frac{40107}{20000}>2 .
\]
The strict Pohozaev estimate
\(b(R)^2-b(R)>R^2(\omega-G(1/2))\) therefore implies
\(b(R)>5/2\). This proves the upper-frequency claim.
Continuity yields existence of a zero in the intervening
interval and excludes all zeros on its complement.
\end{proof}
\endgroup

In particular, the level \(\beta=1/3\) has strictly negative
slope, as also follows from \cite[Theorem~2.2]{Killip-Oh-Pocovnicu-Visan}.
Its identification with the turning frequency in
\cite[Theorem~1.4 and Section~9]{Zhang-Wang-Zhu-CQ}
(arXiv version~1) requires reconciliation with this bound.

\section{Failure of the finite transition above the Sobolev exponent}

\begingroup\color{black}
\subsection{The initial slope in Sobolev-supercritical dimensions}

The projection formula also applies to the zero-frequency limit.
In dimensions \(n\ge7\) this gives a strict improvement of the
sufficient condition \cite[(3.17)]{Lewin-Nodari-2020} for a
negative initial slope. It also gives a variational criterion
for its sign when the dilation bound is inconclusive.

\begin{theorem}[Projected slope at zero frequency]
\label{thm projected slope at zero}
Let \(n\ge7\) and \(p>q>q_{\rm S}=1+4/(n-2)\). Let \(U\) be the
centered positive zero-frequency profile with fast decay,
and set \(M_0=Q(U)\), \(T_0=\|\nabla U\|_2^2\) and
\(L_0=-\Delta+pU^{p-1}-qU^{q-1}\) in the radial sector.
Write \(\mathfrak q_0\) for its symmetric form on
\(\dot H^1_{\rm rad}\), and set
\[
 Y=x\cdot\nabla U,\qquad D=Y+\tfrac n2 U,\qquad
 \mathcal H_0=\{h\in\dot H^1_{\rm rad}:
           \langle U,h\rangle=0,\ \mathfrak q_0(Y,h)=0\}.
\]
Define
\[
 \begin{aligned}
 S_0&=\sup_{0\ne h\in\mathcal H_0}
            \frac{\mathfrak q_0(D,h)^2}{T_0\mathfrak q_0(h)},\\
 V_0&=2-\tfrac n2(q-1)
       +\tfrac n8(p-1)\bigl((n-2)q-(n+2)\bigr).
 \end{aligned}
\]
The form is positive and coercive on \(\mathcal H_0\),
\(S_0>0\), and the right-hand slope satisfies
\begin{equation}\label{eq projected slope zero}
 M'(0+)=\frac{n^2 M_0^2}{(n-2)T_0}
             \frac{V_0-S_0}{4/(n-2)+V_0-S_0},
 \qquad 4/(n-2)+V_0-S_0>0.
\end{equation}
In particular its sign is the sign of \(V_0-S_0\).
\end{theorem}

\begin{proof}
By \cite[Lemmas~4.2 and~4.4 and Appendix~A]{Lewin-Nodari-2020},
the radial form has negative index one, and \(L_0\) is invertible
from \(\dot H^1_{\rm rad}\) to its dual. Here \(U\sim Cr^{2-n}\)
and \(U\in L^{2n/(n+2)}\) since \(n>6\). Consequently \(U\)
defines a continuous functional on \(\dot H^1_{\rm rad}\).
The zero-frequency slope in our normalization is
\(M'(0+)=\langle U,Z\rangle\), where \(L_0Z=-U\) in the
radial dual space. This formulation includes dimensions
seven and eight, where a solution of the linearized problem
need only have finite homogeneous energy.

The spatial dilation gives \(L_0Y=-2\Delta U\) and therefore
\[
 \mathfrak q_0(Y)=-(n-2)T_0,\qquad
 \mathfrak q_0(Y,D)=2T_0,\qquad
 \mathfrak q_0(Y,Z)=nM_0,\qquad \mathfrak q_0(D,Z)=0.
\]
These identities use that \(D\) is tangent to the mass
constraint and that \(\langle Y,U\rangle=-nM_0\).
The second variation along the mass-preserving dilation gives
\[
 \frac{\mathfrak q_0(D)}{T_0}
   =2-\ell_q+
        \frac{(\ell_p-\ell_q)\ell_p}{p+1}
           \frac{\int U^{p+1}}{T_0},
 \qquad \ell_s=\tfrac n2(s-1).
\]
Testing the equation and applying the zero-frequency Pohozaev
identity yield
\[
 \frac{\int U^{p+1}}{T_0}
   =\frac{(p+1)((n-2)q-(n+2))}{2n(p-q)}.
\]
Substitution gives \(\mathfrak q_0(D)=T_0V_0\).

Let \(\mathcal K_0\) be the \(\mathfrak q_0\)-orthogonal
complement of \(Y\). The negative index and invertibility
give positivity on \(\mathcal K_0\). The form is coercive
there in the homogeneous Sobolev norm: its representing
operator in that norm is the identity plus a compact
potential term by \cite[Lemma~4.2]{Lewin-Nodari-2020},
and its compression to \(\mathcal K_0\) has trivial kernel.
Indeed a vector in the kernel of the restricted form pairs
to zero both with \(\mathcal K_0\) and with \(Y\), hence
with the entire space.

In \(\mathcal K_0\), take
\[
 D^\sharp=D+\frac{2Y}{n-2},\qquad
 Z^\sharp=Z+\frac{nM_0Y}{(n-2)T_0}.
\]
One has \(\mathfrak q_0(Z^\sharp,h)=-\langle U,h\rangle\)
on \(\mathcal K_0\), so \(\mathcal H_0\) is the form-orthogonal
complement of \(Z^\sharp\) in \(\mathcal K_0\).
Moreover \(\mathfrak q_0(D^\sharp,Z^\sharp)=2nM_0/(n-2)\ne0\).
The squared form norm of the projection of \(D^\sharp\) onto
\(\mathcal H_0\) is \(T_0S_0\). Pythagoras thus gives
\[
 T_0\left(\frac4{n-2}+V_0-S_0\right)
  =\frac{(2nM_0/(n-2))^2}
         {n^2M_0^2/((n-2)T_0)-M'(0+)}.
\]
The denominator equals \(\mathfrak q_0(Z^\sharp)>0\).
Rearrangement proves \eqref{eq projected slope zero}.

For strictness let \(a(t)=t^{q-1}-t^{p-1}\) and
\(B(t)=4a(t)-nt a'(t)\). In \(L^2(U^2\,dx)\), let
\(\phi(U)\) be the residual of \(B(U)\) after projection
onto \(\operatorname{span}\{1,a(U)\}\).
Then \(h=U\phi(U)\in\mathcal H_0\), since
\(L_0Y=2Ua(U)\). Also \(L_0D=UB(U)/2\), so
\[
 S_0\ \ge\
 S_{\rm test}:=
   \frac{\bigl(\int U^2\phi(U)^2\bigr)^2}{4T_0\mathfrak q_0(h)}
   >0.
\]
The residual is nonzero because \(1,a,B\) are linearly
independent on the amplitude range of \(U\). The test
is admissible because \(U\in\dot H^1\), and the derivative
of \(t\phi(t)\) is bounded on that amplitude range.
\end{proof}

\begin{corollary}[A strict extension of the negative-slope range]
\label{cor strict extension zero slope}
For \(n\ge7\) and \(q>q_{\rm S}\), define
\[
 p_{\rm vir}(n,q)=q_{\rm S}
     +\frac{32}{n(n-2)((n-2)q-(n+2))}.
\]
Whenever \(q<p_{\rm vir}(n,q)\), there is an
\(\epsilon>0\) such that \(M'(0+)<0\) for every
\(q<p<p_{\rm vir}(n,q)+\epsilon\).
The positive-frequency branch in this range attains an
interior global mass minimum \(m_0<M_0\).
For \(m_0<c<M_0\) there are at least two positive normalized
solutions up to translation. If the threshold predicted
by Conjecture~2 exists, it is strictly greater than
\(p_{\rm vir}(n,q)\).
For instance, in dimension seven with \(q=2\), the negative
initial slope holds at \(p=19/7\) and for \(p\) in an
interval immediately above \(19/7\).
\end{corollary}

\begin{proof}
The coefficient \(V_0\) vanishes exactly at \(p=p_{\rm vir}\)
and is strictly increasing in \(p\). Formula
\eqref{eq projected slope zero} and \(S_0>0\) therefore give
strict negativity for \(q<p\le p_{\rm vir}\). In particular,
the conclusion includes the boundary of the strict sufficient
condition in \cite[(3.17)]{Lewin-Nodari-2020}.

To extend beyond the boundary we explain the continuity
used in the test. For fixed \(n,q\), the zero-frequency
profile varies continuously near \(p=p_{\rm vir}>q\) in the
radial supremum norm with weight \(w_0(r)=(1+r)^{2-n}\)
and in \(\dot H^1\). Indeed, write
\(U=\mathcal G_0(U^q-U^p)\), where
\(\mathcal G_0=(-\Delta)^{-1}\) is the radial Newton potential.
On continuous radial sources bounded by
\(C(1+r)^{-n-\sigma}\) for fixed \(\sigma>0\),
its radial integral formula is
\[
 \mathcal G_0 g(r)=\frac1{n-2}
   \left(r^{2-n}\int_0^r g(s)s^{n-1}\,ds
                +\int_r^\infty s g(s)\,ds\right).
\]
For $|g(r)|\le C(1+r)^{-n-\sigma}$ the formula yields
\[
 \|\mathcal G_0g\|_{\dot H^1}\le C\|g\|_{L^{2n/(n+2)}},\qquad
 \mathcal G_0g(r)=c_g r^{2-n}+O(r^{2-n-\sigma}),\quad |c_g|\le C.
\]
Together with local equicontinuity this proves compactness in the weighted supremum space. Since $(n-2)q>n+2$, on $c w_0\le U\le C w_0$ the power maps and their first derivatives belong to the source space for sufficiently small $\sigma>0$; exponent derivatives add only logarithms.

The derivative of the fixed-point equation is the identity
minus a compact operator, and its kernel vanishes by
radial zero-frequency nondegeneracy. Any element of that
kernel belongs to \(\dot H^1\) by the potential formula.
The implicit function theorem now gives the asserted continuity,
and uniqueness of the centered fast-decaying profile identifies
the local branch.

The coefficients of the projection defining \(\phi\) are
continuous there, since the Gram matrix for \(1,a(U)\) in
\(L^2(U^2\,dx)\) is invertible. The weighted supremum bounds
and \(\dot H^1\) convergence give continuity of the power
integrals and of \(\mathfrak q_0(U\phi(U))\).
Thus \(S_{\rm test}\) has a strictly positive lower bound
near \(p_{\rm vir}\), while \(V_0\to0\). It follows that
\(V_0<S_0\) on an interval above \(p_{\rm vir}\), as required.

The finite endpoint mass, the negative initial slope,
and \(M(\omega)\to\infty\) at the upper endpoint
\cite[Theorems~3 and~4]{Lewin-Nodari-2020} give a global
minimum strictly inside the frequency interval. Every mass
between its value and \(M_0\) is reached on both sides of
a minimizing frequency by continuity.
An initial decrease excludes the globally increasing
alternative in Conjecture~2 on this whole range of \(p\).
\end{proof}

\begin{theorem}[Failure of the finite-threshold prediction near \(q_{\rm S}\)]
\label{thm no finite transition near qs}
For every \(n\ge7\) there is \(\varepsilon_n>0\) such that
for every
\[
 q_{\rm S}<q<q_{\rm S}+\varepsilon_n,\qquad p>q,
 \qquad q_{\rm S}=1+\frac4{n-2},
\]
the double-power branch has \(M'(0+)<0\). In particular, in
this strip the branch has an interior global mass minimum
for every \(p>q\). There is no finite \(p_c(n,q)\) beyond
which the mass curve is strictly increasing.
\end{theorem}

\begin{proof}
Suppose the initial-slope statement fails for a fixed
\(n\ge7\). There are then \(q_j\downarrow q_{\rm S}\) from
above and \(p_j>q_j\) such that \(M_j'(0+)\ge0\).
The strict negative-slope bound \cite[(3.17)]{Lewin-Nodari-2020},
or Corollary~\ref{cor strict extension zero slope}, implies
\[
 p_j\ \ge\ q_{\rm S}+
       \frac{32}{n(n-2)((n-2)q_j-(n+2))}.
\]
In particular \(p_j\to\infty\).

\emph{The peak-normalized profiles converge to the critical bubble.}
Let \(U_j\) denote the centered fast-decaying zero-frequency
profile and \(a_j=U_j(0)\in(0,1)\). Write
\[
 U_j(x)=a_j v_j(a_j^{(q_j-1)/2}x),\qquad
 \theta_j=a_j^{p_j-q_j}\in(0,1).
\]
Then \(v_j(0)=1\), \(v_j'(0)=0\), and
\[
 -\Delta v_j=v_j^{q_j}-\theta_j v_j^{p_j},\qquad
 0<v_j\le1.
\]
The profiles are decreasing. Their radial equations give
\(\lvert v_j'(r)\rvert\le r/n\) and uniform local bounds
on the second derivative, since
\(0\le v_j^{q_j}-\theta_j v_j^{p_j}\le1\).
Passing to a subsequence, \(v_j\to v\) in \(C^1_{\rm loc}\).
The limit is nonnegative and nonincreasing, with \(v(0)=1\).
On the open set \(v<1\), the term \(\theta_jv_j^{p_j}\)
tends locally uniformly to zero, and \(v\) solves
\(-\Delta v=v^{q_{\rm S}}\) there. If \(v\) attained zero
at a positive radius, then nonnegativity would give
\(v'=0\) there. Uniqueness for the critical radial equation
on the interval where \(v<1\) would make \(v\) identically
zero on that interval, contradicting continuity at its
left end.

There can be no plateau extending to infinity. To see this,
the mechanical energy
\[
 e_j(r)=\tfrac12v_j'(r)^2+
           \frac{v_j(r)^{q_j+1}}{q_j+1}
         -\theta_j\frac{v_j(r)^{p_j+1}}{p_j+1}
\]
satisfies \(e_j'=-(n-1)v_j'^2/r\) and \(e_j(\infty)=0\).
Its nonlinear part is nonnegative on the amplitude interval
\([0,1]\). Thus \(e_j(0)\) bounds \(\tfrac12v_j'^2\) uniformly,
and monotonicity gives \(\int_0^\infty |v_j'|\,dr=1\).
Hence
\[
 0\le e_j(r)=(n-1)\int_r^\infty
           \frac{|v_j'(t)|^2}{t}\,dt\le\frac{C}{r}.
\]
If \(v\equiv1\), then for every fixed \(r>0\),
\(e_j(r)\to1/(q_{\rm S}+1)\), contrary to this estimate
as \(r\) is taken large.

The contact set \(v=1\) is therefore an interval \([0,R]\)
with \(R<\infty\). If \(R>0\), then \(v(R)=1\) and \(v'(R)=0\).
For \(r>R\), put \(s=\log r\), \(\alpha=(n-2)/2\), and
\(w(s)=r^\alpha v(r)\). The critical equation gives
\[
 w''-\alpha^2w+w^{q_{\rm S}}=0,\qquad
 \frac{w'^2}{2}-\frac{\alpha^2w^2}{2}
          +\frac{w^{q_{\rm S}+1}}{q_{\rm S}+1}
       =\frac{R^n}{q_{\rm S}+1}>0 .
\]
The energy is evaluated at \(s=\log R\), where \(w'=\alpha w\).
The potential \(-\alpha^2w^2/2+w^{q_{\rm S}+1}/(q_{\rm S}+1)\)
on \(w\ge0\) decreases from zero to a minimum and then
increases to infinity. At positive energy a trajectory
starting with \(w>0\) and \(w'>0\) reaches its positive
turning value in finite time, then reaches zero in finite
time by the energy quadrature. This contradicts global
positivity. Consequently \(R=0\). The regular critical
radial equation with \(v(0)=1\), \(v'(0)=0\) gives
\[
 W(r)=\left(1+\frac{r^2}{n(n-2)}\right)^{-(n-2)/2}.
\]
In particular \(v_j\to W\) locally and, on every fixed
annulus separated from the origin,
\[
 \theta_j p_j v_j^{p_j-1}\longrightarrow0
 \quad\text{uniformly},
\]
because \(W<1\) there.

\emph{A negative direction tangent to the mass.}
Let \(\mathcal L=-\Delta-q_{\rm S}W^{q_{\rm S}-1}\).
Its scaling mode \(Z_{\rm S}=\alpha W+x\cdot\nabla W\)
satisfies \(\mathcal L Z_{\rm S}=0\) and
\(\langle W,Z_{\rm S}\rangle=-\|W\|_2^2\).
Here \(W,Z_{\rm S}\in H^1\) since \(n\ge7\).
The vector \(W+Z_{\rm S}\) is tangent to the mass constraint
at \(W\), and its form value is
\[
 \langle W+Z_{\rm S},\mathcal L(W+Z_{\rm S})\rangle
     =(1-q_{\rm S})\int W^{q_{\rm S}+1}<0 .
\]
By density of smooth annular radial tests in \(H^1_{\rm rad}\)
for \(n\ge3\), and a correction with a fixed annular test
\(\chi\) for which \(\langle W,\chi\rangle\ne0\), we can
choose a smooth annular radial \(h\) with
\(\langle W,h\rangle=0\) and strictly negative form value.
For large \(j\) put
\[
 h_j=h-\frac{\langle v_j,h\rangle}{\langle v_j,\chi\rangle}\chi .
\]
Then \(\langle v_j,h_j\rangle=0\) and the rescaled form
\[
 \int\left(|\nabla h_j|^2+
       (\theta_jp_jv_j^{p_j-1}-q_jv_j^{q_j-1})h_j^2\right)
\]
converges to \(\langle h,\mathcal Lh\rangle<0\), since
the tests are supported on a fixed annulus. Scaling back
gives a radial mass-tangent negative direction for the
form of the original \(L_{0,j}\) at \(U_j\).

The radial zero-frequency form has index one and is
nondegenerate on \(\dot H^1_{\rm rad}\), as used in
Theorem~\ref{thm projected slope at zero}.
The vector \(L_{0,j}^{-1}U_j\) is form-orthogonal to the
negative tangent direction. Its form value is strictly
positive, because the form is positive definite on the
form-orthogonal complement of a negative vector.
The zero-frequency slope formula of
\cite[Lemma~4.4]{Lewin-Nodari-2020} therefore gives
\[
 M_j'(0+)=-\langle U_j,L_{0,j}^{-1}U_j\rangle<0,
\]
a contradiction. This proves the existence of \(\varepsilon_n\).
A negative right-hand slope at zero and divergence of the mass
at the upper endpoint imply an interior global minimum.
\end{proof}

Theorem~\ref{thm no finite transition near qs} rules out the
finite-\(p_c\) prediction of Conjecture~2 in a nonempty
strip above the Sobolev exponent in every dimension \(n\ge7\).
The result leaves open the number of interior critical
frequencies in this strip and the behavior farther above the
Sobolev exponent.

\begin{theorem}[A turning point emerging from zero frequency]
\label{thm endpoint turn asymptotics}
Let \(n\in\{7,8\}\) and \(p>q>q_{\rm S}=1+4/(n-2)\).
Write \(U\) for the centered zero-frequency profile, and let
\[
 A=(2\pi)^{-n/2}\int_{\mathbb R^n}(U^q-U^p)\,dx,\qquad
 C_7=\frac{15\pi}{32}|\mathbb S^6|A^2,\qquad
 C_8=\frac32|\mathbb S^7|A^2 .
\]
In each dimension use the constant with the corresponding
subscript. The constants are positive. As \(\omega\downarrow0\),
\begin{align}
 M''(\omega)&\sim
 \begin{cases}
 C_7\omega^{-1/2},& n=7,\\
 C_8\log(1/\omega),& n=8,
 \end{cases}\label{eq endpoint second derivative asymptotic}\\
 M'(\omega)-M'(0+)&\sim
 \begin{cases}
 2C_7\sqrt{\omega},& n=7,\\
 C_8\omega\log(1/\omega),& n=8 .
 \end{cases}\label{eq endpoint slope asymptotic}
\end{align}
The equivalents hold locally uniformly in \((p,q)\) on the
indicated exponent domain.

Suppose \((p,q)\) tends to a pair \((p_*,q_*)\) in this domain at
which \(M'(0+)=0\). In a fixed sufficiently small positive-frequency
interval, there are no critical points for nearby pairs with
\(M'(0+)\ge0\). For nearby pairs with \(s=-M'(0+)>0\),
there is exactly one critical point in that interval.
It is a nondegenerate local minimum and, as \(s\downarrow0\),
\begin{equation}\label{eq endpoint min law}
 \begin{array}{c|cc}
 &\omega_{\min}&M(0)-M(\omega_{\min})\\ \hline
 n=7 & s^2/(4C_7^2) & s\,\omega_{\min}/3\\[2pt]
 n=8 & s/(C_8\log(1/s)) & s\,\omega_{\min}/2
 \end{array}
\end{equation}
where the entries denote asymptotic equivalents.
\end{theorem}

\begin{proof}
Write \(f(u)=u^q-u^p\) on positive amplitudes,
\(R_\omega=(-\Delta+\omega)^{-1}\), \(u=u_\omega\), and
\(z=\partial_\omega u_\omega\). The slope identity in
\cite[Remark~4.5]{Lewin-Nodari-2020}, with our mass normalization,
is
\begin{equation}\label{eq endpoint Mpp decomposition}
 M''(\omega)=3\|z\|_2^2-\int f''(u)z^3 .
\end{equation}
At each fixed positive frequency this also follows by differentiating
\(L_+z=-u\), then pairing \(L_+\partial_\omega^2u=-2z+f''(u)z^2\)
with \(z\). We estimate both terms uniformly near each base
pair of exponents.

\emph{Uniform estimates at zero frequency.}
Choose \(k<n-2\) close enough to \(n-2\) that, for all exponents
in a sufficiently small neighborhood of the base pair,
\[
 k>\frac{n+2}{2},\qquad kq>n,\qquad
 k(q-1)>3,\qquad k(q+1)>n+6 .
\]
Use the radial supremum norm with weight \((1+r)^{-k}\).
For some fixed \(\sigma>0\), the power maps of both exponents
map bounded sets of this space into sources bounded by
\(C(1+r)^{-n-\sigma}\). Their first derivatives with respect to
the profile are continuous in these spaces. We use the odd
extension here, and exponent derivatives are controlled by
reducing \(\sigma\).

The Newton estimate gives
\[
 |R_\omega g|\le R_0|g|\lesssim(1+r)^{2-n},\qquad
 \|R_\omega-R_0\|_{Y\to X_k}\to0,
\]
where $Y$ is the source space with weight $(1+r)^{-n-\sigma}$ and $X_k$ the profile space with weight $(1+r)^{-k}$. Indeed the positive kernels converge locally in $L^1$, are dominated by the Newton kernel, and $k<n-2$ controls the weighted tail. Moreover,
\[
 \|(R_\omega-R_0)g\|_{\dot H^1}^2
 =\int\frac{\omega^2|\widehat g(\xi)|^2}{|\xi|^2(|\xi|^2+\omega)^2}\,d\xi=o(1)
\]
uniformly on bounded source sets, by the uniform $L^1$ and $L^2$ bounds and splitting at $|\xi|=1$.

Apply the implicit function theorem to \(u=R_\omega f(u)\) at
the base zero-frequency profile, with \(\omega\ge0\) as a
continuous parameter. The derivative in \(u\) is continuous
and at zero frequency is invertible. In fact the Newton
potential is compact into the weighted space by its local
equicontinuity and the strict inequality \(k<n-2\).
A vector in the kernel of the derivative belongs to
\(\dot H^1_{\rm rad}\) by the potential formula, so radial
zero-frequency nondegeneracy applies. The resulting local
solutions converge jointly to the base profile in the weighted
space and in \(\dot H^1\). They also converge in \(L^2\), since
\(k>n/2\), which gives continuity of the endpoint mass.
For positivity, test the equation with the negative part. Since \(q+1>2^\ast\),
the focusing integral is bounded by
\[
 \|u_-\|_\infty^{q+1-2^\ast}
          \|u_-\|_{2^\ast}^{2^\ast}.
\]
Here \(\|u_-\|_\infty\to0\) at the base profile and
\(\|u_-\|_{2^\ast}\) stays bounded. The Sobolev inequality
forces \(u_-=0\) in a small neighborhood. The maximum principle
and fixed-frequency uniqueness identify the local solutions
with the positive mass branch. This construction gives
the uniform tail bound \(u_\omega\lesssim(1+r)^{-k}\)
and the same joint continuity for the endpoint profiles.

In the radial sector, the factorization
\[
 L_+=R_\omega^{-1/2}(I+K_\omega)R_\omega^{-1/2},
 \qquad K_\omega=R_\omega^{1/2}[-f'(u_\omega)]R_\omega^{1/2},
\]
gives a uniform \(\dot H^1\) bound on \(z\).
Indeed \(f'(u_\omega)\) converges jointly in \(L^{n/2}\)
to the endpoint potential. The operator at zero frequency
is compact, and \(I+K_0\) is invertible in the radial sector
\cite[Lemmas~4.2 and~4.4]{Lewin-Nodari-2020}. Conjugating by
\((-\Delta)^{1/2}R_\omega^{1/2}\), which converges strongly
to the identity, gives norm continuity of the compact term.
The right-hand side \(R_\omega^{1/2}u_\omega\) is bounded in
\(L^2\) by Sobolev duality since \(k>(n+2)/2\).
The inverse formula thus bounds \(\|\nabla z\|_2\) uniformly.
It also gives joint continuity of \(M'(0+)\) in the exponents,
using the endpoint formula with \(R_0^{1/2}U\).

\emph{Bound on the nonlinear curvature term.}
For large $r$ put $b(s)=u_\omega(r)(s/r)^{-k}$, $s\ge r$. Then
\[
 (-\Delta+\omega-f(u_\omega)/u_\omega)b
 =\left[\frac{k(n-2-k)}{s^2}+\omega-\frac{f(u_\omega)}{u_\omega}\right]b\ge0.
\]
The negative part of the potential is uniformly $o(s^{-2})$, so Hardy's inequality justifies exterior comparison. Thus
\[
 u_\omega(s)\le b(s)\quad(s\ge r),\qquad -ru_\omega'(r)/u_\omega(r)\ge k.
\]

On this tail,
\[
 L_+(r^2u_\omega)
  =u_\omega\left(-2n-4r u_\omega'/u_\omega
      -r^2\bigl(f'(u_\omega)-f(u_\omega)/u_\omega\bigr)\right)
  \ \ge\ c\,u_\omega
\]
for some \(c>0\), since \(4k>2n\).
Use this supersolution to compare both \(z\) and \(-z\) on the
exterior with a fixed multiple of \(r^2u_\omega\).
The boundary inequality at a fixed large radius follows from
the radial homogeneous Sobolev estimate for \(z\) and the
positive lower bound on \(u_\omega\) there. The exterior
comparison again follows from Hardy's inequality. On the
interior ball, local elliptic estimates bound \(z\) uniformly,
using its \(\dot H^1\) bound and the bounded potential, and
\(u_\omega\) has a positive lower bound. Hence
\[
 |z(r)|\lesssim (1+r)^2u_\omega(r).
\]
In particular \(\int|f''(u_\omega)z^3|\) is bounded uniformly
by an integral of \(C(1+r)^6(u_\omega^{q+1}+u_\omega^{p+1})\).
Our choice of \(k\) makes this integral finite uniformly,
including when \(q<2\).

\emph{Leading contribution of the linearized profile.}
The profile equation and its derivative give
\[
 z=-R_\omega^2 f(u_\omega)+R_\omega(f'(u_\omega)z).
\]
The Newton kernel bound and Hardy--Littlewood--Sobolev give
\[
 \|R_\omega(f'(u_\omega)z)\|_2
 \le C\|f'(u_\omega)z\|_{2n/(n+4)}
 \le C\|f'(u_\omega)\|_{n/3}\|z\|_{2^\ast}\le C.
\]
Thus the first term determines the divergent leading asymptotic of $\|z\|_2^2$.

Use the unitary Fourier transform with kernel
\((2\pi)^{-n/2}e^{-ix\cdot\xi}\). Locally uniformly in the exponents,
\[
 \sup_{\omega\downarrow0}\|f(u_\omega)\|_{L^1\cap L^2}<\infty,
 \qquad f(u_\omega)\to f(U)\quad\text{in }L^1.
\]
Uniform source decay gives equicontinuity of the Fourier transforms at zero, and
\[
 A=\widehat{f(U)}(0)>0\qquad(0<U<1,\ p>q).
\]
Thus the leading term of
\[
 \|R_\omega^2 f(u_\omega)\|_2^2
     =\int_{\mathbb R^n}
             \frac{|\widehat{f(u_\omega)}(\xi)|^2}
                  {(|\xi|^2+\omega)^4}\,d\xi
\]
comes from the value \(A^2\) at low Fourier frequencies.
Equivalently, by the radial Newton formula,
\(A=(2\pi)^{-n/2}(n-2)|\mathbb S^{n-1}|
\lim_{r\to\infty}r^{n-2}U(r)\).
For a fixed small radius $r_0>0$, the substitution $r=\sqrt\omega\,t$ gives
\begin{align*}
 \int_0^{r_0}\frac{r^6\,dr}{(r^2+\omega)^4}
 &\sim\omega^{-1/2}\int_0^\infty\frac{t^6\,dt}{(1+t^2)^4}
 =\frac{5\pi}{32}\omega^{-1/2},\\
 \int_0^{r_0}\frac{r^7\,dr}{(r^2+\omega)^4}
 &=\frac12\log(1/\omega)+O(1),
\end{align*}
where $t^7(1+t^2)^{-4}=t^{-1}+O(t^{-3})$ for $t\ge1$. In both dimensions the exterior of the
fixed small ball is uniformly bounded by the \(L^2\) estimate,
and shrinking the ball controls the error from replacing the
transform by \(A\). Equation~\eqref{eq endpoint Mpp decomposition}
now proves \eqref{eq endpoint second derivative asymptotic}.
Integrating it from the endpoint gives
\eqref{eq endpoint slope asymptotic}.

Finally fix a pair with zero initial slope. By the locally
uniform equivalents, \(M''>0\) on a common small frequency
interval for all nearby pairs, and the slope at the right
end of that interval stays positive. Strict increase of the
slope gives the asserted local counts. In dimension seven,
the slope equation at its zero gives \(s\sim2C_7\sqrt{\omega_{\min}}\).
In dimension eight it gives
\(s\sim C_8\omega_{\min}\log(1/\omega_{\min})\), hence the
frequency equivalent in \eqref{eq endpoint min law}.
Integrating the slope expansion between zero and
\(\omega_{\min}\) gives the stated mass differences.
\end{proof}

The theorem determines the local bifurcation at a pair with
zero initial slope. The existence of such a pair along a given
line of exponents and the exclusion of further interior critical
points are separate questions.
\endgroup

\appendix

\section{Refinements of the near-critical thresholds}

\label{app near critical refinements}

\subsection{Planar double powers and continuous defocusing mixtures}

\begin{corollary}[Turning frequency for the planar double power]
\label{thm planar LN fold}
Fix \(p>3\). For the planar equation with \(f(t)=t^q-t^p\)
and \(q>3\) sufficiently close to \(3\), the unique turning frequency
satisfies
\[
 \omega_{\rm m}^{(p-q)/(q-1)}
 \sim
 \frac{2(p+1)Q(W)}
      {(p-3)(p-1)\int_{\mathbb R^2}W^{p+1}}\,(q-3),
 \qquad q\downarrow3,
 \quad -\Delta W+W=W^3 .
\]
The stationary counts and uniqueness on the mass interval of attainment
are those of Theorem~\ref{thm mixture LN fold}.
\end{corollary}

\begin{proof}
For \(\nu=\delta_p\), the small-frequency expansion at
\(\omega_{\rm m}\) gives
\(\omega_{\rm m}^{b_p}\sim\delta C_q/[b_p A(q,p)]\).
In dimension two,
\(\delta/(q-3)\to1/2\), \(b_p\to(p-3)/2\), and
\(A(3,p)=(p-1)\int W^{p+1}/[2(p+1)]\). Substitution gives
the formula.
\end{proof}

\begingroup\color{black}
\begin{corollary}[A continuous edge of the defocusing support]
\label{cor continuous edge fold}
Under Theorem~\ref{thm mixture LN fold}, suppose
\(\nu([p_-,p_-+h])\sim D h^\alpha\) as \(h\downarrow0\),
with \(D>0\) and \(\alpha\ge0\). The case \(\alpha=0\)
means there is an atom of weight \(D\) at \(p_-\).
Let \(b_0(q)=(p_--q)/(q-1)\),
\(\delta=n/2-2/(q-1)\), and
\[
 K_{\mathrm e}=
 \frac{c_{\mathrm{ref}}}
 {b_- A(q_c,p_-)\,D\,\Gamma(1+\alpha)(p_--q_c)^\alpha},
 \qquad
 A(q,p)=\left(\frac1{q-1}-\frac n{2(p+1)}\right)
             \int W_q^{p+1}.
\]
Then
\[
 \omega_{\rm m}^{b_0(q)}
  \sim K_{\mathrm e}\,\delta\bigl(\log(1/\delta)\bigr)^\alpha .
\]
Moreover, if \(C_q=Q(W_q)\), then
\[
 c_{\rm m}
 = C_q+\frac{c_{\mathrm{ref}}\delta}{b_-}
 \left[\log(1/\delta)-\alpha\log\log(1/\delta)
                 +1-\log K_{\mathrm e}\right]+o(\delta).
\]
In particular the accumulation of exponents at a non-atomic
edge changes the first mass correction by a term of order
\(\delta\log\log(1/\delta)\). The corresponding formula for
\(c_{\rm g}\) follows by adding the linear threshold gap
in Theorem~\ref{thm mixture LN fold}.
\end{corollary}

\begin{proof}
Set \(L=\log(1/\omega_{\rm m})\), and let
\(N(h)=\nu([p_-,p_-+h])\). For \(s\to\infty\), the shifted
Laplace integral is
\[
 \int e^{-s(p-p_-)}\,d\nu(p)
   =\int_0^\infty e^{-t} N(t/s)\,dt
   \sim D\,\Gamma(1+\alpha)s^{-\alpha}.
\]
The identity follows from Tonelli's theorem and includes
any atom at \(p_-\). For the limit use \(N(h)\le C h^\alpha\)
for small \(h>0\); beyond that range the exponential tail
is negligible. Inserting any factor continuous in \(q,p\)
and positive at \((q_c,p_-)\) multiplies this equivalent
by its value there, since the normalized weight concentrates
at \(p_-\).

At \(\omega_{\rm m}\) the expansion of \(D_\omega\log M\),
where \(D_\omega=\omega\partial_\omega\), gives
\[
 \delta\sim
 \frac{b_- A(q_c,p_-)}{c_{\mathrm{ref}}}\,
 e^{-b_0(q)L}\,D\,\Gamma(1+\alpha)
                         \left(\frac{q-1}{L}\right)^\alpha .
\]
Here the remainder is \(O(S^2)=O(\delta^2)\) by the
turning-point equation in Theorem~\ref{thm mixture LN fold}.
Taking logarithms gives \(L\sim\log(1/\delta)/b_-\).
Substitution yields the claimed frequency formula. In
particular,
\[
 b_0(q)L=\log(1/\delta)-\alpha\log\log(1/\delta)
                                  -\log K_{\mathrm e}+o(1).
\]
The expansion of the rescaled mass at the same frequency
and concentration of the weighted measure give
\[
 \omega_{\rm m}^\delta c_{\rm m}
     = C_q+\delta c_{\mathrm{ref}}/b_-+o(\delta).
\]
Since \(b_0(q)=b_-+O(\delta)\), \(C_q=c_{\mathrm{ref}}+O(\delta)\),
and \(\delta^2L^2=o(\delta)\), expansion of \(e^{\delta L}\)
proves the mass formula.
\end{proof}

\begin{example}[A supercritical defocusing mixture in dimension four]
\label{ex ln continuous edge}
Take \(n=4\) and \(d\nu(p)=\mathbf 1_{[4,5]}(p)\,dp\).
The nonlinearity on positive amplitudes is
\[
 f(t)=t^q-\frac{t^5-t^4}{\log t}\quad(t\ne1),\qquad f(1)=0.
\]
The defocusing support lies entirely above the cubic
Sobolev exponent. For \(q>2\) sufficiently close to \(2\),
there are exactly two positive normalized solutions at
every mass above \(c_{\rm m}\), one at \(c_{\rm m}\), and
none below. Here \(b_-=2\), \(D=\alpha=1\), and
\[
 \omega_{\rm m}^{(4-q)/(q-1)}
    \sim \frac{c_{\mathrm{ref}}}{4A(2,4)}
                          \delta\log(1/\delta),\qquad
 \frac{\omega_{\rm g}}{\omega_{\rm m}}\longrightarrow \sqrt{3}.
\]
The minimizer is unique up to sign and translation for
\(c\ge c_{\rm g}\), with \(c_{\rm g}>c_{\rm m}\).
\end{example}

\endgroup

\subsection{The attainment threshold as the powers coalesce}

\begin{theorem}[Attainment threshold as the powers coalesce]
\label{thm coalescing ground}
Use the divided equation
\(-\Delta v+\varpi v=f_\varepsilon(v)\) from
Theorem~\ref{thm uniform double fold}, with
\(q=q_c+\eta\), \(\eta>0\), and \(\varepsilon\ge0\).
Write \(\mathcal M(\varpi)=Q(v_\varpi)\),
\(c_{\rm m}=\mathcal M(\varpi_{\rm m})\), and let
\(c_{\rm g}\) denote the attainment mass for this
equation. There is a unique \( \varpi_{\rm g}>\varpi_{\rm m}\)
at which the positive state has zero energy.
One has \(c_{\rm g}=\mathcal M(\varpi_{\rm g})>c_{\rm m}\).
The minimizer at every mass \(c\ge c_{\rm g}\) is
unique up to translation and sign and is on the increasing
mass branch.

As \(\eta\to0\) and \(\varepsilon\to0\), jointly with
\(\varepsilon\ge0\), set
\[
 k=\frac{n}{2(q_c-1)^2}\,\eta(\eta+\varepsilon),
 \qquad \ell(s)=\frac{\log(1+s)}s,\qquad \ell(0)=1.
\]
Then
\begin{align}
 c_{\rm m}&\sim Q(W_{q_c})\,(\eta+\varepsilon)^{n/2}
                 \exp\!\left[\frac n2\,\ell(\varepsilon/\eta)\right],
 \label{eq coalescing min mass}\\
 \frac{\varpi_{\rm g}}{\varpi_{\rm m}}&\longrightarrow e,
 \qquad
 \frac{c_{\rm g}-c_{\rm m}}{c_{\rm m}}\sim\frac{k}{2}.
 \label{eq coalescing ground gap}
\end{align}
For the original double power \(\varepsilon>0\), the same
frequency and relative mass ratios hold, and its stationary
and attainment masses are \(\varepsilon^{-n/2}\) times the
masses for the divided equation.
\end{theorem}

\begin{proof}
Let \(\mathcal E(\varpi)\) denote the energy of \(v_\varpi\)
for the divided nonlinearity. Stationarity gives
\(\mathcal E'=-\varpi\mathcal M'\) and the Pohozaev
identity gives

\[
 \mathcal E+\varpi\mathcal M=\|\nabla v_\varpi\|_2^2/n.
\]

In the small-frequency parametrization,
\(\|\nabla v_\varpi\|_2^2=O(\varpi\mathcal M)\).
Here \(\varpi\mathcal M\to0\) at the lower endpoint by
the formula for \(A\) and \(\varpi\), since
\[
 \varpi A^2\varpi^{-n/2}
   = A^{q-1-n\eta/2}(z+\varepsilon)^{n/2-1},
 \qquad q-1-n\eta/2>0.
\]
Thus $\mathcal E(0+)=0$. Since $\mathcal E'=-\varpi\mathcal M'$, the one-minimum theorem gives
\[
 \mathcal E'>0\ (0<\varpi<\varpi_{\rm m}),\qquad
 \mathcal E(\varpi_{\rm m})>0,\qquad
 \mathcal E'<0\ (\varpi_{\rm m}<\varpi<\varpi_*).
\]
Also $\mathcal E(\varpi)\le\mathcal E(\varpi_{\rm m})-\varpi_{\rm m}(\mathcal M(\varpi)-\mathcal M(\varpi_{\rm m}))\to-\infty$ at the upper endpoint. Hence there is a unique $\varpi_{\rm g}>\varpi_{\rm m}$ with $\mathcal E(\varpi_{\rm g})=0$.

For the double power, the attainment conclusion follows
also from Theorem~\ref{thm higher competing}.
For the log limit, write \(F_0(t)=\int_0^t f_0(s)\,ds\).
Since $F_0(t)\le Ct^2$,
\[
 E(v)\ge\tfrac12\|\nabla v\|_2^2-2Cc\qquad(Q(v)=c).
\]
Thus minimizing sequences are bounded in $H^1$. For a smooth trial $Q(v)=c$, spreading gives
\[
 v_R(x)=R^{-n/2}v(x/R),\qquad Q(v_R)=c,\qquad E(v_R)\to0,
\]
so $m(c)\le0$. If \(m(c)<0\), modulus and rearrangement
give a nonnegative radial decreasing minimizing sequence.
For a radial decreasing minimizing sequence $v_j\rightharpoonup v$ in $H^1$, put $a=q+1-\delta>2$. The radial estimate and the small-amplitude bound on $F_0$ give, for large $R$,
\[
 |v_j(r)|^2\le Cc\,r^{-n},\qquad
 \int_{|x|>R}|F_0(v_j)|\le C R^{-n(a-2)/2}.
\]
Local compactness and Sobolev-subcritical growth then imply $\int F_0(v_j)\to\int F_0(v)$. Lower semicontinuity of the gradient term
gives a limit with negative energy, so it is nonzero. Any loss of mass contradicts minimality
by the spatial stretch in the proof of
Theorem~\ref{thm higher competing}, which lowers the
negative energy strictly while restoring the mass.
A minimizer has a positive representative by the
maximum principle, and Theorem~\ref{thm uniform double fold}
identifies its branch. Below \(\mathcal M(\varpi_{\rm g})\)
all available profiles have positive energy, so the infimum
is zero and unattained. At that mass the zero-energy state
attains the infimum, and above it the unique negative-energy
state attains the infimum. This proves the attainment and
uniqueness claims.

For the asymptotics write
\(z_{\rm m}=\eta+O(\eta(\eta+\varepsilon))\) as in
Theorem~\ref{thm uniform double fold}. The mass formula is

\[
 \mathcal M=A^{-n\eta/2}(z+\varepsilon)^{n/2} C(q,\varepsilon,z).
\]

At \(z=z_{\rm m}\) the mass factor \(C(q,\varepsilon,z_{\rm m})\)
tends to \(Q(W_{q_c})\). Also,
\[
 -\eta\log A
 =\frac{\eta}{\varepsilon}\log(1+\varepsilon/z_{\rm m})
 =\ell(\varepsilon/\eta)+o(1),
\]
where for \(\varepsilon=0\) the middle term is
\(\eta/z_{\rm m}\). To see uniformity, replacing \(z_{\rm m}\)
by \(\eta\) changes the expression by \(O(\eta)\), by the
derivative bound \(\eta/[z(z+\varepsilon)]\) on the interval
between those values. This proves \eqref{eq coalescing min mass}.

Let \(s=\log(\varpi/\varpi_{\rm m})\) and
\(J(s)=d\log\mathcal M/ds\).
Denote the right-hand side of \eqref{eq uniform log slope}
by \(\mathcal F(z)\). Then
\[
 J=\frac{\mathcal F(z)}{q-1-z},\qquad
 \frac{dz}{ds}=\frac{z(z+\varepsilon)}{q-1-z}.
\]
For \(s\) in a fixed bounded interval, \(z/z_{\rm m}\to1\)
uniformly by the second equation. In the first equation
\(\mathcal F(z_{\rm m})=0\) and \(\mathcal F_z\to n/2\) uniformly in that
interval. Consequently \(J'(s)/k\to1\) and \(J(s)/k\to s\).
In particular
\begin{equation}\label{eq coalescing scaled curve}
 \frac{\mathcal M(e^s\varpi_{\rm m})-c_{\rm m}}
      {c_{\rm m} k}\longrightarrow \frac{s^2}{2}
\end{equation}
locally uniformly in \(s\).

For the energy, integration from \(\varpi=0\) gives
\[
 \frac{\mathcal E(e^s\varpi_{\rm m})}
      {\varpi_{\rm m} c_{\rm m} k}
 =-\int_{-\infty}^s e^\sigma
     \frac{\mathcal M(e^\sigma\varpi_{\rm m})}{c_{\rm m}}\,
     \frac{J(\sigma)}{k}\,d\sigma
 \ \longrightarrow\ e^s(1-s).
\]
To justify the limit on \(\sigma\le0\), where \(0<z\le z_{\rm m}\),
the displayed differential equations give
\(|J'(\sigma)|\le Ck\) and \(|J(\sigma)|\le C\eta\).
Hence \(|J(\sigma)|/k\le C|\sigma|\) and
\(\mathcal M(e^\sigma\varpi_{\rm m})/c_{\rm m}
\le e^{C\eta|\sigma|}\).
These bounds give an integrable majorant, and convergence
on bounded intervals gives the stated energy limit.
The unique energy zero on the increasing branch therefore
has \(\log(\varpi_{\rm g}/\varpi_{\rm m})\to1\).
Substitution into \eqref{eq coalescing scaled curve} gives
\eqref{eq coalescing ground gap}.
\end{proof}

For \(n\ge4\) the attainment argument and the integration
of the mass slope use only the endpoint estimates and the
low-frequency mass identity proved in
Corollary~\ref{cor LN higher uniform}. The conclusions and
asymptotic formulas above therefore extend to those dimensions.

\begingroup\color{black}
\subsection{Second-order threshold location in dimensions two and three}

For fixed separated powers, the thresholds can be located more
precisely using only the unit-frequency pure-power profile and a
radial linearized equation. The stationary variational conclusion
also extends through the Sobolev exponent for the defocusing term.

\begin{proposition}[Threshold location in dimensions two and three]
\label{prop threshold corrections}
Let \(n\in\{2,3\}\), \(q_c=1+4/n\), and fix any finite \(p>q_c\). For
\(q>q_c\) sufficiently close to \(q_c\), let
\(\omega_{\rm m}\) be the frequency of minimum mass and
\(\omega_{\rm g}\) the frequency at which the higher-frequency
branch has zero energy. In the energy space
\(X_p=H^1(\mathbb R^n)\cap L^{p+1}(\mathbb R^n)\),
\(c_{\rm g}=M(\omega_{\rm g})\) is the first mass at which
\(m(c)\) is attained. For every \(c\ge c_{\rm g}\), the minimizers are
the translates and sign reversals of the higher-frequency
positive solution.

Set \(\delta=n/2-2/(q-1)\), \(b=(p-q)/(q-1)\), and
\(b_*=(p-q_c)/(q_c-1)\). Write \(W_{q,\sigma}\) for the local
centered positive branch of
\(-\Delta W+W=W^q-\sigma W^p\) at \(\sigma=0\), and set
\[
 C(q,\sigma)=Q(W_{q,\sigma}),\qquad C_0(q)=C(q,0),\qquad
 c_{\mathrm{ref}}=C_0(q_c).
\]
Let \(\alpha_*=\partial_\sigma C(q_c,0)/c_{\mathrm{ref}}>0\)
and \(\beta_*=\partial_{\sigma\sigma} C(q_c,0)/c_{\mathrm{ref}}\).
Then, as \(q\downarrow q_c\),
\begin{align}
 \omega_{\rm m}
  &\sim \left(\frac{\delta}{b_*\alpha_*}\right)^{1/b_*},
 &\omega_{\rm g}
  &\sim \left(\frac{(1+b_*)\delta}{b_*\alpha_*}\right)^{1/b_*},
 \label{eq threshold frequency}\\
 \log\frac{\omega_{\rm g}}{\omega_{\rm m}}
  &=\frac{\log(1+b)}{b}
    +\delta\left(\frac1{1+b_*}
        -\frac{\beta_*}{(1+2b_*)\alpha_*^2}\right)
    +o(\delta).\label{eq threshold ratio}
\end{align}
In the leading term of \eqref{eq threshold ratio},
\(b\) is evaluated at \(q\). The two masses satisfy
\begin{align}
 c_{\rm m}
 &=c_{\mathrm{ref}}+\frac{c_{\mathrm{ref}}}{b_*}\delta\log(1/\delta)
   +K_{\rm m}\delta+o(\delta),\label{eq threshold mass}\\
 c_{\rm g}
 &=c_{\mathrm{ref}}+\frac{c_{\mathrm{ref}}}{b_*}\delta\log(1/\delta)
   +K_{\rm g}\delta+o(\delta),\notag\\
 K_{\rm g}
 &=K_{\rm m}+c_{\mathrm{ref}}\left(1-\frac{\log(1+b_*)}{b_*}\right),
 \notag\\
 K_{\rm m}
 &=\frac8{n^2} C_0'(q_c)
     +\frac{c_{\mathrm{ref}}}{b_*}\bigl(1+\log(b_*\alpha_*)\bigr).
 \notag
\end{align}
\end{proposition}

\begin{proof}
\emph{The global attainment threshold.}
Corollary~\ref{thm planar LN fold} in dimension two and
Luo's theorem \cite[Theorem~3.1]{Luo-double-three} in dimension
three give the unique nondegenerate mass minimum
for \(q-q_c\) sufficiently small at fixed \(p>q_c\). Write \(\omega_*\) for the
upper frequency endpoint. The mass diverges at both endpoints
\cite[Theorems 3--4]{Lewin-Nodari-2020}. Along the branch,
\(dE(u_\omega)/d\omega=-\omega M'(\omega)\). The
low-frequency rescaling below gives \(E(u_\omega)\to0\) as
\(\omega\downarrow0\). Thus the energy increases from zero on
\((0,\omega_{\rm m})\), decreases on
\((\omega_{\rm m},\omega_*)\), and tends to \(-\infty\) at
\(\omega_*\) since \(M\to\infty\) and \(\omega\ge\omega_{\rm m}\)
on the increasing mass branch. This gives the unique
\(\omega_{\rm g}\).

For every \(c>0\), mass-preserving dilation of a smooth trial
function gives \(m(c)\le0\). If \(m(c)<0\), take a
nonnegative radially decreasing minimizing sequence by
rearrangement. The inequality \(F(t)\le C t^2\) bounds it in
\(H^1\). Sobolev embedding bounds the focusing term, so the energy bounds it
in \(L^{p+1}\). Radial compactness in \(L^{q+1}\) and Fatou's
lemma give a limit \(v\in X_p\) with
\(0<Q(v)\le c\) and \(E(v)\le m(c)<0\). If \(Q(v)<c\),
the spatial dilation \(v(x/s^{1/n})\), with \(s=c/Q(v)>1\),
has mass \(c\) and energy
\[
 sE(v)+\tfrac12(s^{1-2/n}-s)\|\nabla v\|_2^2<m(c).
\]
This proves attainment whenever the infimum is negative.

The modulus of any minimizer is itself a minimizer and hence
a weak nonnegative solution by the multiplier rule in \(X_p\).
Testing with \((u-T)_+\) for large \(T\) bounds its amplitude,
since \(t^q-t^p-\omega t<0\) for \(t>T\). Elliptic
regularity makes the original minimizer continuous, and the
strong maximum principle makes its modulus strictly positive.
The resulting positive profile decays at infinity by
local elliptic estimates and square integrability.
The exterior Dirichlet eigenfunction test excludes \(\omega<0\). At \(\omega=0\), testing the equation
gives \(\int u^{q+1}>\int u^{p+1}\), whereas the Pohozaev
identity would require
\[
 \left(\frac n{q+1}-\frac{n-2}{2}\right)\int u^{q+1}
 =\left(\frac n{p+1}-\frac{n-2}{2}\right)\int u^{p+1}.
\]
The left coefficient is positive and strictly larger than
the right coefficient. Thus every minimizer lies on the
positive branch up to sign and translation. At masses below
\(c_{\rm g}\) there are only positive-energy profiles or no
profiles. The negative-infimum attainment argument therefore
gives \(m(c)=0\) without attainment there. At \(c_{\rm g}\)
the zero-energy profile attains \(m(c_{\rm g})=0\), since a
negative infimum would be attained by a negative-energy profile.
Above \(c_{\rm g}\) the higher-frequency profile has negative
energy and is the only candidate for attainment.

\emph{The asymptotic locations.}
Rescaling gives \(M(\omega)=\omega^{-\delta}C(q,\sigma)\),
\(\sigma=\omega^b\). In both dimensions, \(q_c>2\) and
\(H^2\) embeds in \(L^\infty\), so the odd extensions of the
two power maps are twice continuously differentiable from
\(H^2\) to \(L^2\), jointly with \(q\) near \(q_c\).
Radial invertibility at the pure power gives the local branch
by the implicit function theorem. Its positive representative
for \(\sigma\ge0\) is identified by the low-frequency
rescaling, or by testing with the negative part, whose
supremum norm is small. With
\(\alpha=\partial_\sigma C(q,0)/C_0(q)\) and
\(\beta=\partial_{\sigma\sigma}C(q,0)/C_0(q)\), we have
\[
 C(q,\sigma)/C_0(q)
     =1+\alpha\sigma+\tfrac12\beta\sigma^2+o(\sigma^2).
\]
The remainder is uniform near \(q_c\), with derivative
\(o(\sigma)\). As in Theorem~\ref{thm mixture LN fold},
\[
 \partial_\sigma C(q,0)
 =\left(\frac1{q-1}-\frac n{2(p+1)}\right)
   \int W_{q,0}^{p+1},
\]
which is positive at \(q=q_c\) and for \(q\) close enough.
Set \(d_q=\delta/(b\alpha)\). Solving
\(\delta=b\sigma \partial_\sigma C/C\) at the minimum gives
\[
 \sigma_{\rm m}=d_q\left[1+
  \frac{\delta}{b}\left(1-\frac{\beta}{\alpha^2}\right)
  +o(\delta)\right].
\]
The rescaled energy is \(O(\omega^{1-\delta})\) at zero.
Integrating \(-\omega M'(\omega)\) from zero yields
\[
 \frac{E(u_\omega)}{C_0(q)\omega^{1-\delta}}
 =\frac{\delta}{1-\delta}
  -\frac{b-\delta}{1+b-\delta}\alpha\sigma
  -\frac{2b-\delta}{1+2b-\delta}\frac{\beta}{2}\sigma^2
  +o(\sigma^2).
\]
The leading terms bracket the zero at
\(\sigma_{\rm g}\sim(1+b)d_q\). Substitution to the next
order gives
\[
 \sigma_{\rm g}=(1+b)d_q\left[1+\delta\left(
  1+\frac{1}{b(1+b)}
  -\frac{\beta(1+b)^2}{b(1+2b)\alpha^2}\right)+o(\delta)\right].
\]
Taking \(b\)-th roots and then the logarithm of their ratio
proves \eqref{eq threshold frequency}--\eqref{eq threshold ratio}.
For the masses, use \(M=C(q,\sigma)\sigma^{-\delta/b}\),
\(q-q_c=(8/n^2)\delta+O(\delta^2)\), and the leading values of
\(\sigma_{\rm m}\) and \(\sigma_{\rm g}\). This proves
\eqref{eq threshold mass} and the expansion at attainment.

For explicit evaluation of the coefficients, put \(W=W_{q_c,0}\),
\(L=-\Delta+1-q_cW^{q_c-1}\), and
\(\Lambda W=W/(q_c-1)+(x\cdot\nabla W)/2\).
Then \(L\Lambda W=-W\). Differentiating in \(q\) gives

\[
 C_0'(q_c)=-\int\Lambda W\,W^{q_c}\log W.
\]

Differentiating twice in \(\sigma\) and using self-adjointness
gives, with the centered radial solution \(Z=-L^{-1}W^p\),
\[
 c_{\mathrm{ref}}\beta_*=
 \|Z\|_2^2-\int\Lambda W\,
  \bigl(q_c(q_c-1)W^{q_c-2}Z^2-2pW^{p-1}Z\bigr).
\]
\end{proof}
\endgroup

\begingroup\color{black}
\subsection{Energy separation at equal mass in dimension three}

\begin{proposition}[Energy gap between the two normalized solutions]
\label{prop n3 equal mass energy}
Consider either of the following near-critical regimes in
dimension three.
\begin{itemizeminus}
\item Fix \(p>q_c=7/3\) and let \(q\downarrow q_c\) from above in
the double-power equation of Proposition~\ref{prop threshold corrections}.
Put \(\xi=\omega\), \(\kappa=3/2-2/(q-1)\),
\(B=(p-q_c)/(q_c-1)\), and
\[
 R(s)=\frac{e^{Bs}-1}{B}-s,\qquad
 \Psi(s)=e^s-\frac{e^{(1+B)s}}{1+B}.
\]
\item For the divided equation in Theorem~\ref{thm coalescing ground},
let \(\eta=q-q_c\downarrow0\) and \(\varepsilon=p-q\downarrow0\)
jointly, allowing \(\varepsilon=0\). Put \(\xi=\varpi\),
\(\kappa=3\eta(\eta+\varepsilon)/(2(q_c-1)^2)\), and
\[
 R(s)=s^2/2,\qquad \Psi(s)=e^s(1-s).
\]
\end{itemizeminus}
Write \(M(\xi)\) for the mass curve of the equation in use,
and write \(\xi_{\rm m}\) and \(c_{\rm m}\) for its minimizing
frequency and minimum mass. For \(c>c_{\rm m}\), denote the
two frequencies by \(\xi_-(c)<\xi_{\rm m}<\xi_+(c)\) and the
corresponding energies by \(E_-(c)\) and \(E_+(c)\).
For every such \(c\) one has
\begin{equation}\label{eq n3 exact energy gap}
 E_-(c)-E_+(c)=\int_{c_{\rm m}}^c
                   \bigl(\xi_+(a)-\xi_-(a)\bigr)\,da>0.
\end{equation}
At fixed exponents this gives the sharp fold law
\[
 E_-(c)-E_+(c)
 \sim \frac{4}{3}\sqrt{\frac{2}{M''(\xi_{\rm m})}}\,
                (c-c_{\rm m})^{3/2}
 \qquad (c\downarrow c_{\rm m}).
\]

For \(h>0\), let \(s_-(h)<0<s_+(h)\) solve \(R(s)=h\)
and set \(s_\pm(0)=0\). Define
\[
 \Gamma(h)=\Psi(s_-(h))-\Psi(s_+(h))
          =\int_0^h \bigl(e^{s_+(a)}-e^{s_-(a)}\bigr)\,da.
\]
For every fixed \(H>0\), the following relative asymptotic
holds uniformly for \(0<h\le H\) in either parameter limit:
\begin{equation}\label{eq n3 scaled energy gap}
 \frac{E_-(c_{\rm m}+c_{\rm m}\kappa h)-
       E_+(c_{\rm m}+c_{\rm m}\kappa h)}
      {c_{\rm m}\kappa\,\xi_{\rm m}\,\Gamma(h)}\longrightarrow 1 .
\end{equation}
In particular,
\(\Gamma(h)\sim \tfrac43\sqrt{2/R''(0)}\,h^{3/2}\) as \(h\downarrow0\),
where \(R''(0)=B\) for fixed \(p\) and \(R''(0)=1\) for coalescing
powers. In the coalescing regime,
\(\Gamma(h)=2(z\cosh z-\sinh z)\), with \(z=\sqrt{2h}\).
At the attainment mass in that regime,
\begin{equation}\label{eq n3 coalescing energy cost}
 E_-(c_{\rm g})\sim \frac2e\,c_{\rm m}\kappa\,\xi_{\rm m}.
\end{equation}
The minimizer there has energy \(E_+(c_{\rm g})=0\).
\end{proposition}

\begin{proof}
The mass curve has exactly one nondegenerate minimum and
is strictly monotone on either side. This follows in the
first regime from the theorem of Luo used in
Proposition~\ref{prop threshold corrections} and in
the second from Theorem~\ref{thm uniform double fold}.
Fixed-frequency nondegeneracy gives differentiable
profiles on the branch. The identity
\(dE(u_\xi)/d\xi=-\xi M'(\xi)\) gives
\(E_\pm'(c)=-\xi_\pm(c)\) for \(c>c_{\rm m}\).
Their energies agree at \(c_{\rm m}\) by continuity. This
proves \eqref{eq n3 exact energy gap}. Taylor expansion of
\(M\) at \(\xi_{\rm m}\) gives
\(\xi_\pm(c)-\xi_{\rm m}\sim
 \pm\sqrt{2(c-c_{\rm m})/M''(\xi_{\rm m})}\)
and integration gives the fixed-exponent law.

Now use the scaled mass function
\[
 R_\kappa(s)=\frac{M(\xi_{\rm m}e^s)-c_{\rm m}}{c_{\rm m}\kappa}.
\]
We have \(R_\kappa(0)=R_\kappa'(0)=0\).
In the fixed-\(p\) limit, the notation of
Proposition~\ref{prop threshold corrections} gives
\(M=\xi^{-\kappa}C(q,\sigma)\) and
\(\sigma=\sigma_{\rm m}e^{bs}\). Hence, with
\(J=d\log M/ds\),
\[
 J=-\kappa+b\sigma C_\sigma/C,\qquad
 J'=b^2\sigma C_\sigma/C+
        b^2\sigma^2\partial_\sigma(C_\sigma/C).
\]
Since \(\alpha\,\sigma_{\rm m}\sim\kappa/b\),
it follows that \(J/\kappa\to e^{Bs}-1\) and
\(J'/\kappa\to Be^{Bs}\) locally uniformly in \(s\).
In the coalescing limit the proof of
Theorem~\ref{thm coalescing ground} gives
\(J/\kappa\to s\) and \(J'/\kappa\to1\) with the same
uniformity. In both cases \(M(\xi_{\rm m}e^s)/c_{\rm m}\to1\)
by integration of \(J\), so \(R_\kappa\to R\) in \(C^2\)
on every bounded interval.

The two roots \(s_{\kappa,\pm}(h)\) of \(R_\kappa(s)=h\)
converge uniformly to \(s_\pm(h)\) for \(0\le h\le H\).
Indeed both roots stay on a fixed bounded interval by
choosing its endpoints with \(R>H\), and strict monotonicity
on either side of the minimum identifies their limits.
For control down to \(h=0\), factor
\[
 R_\kappa(s)=s^2 A_\kappa(s),\qquad
 A_\kappa(s)=\int_0^1(1-t)R_\kappa''(ts)\,dt.
\]
Then \(A_\kappa\) converges uniformly to the corresponding
factor for \(R\), which is positive on the interval.
Consequently \(s_{\kappa,\pm}(h)/\sqrt h\) converge uniformly
on \(0<h\le H\). The same uniform convergence holds for
\((e^{s_{\kappa,+}(h)}-e^{s_{\kappa,-}(h)})/\sqrt h\),
whose limit is positive and extends continuously to
\(h=0\) with value \(2\sqrt{2/R''(0)}\).
Inserting the scaled inverse frequencies into
\eqref{eq n3 exact energy gap} proves the relative estimate
\eqref{eq n3 scaled energy gap} and the stated asymptotic of
\(\Gamma\). The expression for \(\Gamma\) in terms of
\(\Psi\) follows from \(\Psi'(s)=-e^s R'(s)\) and continuity
at \(h=0\).

Finally, in the coalescing regime,
\((c_{\rm g}-c_{\rm m})/(c_{\rm m}\kappa)\to1/2\)
by \eqref{eq coalescing ground gap}. At \(h=1/2\), the two
limiting roots are \(-1\) and \(1\), and
\(\Psi(-1)-\Psi(1)=2/e\). This proves
\eqref{eq n3 coalescing energy cost}.
\end{proof}
\endgroup

\section{Spectral refinements and slope tests}

\label{app spectral refinements}

\begingroup\color{black}
\subsection{The small radial eigenvalue pair in dimension three}

\begin{proposition}[Spectral scale near the mass minimum]
\label{prop n3 spectral asymptotics}
Let \(n=3\), \(q_c=7/3\), \(W=W_{q_c}\), and
\[
 \mathcal C=\frac{16 Q(W)}
                    {\displaystyle\int_{\mathbb R^3}|x|^2W(x)^2\,dx}.
\]
Use \(\xi\) for the frequency in the equation under
consideration, and put \(s=\log(\xi/\xi_{\rm m})\), where
\(\xi_{\rm m}\) is the mass-minimizing frequency.
For the linearized Schr\"odinger flow there is a small radial
eigenvalue pair \(\pm\lambda_{\rm lin}\) on either side of
the mass minimum. The following limits hold locally uniformly
for bounded \(s\), with the square of the pair continued by
zero at \(s=0\).

\begin{itemizeminus}
\item For the original double power, fix \(7/3<p<5\) and
let \(q\downarrow7/3\) from above. Put
\(\delta=3/2-2/(q-1)\), \(b_*=(p-7/3)/(4/3)\), and
\(\xi=\omega\). Then
\[
 \frac{\lambda_{\rm lin}^2}{\xi^2\delta}
   \longrightarrow \mathcal C(1-e^{b_*s}).
\]
\item For the divided equation, let
\(\eta=q-7/3\downarrow0\) and \(\varepsilon=p-q\downarrow0\)
jointly, including \(\varepsilon=0\) for the logarithmic law.
Put \(k=3\eta(\eta+\varepsilon)/(2(q_c-1)^2)\)
and \(\xi=\varpi\). Then
\[
 \frac{\lambda_{\rm lin}^2}{\xi^2 k}\longrightarrow -\mathcal C s.
\]
\end{itemizeminus}
For fixed \(s<0\) the pair is real and determines a positive
radial growth rate. For fixed \(s>0\) it is purely imaginary.
At the attainment frequency on the increasing branch its
modulus satisfies
\[
 \frac{|\lambda_{\rm lin}(\xi_{\rm g})|}{\xi_{\rm g}\sqrt{\delta}}
       \longrightarrow\sqrt{\mathcal C b_*}
 \quad\text{in the fixed-\(p\) limit},\qquad
 \frac{|\lambda_{\rm lin}(\xi_{\rm g})|}{\xi_{\rm g}\sqrt{k}}
       \longrightarrow\sqrt{\mathcal C}
 \quad\text{in the coalescing limit}.
\]
\end{proposition}

\begin{proof}
Use the low-frequency rescaling
\(u_\xi(x)=A V(\sqrt\xi\,x)\) from the relevant mass-curve
theorem, with positive amplitude factor \(A\). On bounded
\(s\)-intervals, the unit-frequency profile \(V\) tends to
\(W\) in \(H^2\) and uniformly. Its two unit-frequency
linearized operators \(\widehat L_\pm\) converge to
\[
 L_{+,c}=-\Delta+1-q_c W^{q_c-1},\qquad
 L_{-,c}=-\Delta+1-W^{q_c-1}
\]
as bounded perturbations of \(-\Delta+1\). This follows
from the small-parameter profile equations, including the
uniform logarithmic power bounds in the divided equation.
The radial inverse of \(\widehat L_+\) is uniformly bounded,
and the imaginary block has a simple kernel spanned by
\(V\), with a uniform positive gap on its complement.
Write
\(\widehat G=(\widehat L_-|_{V^\perp})^{-1}P_{V^\perp}\),
where \(P_{V^\perp}\) is the orthogonal projection in
radial \(L^2\). These inverses converge in operator norm to
the corresponding critical inverses. For the imaginary
block this follows by adding the projection onto its kernel
before taking the inverse and then subtracting that projection.

For the unit-frequency spectral parameter \(\zeta\), apply
the constrained eigenvalue reduction in
Theorem~\ref{thm mixture fold dynamics}. The scalar equation
is
\[
 \Phi(\zeta)=\langle V,(\widehat L_+-\zeta\widehat G)^{-1}V\rangle=0,
 \qquad \lambda_{\rm lin}^2=-\xi^2\zeta .
\]
For the last identity the linearized generator scales by the
factor \(\xi\) under the spatial rescaling.
Differentiation of the original profile in its frequency
gives 
\[
 M'(\xi)=-\langle u_\xi,L_+^{-1}u_\xi\rangle.
\]

Since \(M(\xi)=A^2\xi^{-3/2}Q(V)\), rescaling the pairing
gives the exact identity
\[
 \Phi(0)=-Q(V)J(s),\qquad
 J(s)=\frac{d\log M}{d\log\xi}.
\]
At the critical limiting profile let
\(\Lambda W= W/(q_c-1)+\tfrac12 x\cdot\nabla W\).
Then \(L_{+,c}^{-1}W=-\Lambda W\) and
\(\langle W,\Lambda W\rangle=0\).
Writing \(G_c=(L_{-,c}|_{W^\perp})^{-1}P_{W^\perp}\),
the limiting derivative of \(\Phi\) is the positive number
\[
 D_c=\langle \Lambda W,G_c\Lambda W\rangle
          =\frac1{16}\int |x|^2W^2.
\]
Indeed \(L_{-,c}(|x|^2W)=-8\Lambda W\),
and integration by parts gives

\[
 \langle \Lambda W,|x|^2W\rangle=-\tfrac12\int |x|^2W^2.
\]

The projection of \(|x|^2W\) onto \(W\) does not contribute.

The simple zero of the limiting scalar equation gives a
unique nearby real \(\zeta\), with
\(\zeta=(Q(W)/D_c+o(1))J(s)\) uniformly on the stated
intervals. This follows from the mean value theorem and
uniform convergence of \(\partial_\zeta\Phi\) near zero.
The exact mass slope has opposite signs on the two sides of
the minimum. In the fixed-power limit the proof of
Theorem~\ref{thm mixture LN fold} with \(\nu=\delta_p\) gives
\(J(s)/\delta\to e^{b_*s}-1\). In the coalescing limit
the proof of Theorem~\ref{thm coalescing ground} gives
\(J(s)/k\to s\). These imply both limits for the pair.
Finally, \(s_{\rm g}\to b_*^{-1}\log(1+b_*)\) in the first
regime and \(s_{\rm g}\to1\) in the second. Substituting
these values gives the assertions at attainment.
\end{proof}
\endgroup

\begingroup\color{black}
\subsection{Restrictions on turning frequencies in dimension three}

For \(q>7/3\), the endpoint asymptotics of Lewin and Rota
Nodari \cite[Theorems~3 and~4]{Lewin-Nodari-2020} give negative
mass slope near zero and positive mass slope near the upper
frequency endpoint. The remaining difficulty is controlling
the zeros of the slope between these intervals. A finite-dimensional
restriction of the radial Hessian excludes turning points
in part of the interior and gives a test for the direction
of crossing at any remaining zero.

\begin{proposition}[A slope bound in dimension three]
\label{prop three turning test}
Let \(p>q>7/3\), and let \(u=u_\omega\) be the positive centered
profile at any admissible frequency in dimension three. Put
\[
 T=\int_{\mathbb R^3}|\nabla u|^2,\qquad
 \beta=\frac{\int_{\mathbb R^3}u^{p+1}}{T},\qquad
 \mathcal V=\frac{7-3q}{2}
          +\frac{9(p-1)(p-q)}{4(p+1)}\,\beta.
\]
Then \(4+\mathcal V>0\) and
\begin{equation}\label{eq three virial bound}
 M'(\omega)<\frac{9 M(\omega)^2}{T}
                         \frac{\mathcal V}{4+\mathcal V}.
\end{equation}
In particular, every critical frequency of the mass curve satisfies
\begin{equation}\label{eq three beta turn}
 \beta>\frac{2(p+1)(3q-7)}{9(p-1)(p-q)}.
\end{equation}
The estimate holds at every admissible frequency when \(q>5\)
as well.

If \(z\) is the centered radial solution of \(L_+z=-u\),
then
\begin{equation}\label{eq three turn second derivative}
 M''(\omega)=3\|z\|_2^2-\int_{\mathbb R^3} f''(u)\,z^3 .
\end{equation}
Here \(M'(\omega)=0\) if and only if \(\langle u,z\rangle=0\).
Thus strict positivity of the right-hand side of
\eqref{eq three turn second derivative} at every zero in
the region \eqref{eq three beta turn} suffices for exactly
one critical frequency, a nondegenerate global minimum.
\end{proposition}

\begin{proof}
The radial operator \(L_+\) is invertible by
\cite[Theorem~2]{Lewin-Nodari-2020} and has exactly one
negative eigenvalue. For the latter fact, fix \(p\), vary
\(q\) to an exponent in \((2,7/3)\), and hold
\(\omega/\omega_*(q,p)\) fixed in \((0,1)\). Here
\(\omega_*(q,p)=\max_{t>0}2F(t)/t^2\) varies smoothly by
the explicit nondegenerate maximum. Radial invertibility
and the implicit function theorem in \(H^2\) give a
continuous branch along this path. Positivity follows by
testing the small negative part and then applying the
strong maximum principle. Since the essential spectrum
starts at \(\omega>0\) and the radial kernel is trivial,
the negative index is constant. For the subcritical
exponent the small-frequency rescaling gives index one
from the pure-power profile, and the index is constant
along that branch as well, as in the proof of
Theorem~\ref{thm mixture fold dynamics}.

Write \(Y=x\cdot\nabla u\) and \(D=Y+3u/2\). The two
functions are linearly independent, and \(\langle u,D\rangle=0\).
Differentiating the spatial rescaling gives \(L_+Y=-2\Delta u\).
The Pohozaev identity and integration by parts then yield
\[
 \langle L_+Y,Y\rangle=-T,\qquad
 \langle L_+Y,D\rangle=2T.
\]
Also 
\[
 \langle L_+D,D\rangle=T\mathcal V.
\]
 Indeed \(D\)
is the derivative of the mass-preserving dilation, and
the second variation of the energy along that dilation is
\[
 (2-\ell_q)\frac{\ell_q}{q+1}\int u^{q+1}
   +(\ell_p-2)\frac{\ell_p}{p+1}\int u^{p+1}
   =T\mathcal V,\qquad \ell_r=\frac32(r-1),
\]
using the first-variation Pohozaev identity in the last step.

The frequency derivative is \(z=\partial_\omega u\), so
\(L_+z=-u\) and \(\langle u,z\rangle=M'(\omega)\).
The functions \(Y,D,z\) are linearly independent.
Indeed, if \(z=a_1Y+a_2u\), its equation and the identity
\(L_+u=-(q-1)u^q+(p-1)u^p\) imply
\(2a_1-a_2(q-1)=0\), \(-2a_1+a_2(p-1)=0\), and
\(2\omega a_1=1\). These equations are incompatible
because \(p>q\).

On the form-orthogonal complement of \(Y\) in the radial
form domain, the quadratic form of \(L_+\) is positive
definite. In fact, the negative index is one, and a null
vector of this nonnegative restricted form would be
form-orthogonal to the complement and to \(Y\), hence
would lie in the radial kernel. The Gram determinants on
\(\operatorname{span}\{Y,D\}\) and
\(\operatorname{span}\{Y,D,z\}\) are therefore strictly
negative. In the latter basis the matrix is
\[
 \begin{pmatrix}
  -T&2T&3M\\
  2T&T\mathcal V&0\\
  3M&0&-M'
 \end{pmatrix}.
\]
The two determinants give \(4+\mathcal V>0\) and
\eqref{eq three virial bound}, respectively.
At \(M'=0\) the strict bound implies \(\mathcal V>0\).
This proves \eqref{eq three beta turn}.

The profile branch is \(C^2\) in \(H^2\) since both powers
are greater than two. Differentiating its equation twice gives

\[
 L_+\partial_\omega^2u=-2z+f''(u)z^2.
\]

Pairing this equation with \(z\) and using \(L_+z=-u\)
gives \eqref{eq three turn second derivative}.
If that expression is positive at every critical frequency,
each zero is isolated and changes the slope from negative
to positive. The endpoint signs imply at least one such zero,
and two such crossings would require another zero between them.
\end{proof}

The bound \eqref{eq three virial bound} is the
three-dimensional form of the estimate in
\cite[Lemma~4.1]{Lewin-Nodari-2020}, here without a
small-frequency restriction for \(q>5\).
The choice of spatial scaling \(Y=x\cdot\nabla u\) gives
a negative direction uniformly over the entire branch.
For the cubic--quintic pair the estimate reduces to the
strict slope bound of \cite[Theorem~2.2]{Killip-Oh-Pocovnicu-Visan}.
The proof of
Theorem~\ref{thm analytic cubic intervals} discusses the
consequence for the cubic--quintic turning frequency.
\endgroup

\begingroup\color{black}
\subsection{A variational formula for the mass slope}

\begin{proposition}[Projected mass-slope formula]
\label{prop projected mass slope}
Under the hypotheses of Proposition~\ref{prop three turning test},
write \(\mathfrak q(h,k)=\langle L_+h,k\rangle\) on the real radial
\(H^1\) space, and \(\mathfrak q(h)=\mathfrak q(h,h)\). Set
\(Y=x\cdot\nabla u\), \(D=Y+3u/2\), and
\[
 \mathcal H=\{h\in H^1_{\rm rad}:\langle u,h\rangle=0,\
                              \mathfrak q(Y,h)=0\},
 \qquad
 \mathcal S=
 \sup_{0\ne h\in\mathcal H}
 \frac{\mathfrak q(D,h)^2}{T\,\mathfrak q(h)}.
\]
Then \(\mathfrak q\) is positive and coercive on \(\mathcal H\), and
\begin{equation}\label{eq projected mass slope}
 4+\mathcal V-\mathcal S>0,\qquad
 M'(\omega)=\frac{9M(\omega)^2}{T}\,
       \frac{\mathcal V-\mathcal S}{4+\mathcal V-\mathcal S}.
\end{equation}
In particular, the exact turning-point condition is
\(\mathcal V=\mathcal S\).

There is an explicit strictly positive lower bound for \(\mathcal S\).
Let \(a(t)=t^{q-1}-t^{p-1}\) and \(B(t)=4a(t)-3ta'(t)\).
In \(L^2(u^2\,dx)\), let \(\phi(u)\) be the residual of \(B(u)\)
after orthogonal projection onto \(\operatorname{span}\{1,a(u)\}\).
Then \(h=u\phi(u)\) satisfies
\begin{equation}\label{eq projected slope moment test}
 0<\frac{\bigl(\int u^2\phi(u)^2\bigr)^2}
           {4T\,\mathfrak q(h)}\le\mathcal S.
\end{equation}
All quantities in this estimate are obtained from the stationary
profile and its power integrals. More generally, taking
\(u\) times polynomials in \(u\) with the same projection onto
\(\{1,a(u)\}^{\perp}\) gives finite-dimensional lower bounds for
\(\mathcal S\) that increase to its exact value.
\end{proposition}

\begin{proof}
Put \(\mathcal K=\{h:\mathfrak q(Y,h)=0\}\) in the radial
form domain. The radial negative index is one, the operator has
no radial kernel, and \(\mathfrak q(Y)=-T<0\), by the proof of
Proposition~\ref{prop three turning test}. The spectral gap on
the positive spectral subspace and the bounded potential give
\(H^1\) coercivity on \(\mathcal K\). To see this directly, for
the \(L^2\)-normalized negative eigenfunction \(e\) with eigenvalue
\(-\lambda_0\), write \(Y=y_-e+Y_+\) and \(h=h_-e+h_+\).
The orthogonality condition gives
\[
 \lambda_0 h_-^2
 \le \frac{\mathfrak q(Y_+)}{\lambda_0 y_-^2}
                  \,\mathfrak q(h_+),
\]
where the ratio is strictly less than one because \(\mathfrak q(Y)<0\).
The gap controls \(\|h_+\|_2\), and the bounded potential then
controls its \(H^1\) norm by \(\mathfrak q(h_+)\).
Thus \(\mathcal K\), with inner product \(\mathfrak q\), is a
Hilbert space with norm equivalent to the radial \(H^1\) norm
on this subspace.

Let \(z=\partial_\omega u\),
\(D^\sharp=D+2Y\), and \(z^\sharp=z+(3M/T)Y\).
The Gram matrix in the proof of
Proposition~\ref{prop three turning test} shows that both
vectors are in \(\mathcal K\) and satisfy
\[
 \mathfrak q(D^\sharp)=T(4+\mathcal V),\qquad
 \mathfrak q(z^\sharp)=9M^2/T-M',\qquad
 \mathfrak q(D^\sharp,z^\sharp)=6M .
\]
For \(h\in\mathcal K\), one has
\(\mathfrak q(z^\sharp,h)=-\langle u,h\rangle\).
Since \(z^\sharp\ne0\), its orthogonal complement in
\(\mathcal K\) is precisely \(\mathcal H\).
The squared norm of the projection of \(D^\sharp\) onto
\(\mathcal H\) is \(T\mathcal S\).
Subtracting this from \(\mathfrak q(D^\sharp)\) gives
\[
 T(4+\mathcal V-\mathcal S)
       =\frac{36M^2}{9M^2/T-M'}>0 ,
\]
which proves \eqref{eq projected mass slope}.

For the moment test, \(L_+Y=2(f(u)-\omega u)\) and
\(L_+D=u(B(u)/2-2\omega)\).
The two projection conditions thus give \(h=u\phi(u)\in\mathcal H\)
and
\(\mathfrak q(D,h)=\tfrac12\int u^2\phi(u)^2\).
The residual is nonzero: \(1,a(t),B(t)\) are linearly
independent on \((0,u(0))\), since \(p>q\) and
\(B=4a-3ta'\).
This proves \eqref{eq projected slope moment test}.
The ground-state transform and the equation for \(u\) give
\begin{align*}
 \mathfrak q(h)&=\int u^2\phi'(u)^2|\nabla u|^2-\int u^3a'(u)\phi(u)^2,\\
 \int u^s|\nabla u|^2&=\frac{1}{s+1}
                 \int u^{s+1}(f(u)-\omega u),\qquad s\ge0 .
\end{align*}
They express the bound entirely by power integrals.
For the density assertion, a smooth radial function supported
in an annulus can be written as \(u\phi(u)\) with
\(\phi\) smooth and supported inside \((0,u(0))\), since \(u\)
decreases strictly for \(r>0\). Such annular test functions
are dense in radial \(H^1(\mathbb R^3)\).
Approximating \(\phi\) and its first derivative uniformly
by polynomials gives approximation in \(H^1\) of \(u\phi(u)\).
Removing the components along \(1,a(u)\) is a bounded map
on \(H^1\) after multiplication by \(u\) and projects onto
\(\mathcal H\). Thus the projected polynomial spaces are
dense in \(\mathcal H\), which proves the convergence claim.
\end{proof}

The first moment test strictly improves the upper slope
bound \eqref{eq three virial bound} at every frequency,
because \(v/(4+v)\) increases strictly for \(v>-4\).
In particular, every zero of \(M'\) must satisfy
\[
 \mathcal V\ge
 \frac{\bigl(\int u^2\phi(u)^2\bigr)^2}{4T\,\mathfrak q(u\phi(u))}.
\]
For the cubic--quintic equation this gives a positive
profile-dependent addition to the lower bound \(\beta>1/3\).
The formula determines the sign of \(M'\) from the
comparison between \(\mathcal V\) and the positive
variational correction \(\mathcal S\). At a zero of \(M'\),
the exact formula gives
\[
 M''=\frac{9M^2}{4T}(\mathcal V'-\mathcal S').
\]
Thus comparing the derivatives at the remaining zeros is
sufficient for the one-minimum conjecture.

\begin{remark}
At a critical frequency one also has
\[
 \int u^q z=\frac{(3p-7)M}{2(p-q)},\qquad
 \int u^p z=\frac{(3q-7)M}{2(p-q)} .
\]
Indeed \(\langle u,z\rangle=0\), and pairing \(L_+z=-u\)
with \(Y\) and \(u\) gives two linear equations for these
integrals. Moreover \(z\) has exactly one positive radial
component. Orthogonality to \(u>0\) ensures that there is
at least one. If there were two, restricting \(z\) to each
of them gives two disjoint \(H^1\) functions with
\(\mathfrak q(z_i)=-\int u z_i<0\), contradicting radial
negative index one. These restrictions on the frequency
derivative apply at every zero of \(M'\).
\end{remark}
\endgroup

\begingroup\color{black}
\subsection{Residual bounds for the slope and curvature}

The polynomial tests in Proposition~\ref{prop projected mass slope}
can rule out a turning point by proving \(M'<0\). An upper
bound on the variational correction can also certify \(M'>0\).
At frequencies where these tests leave the sign inconclusive,
translation invariance gives a localized sufficient test
for \(M''>0\).

\begin{proposition}[Two-sided slope and local curvature tests]
\label{prop slope residual curvature}
Use the hypotheses and notation of
Propositions~\ref{prop three turning test} and
\ref{prop projected mass slope}.

\begin{enumerate}
\item Let \(\gamma>0\) satisfy
\(\mathfrak q(v)\ge\gamma\|v\|_{H^1}^2\) on \(\mathcal H\).
For \(h\in\mathcal H\) put
\[
 S_h=\frac{2\mathfrak q(D,h)-\mathfrak q(h)}{T},\qquad
 R_h=L_+(D-h)-a_0u-a_1L_+Y ,
\]
where \(a_0,a_1\) are arbitrary real numbers. Then
\begin{equation}\label{eq slope residual bracket}
 S_h\le\mathcal S\le S_h+\frac{\|R_h\|_{H^{-1}}^2}{\gamma T}.
\end{equation}
In particular \(S_h>\mathcal V\) implies \(M'<0\), and
\(S_h+\|R_h\|_{H^{-1}}^2/(\gamma T)<\mathcal V\) implies \(M'>0\).

\item With \(z=\partial_\omega u\) one has
\begin{equation}\label{eq angular cancellation curvature}
 \int (f''(u)z-1)|\nabla u|^2=0,\qquad
 M''=2\|z\|_2^2-\int(f''(u)z-1)z^2 .
\end{equation}
In particular, for any \(\tau\in\mathbb R\),
\[
 M''=2\|z\|_2^2-\int(f''(u)z-1)
                          \bigl(z^2-\tau|\nabla u|^2\bigr).
\]
One sufficient condition, obtained at \(\tau=0\), is
\begin{equation}\label{eq compact region curvature}
 \int(f''(u)z-1)_+z^2<2\|z\|_2^2
\end{equation}
Here \(t_+=\max(t,0)\), and the integral only involves
the bounded region where \(f''(u)z>1\).

For an approximate radial solution \(v\in H^1\) of \(L_+z=-u\),
write
\[
 e=\|L_+^{-1}\|_{H^{-1}_{\rm rad}\to H^1_{\rm rad}}
             \|L_+v+u\|_{H^{-1}},\qquad A=\|f''(u)\|_\infty .
\]
Let \(C_3\) be a constant in
\(\|g\|_3\le C_3\|g\|_{H^1}\). Then
\begin{equation}\label{eq curvature error lower}
 \begin{aligned}
 M''\ \ge\ &
  2\bigl(\|v\|_2-e\bigr)_+^2
   -\int(f''(u)v-1)_+v^2\\
 & -3A C_3 e\bigl(\|v\|_3+C_3 e\bigr)^2 .
 \end{aligned}
\end{equation}
Thus a positive lower bound in \eqref{eq curvature error lower}
certifies a nondegenerate minimum at a zero of \(M'\).
\end{enumerate}
\end{proposition}

\begin{proof}
For the slope estimate, let \(h_*\) be the \(\mathfrak q\)-orthogonal
projection of \(D^\sharp\) onto \(\mathcal H\).
The projection identity gives
\[
 T(\mathcal S-S_h)=\mathfrak q(h_*-h).
\]
For $k\in\mathcal H$,
\[
 \mathfrak q(h_*-h,k)=\mathfrak q(D-h,k)=\langle R_h,k\rangle.
\]
Taking $k=h_*-h$ and using coercivity,
\[
 \gamma\|k\|_{H^1}^2\le\mathfrak q(k)
 \le\|R_h\|_{H^{-1}}\|k\|_{H^1}
 \quad\Longrightarrow\quad
 \mathfrak q(h_*-h)\le\gamma^{-1}\|R_h\|_{H^{-1}}^2.
\]

The slope conclusions follow from \eqref{eq projected mass slope}.

For the curvature estimate, differentiation of \(L_+z=-u\)
in the \(j\)-th spatial direction gives
\[
 L_+(\partial_j z)=(f''(u)z-1)\partial_j u.
\]
Since \(L_+(\partial_j u)=0\), testing with \(\partial_j u\)
and summing over \(j\) gives the first identity in
\eqref{eq angular cancellation curvature}. This uses the full
linearization, whose translation modes need not be radial.
The second identity is \eqref{eq three turn second derivative}
with one \(\|z\|_2^2\) absorbed into the integral.
Since \(u,z\in H^2(\mathbb R^3)\), they tend to zero at infinity.
As \(p>q>2\), the function \(f''(u)z\) tends to zero there as well.
This proves the boundedness claim and the sufficient test
\eqref{eq compact region curvature}.

The radial inverse exists from \(H^{-1}\) to \(H^1\) because the
bounded decaying potential is a compact perturbation of
\(-\Delta+\omega\) between these spaces and there is no radial kernel.
Thus \(\|z-v\|_{H^1}\le e\). For any real \(b\) with \(|b|\le A\),
the function \(G_b(t)=(bt-1)_+t^2\) has almost-everywhere
derivative bounded in absolute value by \(3A|t|^2\).
Using the segment between \(v\) and \(z\), Hölder's inequality gives
\[
 \left|\int G_{f''(u)}(z)-\int G_{f''(u)}(v)\right|
 \le 3A\|z-v\|_3\bigl(\|v\|_3+\|z-v\|_3\bigr)^2 .
\]
Combining this with the lower bound on \(\|z\|_2\) and
\eqref{eq angular cancellation curvature} proves
\eqref{eq curvature error lower}.
\end{proof}

Both residual tests can use a single bound on the positive
radial spectral gap. Let \(\nu>0\) be a lower bound on the
positive radial spectrum of \(L_+\). Put
\(C=\|(\omega-f'(u))_-\|_\infty\), where \(t_-=\max(-t,0)\),
and \(g=\min\{\nu,T/\|Y\|_2^2\}\). Then one may take
\[
 \gamma=\frac{T}{C\|Y\|_2^2(1+2(1+C)/g)},\qquad
 \|L_+^{-1}\|_{H^{-1}_{\rm rad}\to H^1_{\rm rad}}
                  \le 1+(1+C)/g .
\]
Writing the negative radial eigenvalue as $-\mu$, the test with $Y$ and the potential bound give
\[
 T/\|Y\|_2^2\le\mu\le C.
\]
The decomposition of Proposition~\ref{prop projected mass slope} yields on $\mathcal H$
\[
 \mathfrak q(h)\ge\frac{T}{C\|Y\|_2^2}\mathfrak q(h_+),\qquad
 \|h\|_2^2\le\frac2g\mathfrak q(h_+).
\]
Combining with the gradient term gives the stated $\gamma$. For the inverse bound, set $A(h)=\langle |L_+|h,h\rangle$. Then
\[
 A(h)\ge g\|h\|_2^2,\qquad A(h)\ge\mathfrak q(h),\qquad
 \|h\|_{H^1}^2\le[1+(1+C)/g]A(h).
\]
Testing $L_+h$ with $\operatorname{sgn}(L_+)h$, whose absolute spectral form equals $A(h)$, gives the inverse bound by duality.

In dimension three the map \(h\mapsto rh\) reduces the
radial spectral problem to a Dirichlet equation on the
half-line. To verify a candidate \(0<\nu<\omega\), one can
count the zeros of the solution of
\(-\psi''+(\omega-f'(u)-\nu)\psi=0\) with
\(\psi(0)=0\) and \(\psi'(0)=1\).
If it has only one zero in \((0,\infty)\), Sturm oscillation
on finite Dirichlet intervals and the min--max principle
exclude a second radial eigenvalue below \(\nu\).
For the tail it suffices to know that the potential in
this equation is positive there and that \(\psi,\psi'\)
have the same strict sign at the start of the tail.
\endgroup

\begingroup\color{black}
\subsection{The singular initial slope in dimensions three through six}

\begin{proposition}[Sharp slope at the lower endpoint]
\label{prop low dimensional initial slope asymptotic}
Let \(3\le n\le6\), \(p>q>q_{\rm S}=1+4/(n-2)\), and
let \(U\) be the fast-decaying zero-frequency profile.
With the unitary Fourier normalization, set
\[
 A=(2\pi)^{-n/2}\int(U^q-U^p),\qquad
 K_n=
 \begin{cases}
 A^2|\mathbb S^{n-1}|\displaystyle\int_0^\infty
               \frac{t^{n-1}\,dt}{(1+t^2)^3},&3\le n\le5,\\
 \tfrac12 A^2|\mathbb S^5|,&n=6 .
 \end{cases}
\]
Then the constants are positive and, as \(\omega\downarrow0\),
\[
 M'(\omega)\sim
 \begin{cases}
 -K_n\,\omega^{(n-6)/2},&3\le n\le5,\\
 -K_6\log(1/\omega),&n=6 .
 \end{cases}
\]
Consequently \(M(\omega)\sim 2K_3/\sqrt\omega\) for \(n=3\)
and \(M(\omega)\sim K_4\log(1/\omega)\) for \(n=4\).
In dimensions five and six, respectively,
\(M(0)-M(\omega)\sim2K_5\sqrt\omega\) and
\(M(0)-M(\omega)\sim K_6\omega\log(1/\omega)\).
\end{proposition}

\begin{proof}
We use \(R_\omega=(-\Delta+\omega)^{-1}\) and
\(X_\ell=\{v\in C_{\rm rad}:\sup_r(1+r)^\ell|v(r)|<\infty\}\)
for \(\ell>0\). For \(\ell=0\), use \(C_{0,\rm rad}\)
with the supremum norm. We first justify the convergence
and invertibility at the endpoint in the weights that will
be needed below.

The radial linearization about \(U\) has trivial kernel
among regular solutions \(h=O(r^{2-n})\), including in
dimensions three and four. For completeness, the Wronskian
argument in \cite[Appendix~A]{Lewin-Nodari-2020} uses
only this decay and \(h'=O(r^{1-n})\). To see this,
normalize a nonzero regular kernel vector to be positive
at zero. The regular homogeneous solution at positive
frequency has at most one zero by \cite[Lemma~7.3]{Lewin-Nodari-2020}.
Convergence of \(u_\omega\) to \(U\) and continuous dependence
for the radial equation then give at most one zero for \(h\).
There is at least one because \(h\) is orthogonal to the
positive negative eigenfunction of \(L_0\), by integration
by parts. A negative eigenvalue exists since the form at
\(U'\) is negative. If \(r_*\) is the zero of \(h\), choose
\(c\) so that \(J=U+c\,rU'\) vanishes at \(r_*\).
The Wronskian \(r^{n-1}(hJ'-Jh')\) vanishes at \(0\), at
\(r_*\) and at infinity. Its derivative is
\(-r^{n-1}h L_0J\), and \(L_0J\) is a nontrivial linear
combination of \(U^q,U^p\). Therefore \(L_0J\) has at most
one zero. The vanishing Wronskian at \(0,r_*\) places
that zero inside \((0,r_*)\), which makes the Wronskian
strictly monotone on \((r_*,\infty)\), a contradiction.
The integrations here are justified by the indicated
power decay and the exponential decay of the negative
eigenfunction.

Fix \(k<n-2\) sufficiently close to \(n-2\). The fixed-point
argument used in Theorem~\ref{thm endpoint turn asymptotics}
works in \(X_k\) since \(kq>n\).
In detail, \(R_\omega\to R_0\) in operator norm to \(X_k\)
and to \(\dot H^1\) on continuous sources dominated by
\((1+r)^{-n-\sigma}\) for a suitable \(\sigma>0\).
The Newton potential is compact into \(X_k\), and any
kernel vector of the derivative of \(u-R_0 f(u)\) is
\(O(r^{2-n})\) with derivative \(O(r^{1-n})\) by the
radial Newton formula. The preceding nondegeneracy then
gives an implicit branch converging in \(X_k\) and \(\dot H^1\).
For \(\omega>0\) the branch lies in \(H^1\) by the resolvent
equation, since its nonlinear source is in \(L^2\).
The negative-part test using \(q+1>2^\ast\), as in
Theorem~\ref{thm endpoint turn asymptotics}, and fixed-frequency
uniqueness identify it with the positive branch. Thus
\(u_\omega=O((1+r)^{-k})\) uniformly for small \(\omega\),
and \(f(u_\omega)\to f(U)\) in \(L^1\) and \(L^2\).

Take \(\ell=0\) if \(n=3,4\) and \(\ell=k-2\) if \(n=5,6\).
We choose \(k\) so that \(k(q-1)+\ell>n\), with
\(k>n/2\) in dimensions five and six. Hence \(R_\omega f'(u_\omega)\) acts compactly on \(X_\ell\)
at \(\omega=0\), and is continuous in operator norm there.
For the latter assertion, the profile convergence in \(X_k\)
gives weighted convergence of \(f'(u_\omega)\) with any
slightly smaller decay exponent. The strict excess in
\(k(q-1)+\ell>n\) then permits the same resolvent estimates.
A vector in the kernel of \(I-R_0f'(U)\) has fast decay
by the Newton formula, so \(I-R_\omega f'(u_\omega)\)
has a bounded inverse on \(X_\ell\) uniformly for small
\(\omega\). Differentiating the equation yields
\[
 (I-R_\omega f'(u_\omega))z=-R_\omega u_\omega,
 \qquad z=\partial_\omega u_\omega .
\]
For \(n=5,6\), the Newton potential of \((1+r)^{-k}\) is
\(O((1+r)^{2-k})\), so \(z\) is uniformly bounded in
\(X_{k-2}\). For \(n=3,4\), write
\[
 R_\omega u_\omega=R_\omega^2 f(u_\omega)
    =\int_0^\infty t e^{-\omega t} e^{t\Delta}f(u_\omega)\,dt .
\]
The uniform \(L^\infty\) bound on the source controls the
integral for \(t\le1\); for \(t\ge1\) use the \(L^1\)-to-\(L^\infty\)
heat estimate. It follows that
\(\|z\|_\infty=O(\omega^{-1/2})\) for \(n=3\) and
\(O(1+\log(1/\omega))\) for \(n=4\).

By the profile and derivative equations and Plancherel,
\[
 M'(\omega)=-\int_{\mathbb R^n}
       \frac{|\widehat{f(u_\omega)}(\xi)|^2}{(|\xi|^2+\omega)^3}\,d\xi
        +\langle R_\omega f(u_\omega), R_\omega(f'(u_\omega)z)\rangle .
\]
The second term is of lower order. In fact
\(f'(u_\omega)z\) has \(L^1\) and \(L^2\) norms
\(O(B_\omega)\), where \(B_\omega=\omega^{-1/2}\)
for \(n=3\), \(1+\log(1/\omega)\) for \(n=4\),
and \(1\) for \(n=5,6\).
On \(|\xi|\le1\) the cross term is bounded by
\[
 C B_\omega\int_0^1\frac{t^{n-1}}{(t^2+\omega)^2}\,dt .
\]
The integral is \(O(B_\omega)\). On \(|\xi|>1\) use the
\(L^2\) estimates to bound the cross term by \(O(B_\omega)\).
In each case \(O(B_\omega^2)\) is lower order than the
displayed leading term in the statement.
In the first term the source transforms converge at zero
to \(A>0\) and are equicontinuous there by their uniform
algebraic decay. Rescaling \(\xi=\sqrt\omega\,\eta\) gives
the coefficient \(K_n\) for \(n<6\). For \(n=6\), the radial
integral on a small fixed ball has leading term
\(\frac12\log(1/\omega)\). This proves the slope equivalents.
Integrating them and using the endpoint mass in dimensions
five and six gives the mass equivalents.
\end{proof}
\endgroup

\section{Worked examples}

{\color{black}\paragraph{A Sobolev-critical defocusing power in dimension three.}
For \(f(t)=t^{7/3+\eta}-t^5\) with \(\eta>0\) small, set
\(W=W_{7/3,0}\) and \(c_{\mathrm{ref}}=Q(W)\). Here
\(b_*=2\), \(\delta\sim9\eta/8\), and
\(\alpha_*=(2c_{\mathrm{ref}})^{-1}\int W^6\).
Proposition~\ref{prop threshold corrections} gives
\[
 \omega_{\rm m}\sim
   \left(\frac{c_{\mathrm{ref}}\delta}{\int W^6}\right)^{1/2},
 \qquad
 \frac{\omega_{\rm g}}{\omega_{\rm m}}\longrightarrow\sqrt3,
 \qquad
 c_{\rm g}-c_{\rm m}\sim
 c_{\mathrm{ref}}\delta\left(1-\frac{\log3}{2}\right).
\]
Thus there are two positive profiles at each mass strictly
between the stationary and attainment thresholds, while the
energy infimum is zero and unattained throughout that interval.}

\begingroup\color{black}
\paragraph{A three-dimensional example with cubic defocusing.}
Take \(f(t)=t^{7/3+\eta}-t^3\) for \(t>0\), with
\(\eta>0\) small, and extend it oddly.
Here \(b_*=1/2\) and \(\delta\sim 9\eta/8\).
The stationary and attainment frequencies satisfy

\[
 \omega_{\rm g}/\omega_{\rm m}\to9/4.
\]

At any fixed scaled frequency \(\omega=t\omega_{\rm m}\)
with \(0<t<1\), Proposition~\ref{prop n3 spectral asymptotics}
gives the positive radial eigenvalue
\[
 \lambda_{\rm lin}\sim
   \omega\sqrt{\frac{9\mathcal C}{8}(1-\sqrt t)\eta}.
\]
At \(\omega_{\rm g}\) the corresponding pair is imaginary
with modulus asymptotic to
\(\omega_{\rm g}\sqrt{9\mathcal C\eta/16}\).
\endgroup

\paragraph{A finite limiting mass at exponentially small frequencies.}
For \(f(t)=t^{3+\eta}-t^{3+2\eta}\) in the plane, take
\(\varepsilon=p-q=\eta\) in
Theorems~\ref{thm uniform double fold} and~\ref{thm coalescing ground}.
Here \(\ell(1)=\log 2\), \(k=\eta^2/2\), and the masses
of the divided equation are multiplied by \(\eta^{-1}\)
when returning to the original equation. Consequently,
as \(\eta\downarrow0\), its thresholds satisfy
\[
 c_{\rm m}\longrightarrow4Q(W_{q_c}),\qquad
 \frac{c_{\rm g}-c_{\rm m}}{c_{\rm m}}\sim\frac{\eta^2}{4},\qquad
 \eta\log(\omega_{\rm m}/\eta)\longrightarrow-2\log 2,
 \qquad
 \frac{\omega_{\rm g}}{\omega_{\rm m}}\longrightarrow e .
\]

\begingroup\color{black}
\section{Exact counts and large-mass energy on the line}
\label{sec line double power}

The first integral gives a direct mass parametrization in
dimension one. The slope classification agrees with the
focusing--defocusing case in \cite[Section~5.2]{Kfoury-LeCoz-Tsai}.
We use the quadrature to identify the attainment threshold
and the exponentially small correction at large mass.

\begin{theorem}[Double powers on the line]\label{thm line double power}
Let \(1<q<p\), and let \(W\) be the centered positive
solution of \(-W''+W=W^5\) on \(\mathbb R\), so that
\(W(x)^2=\sqrt3\,\operatorname{sech}(2x)\) and
\(Q(W)=\pi\sqrt3/4\). The following counts are for positive normalized solutions
up to translation.
\begin{itemizeminus}
\item If \(q<5\), there is exactly one solution at every
positive mass, and it minimizes the energy.
\item If \(q=5\), there is exactly one solution at each mass
\(c>Q(W)\), and it minimizes the energy. For \(0<c\le Q(W)\)
there is no positive solution and \(m(c)=0\) is unattained.
\item If \(q>5\), the mass curve has a unique nondegenerate
minimum \(c_{\rm m}\). The count is zero below \(c_{\rm m}\),
one at \(c_{\rm m}\), and two above \(c_{\rm m}\).
There is a strictly larger \(c_{\rm g}\), determined by the
unique zero of the energy on the higher-frequency branch.
The energy infimum is zero and unattained below \(c_{\rm g}\).
At and above \(c_{\rm g}\) the higher-frequency solution
is the unique minimizer up to translation and sign.
\end{itemizeminus}

For every \(p>q>1\), define \(G(t)=2F(t)/t^2\) for \(t>0\)
and extend it by \(G(0)=0\). Let \(a,\omega_*,W_*,\sigma_*\)
be as in Theorem~\ref{thm large mass geometry},
and put \(K=W_*''(a)\), \(L=a^2/\sqrt K\), and
\begin{align*}
 C_{\rm end}&=L\log(2a)+\int_0^a
 \left[\frac{a-x}{\sqrt{\omega_*-G(a-x)}}-\frac{L}{x}\right]dx,\\
 D_{\rm end}&=\frac{K}{a^2}\exp(2C_{\rm end}/L).
\end{align*}
As \(c\to\infty\), the minimizing frequency \(\omega(c)\)
and the minimum energy satisfy
\begin{align}
 \omega_*-\omega(c)&\sim D_{\rm end}e^{-2c/L},\label{eq line exp freq}\\
 m(c)&=-\omega_*c+2\sigma_*-
            \frac{L D_{\rm end}}2e^{-2c/L}(1+o(1)).
 \label{eq line exp energy}
\end{align}
\end{theorem}

\begin{proof}
The first integral for a decaying positive state is
\((u')^2=u^2(\omega-G(u))\).
The peak \(A\) of such a state is the smaller root
of \(G(A)=\omega\). For \(0<\omega<\omega_*\), the
positive decaying profile exists and is unique up to
translation by separation of variables on the decreasing
half-line and even reflection. The first integral excludes
all other frequencies. In particular the double root at
\(\omega=\omega_*\) cannot be attained at a finite point,
and the right-hand side is negative for small positive \(u\)
when \(\omega\le0\). With the half-mass convention this gives
\[
 M(G(A))=\int_0^A\frac{t\,dt}{\sqrt{G(A)-G(t)}}.
\]
Write \(G(t)=g_qt^{q-1}-g_pt^{p-1}\),
where \(g_r=2/(r+1)\), and put
\(\theta=(g_p/g_q)A^{p-q}\). Then
\[
 M(G(A))=g_q^{-1/2} A^{(5-q)/2} I(\theta),\qquad
 I(\theta)=\int_0^1
 \frac{y\,dy}{\sqrt{1-y^{q-1}-\theta(1-y^{p-1})}} .
\]
Here \(0<\theta<\theta_*=(q-1)/(p-1)\).
Differentiation under the integral gives \(I'>0\) and
\((\log I)''>0\). For the latter, the logarithmic second
derivative of the integrand in \(\theta\) is positive,
and the logarithmic second derivative of its integral
is the average of those derivatives plus the variance
of the logarithmic first derivative, with the integrand
as weight. Consequently
\[
 \frac{d\log M}{d\log A}
       =\frac{5-q}{2}+(p-q)\theta\,\frac{I'(\theta)}{I(\theta)}
\]
increases strictly, with positive derivative for \(A>0\).
It starts at \((5-q)/2\) and diverges to \(+\infty\)
as \(A\uparrow a\), since \(I(\theta)\to\infty\) at the
finite upper endpoint and \((\log I)'\) is increasing.
The divergence follows directly at \(\theta_*\), where
the expression under the square root vanishes
quadratically at \(y=1\). At \(A=0\), the displayed
mass formula gives limit \(0\), \(Q(W)\), or \(+\infty\)
according as \(q<5\), \(q=5\), or \(q>5\). At \(q=5\)
the constant is the mass of the unit-frequency pure
power by the same quadrature at \(\theta=0\).
This proves the counts and nondegeneracy.

Spreading gives $m(c)\le0$. For $m(c)<0$, rearrange a minimizing sequence into even decreasing functions. The bound $F(t)\le Ct^2$ gives boundedness in $H^1(\mathbb R)$, and
\[
 |u_j(x)|^2\le Cc/|x|,\qquad
 u_j\rightharpoonup v\text{ in }H^1,\qquad
 u_j\to v\text{ in }L^r\quad(2<r<\infty).
\]
Thus $E(v)\le m(c)<0$. If $Q(v)<c$, set $s=c/Q(v)>1$. Then
\[
 Q(v(\cdot/s))=c,\qquad
 E(v(\cdot/s))=sE(v)+\tfrac12(s^{-1}-s)\|v'\|_2^2<m(c),
\]
a contradiction. Hence $Q(v)=c$ and $E(v)=m(c)$. The multiplier equation and ODE uniqueness give a positive representative of every minimizer, up to translation and sign.

The first integral yields
\(E(u_\omega)+\omega M(\omega)=\int |u_\omega'|^2
 =2\int_0^A t\sqrt{\omega-G(t)}\,dt\).
The quadrature and this identity give \(E(u_\omega)\to0\)
as \(\omega\downarrow0\), and \(E(u_\omega)\to-\infty\)
as \(\omega\uparrow\omega_*\). Along the branch,
\(dE/d\omega=-\omega M'(\omega)\).
For \(q\le5\), every profile thus has negative energy
and minimizes at its mass. For \(q>5\) the energy is
positive on the lower-frequency branch, then decreases
to \(-\infty\) on the upper branch, with a single zero
there. Negative-infimum attainment and the classification
of the positive profiles give the assertions involving
\(c_{\rm g}\), including attainment at the zero.

It remains to expand the large-mass quadrature. Set
\(h=a-A\) and \(k=K/a^2=-G''(a)/2\). Then
\(\omega_*-\omega\sim kh^2\).
For small \(h\le x\) near zero,
\[
 G(a-h)-G(a-x)=k(x^2-h^2)\bigl(1+O(x)\bigr).
\]
Subtract \(L/\sqrt{x^2-h^2}\) from the mass integrand
after changing variables to \(x=a-t\).
The remaining integrand is bounded near zero by
\(C x/\sqrt{x^2-h^2}\), whose integral over \([h,\rho]\)
is at most \(C\rho\), uniformly in \(h\le\rho\).
Away from zero it converges uniformly to the integrand
in \(C_{\rm end}\). Since
\(\int_h^a dx/\sqrt{x^2-h^2}=\log(2a/h)+o(1)\),
we obtain 
\[
 M(G(A))=L\log(1/h)+C_{\rm end}+o(1).
\]

This proves \eqref{eq line exp freq}. The first integral
also gives \(m(c)+\omega_*c\to 2\sigma_*\), since
\(c(\omega_*-\omega(c))\to0\). Finally its derivative
is \(\omega_*-\omega(c)\) for large \(c\). Integrating
\eqref{eq line exp freq} from \(c\) to infinity proves
\eqref{eq line exp energy}.
\end{proof}
\endgroup

\section{Variational asymptotics at the upper frequency endpoint}
\label{app large mass}

\begingroup\color{black}
\subsection{Large-mass surface energy and the shape of near-minimizers}

The large-frequency endpoint theory of Lewin and Rota Nodari
\cite[Theorem~4]{Lewin-Nodari-2020} describes the centered
stationary profile. Here we estimate the energy and the
rescaled density of arbitrary near-minimizers at prescribed
mass. The coarea argument uses the isoperimetric inequality
with the usual quadratic mass constraint of the Schr\"odinger
problem. For quantitative stability under a diffuse volume
constraint adapted to the Allen--Cahn energy, see
\cite{Maggi-Restrepo-Allen-Cahn}.

\begin{theorem}[Surface energy and quantitative ball approximation]
\label{thm large mass geometry}
Let \(n\ge2\), \(p>q>1\), and
\(F(t)=|t|^{q+1}/(q+1)-|t|^{p+1}/(p+1)\).
Use \(X_p=H^1(\mathbb R^n)\cap L^{p+1}(\mathbb R^n)\).
Let \(a>0\) maximize \(2F(t)/t^2\) on \(t>0\), put
\(\omega_*=2F(a)/a^2\), and define
\[
 W_*(t)=\tfrac12\omega_*t^2-F(t),\qquad
 \sigma_*=\int_0^a\sqrt{2W_*(t)}\,dt.
\]
Let \(\mathcal B\subset\mathbb R^n\) be the centered ball
of volume \(2/a^2\), and write \(S_*=\sigma_*P(\mathcal B)\),
where \(P\) denotes the perimeter. As \(c\to\infty\),
\begin{equation}\label{eq large mass surface}
 m(c)=-\omega_*c+S_*c^{1-1/n}
               +O(c^{1-3/(2n)}).
\end{equation}
There are constants \(C,c_0>0\) depending only on \(n,p,q\)
such that every \(u\in X_p\) with \(Q(u)=c\ge c_0\) satisfies
\begin{equation}\label{eq large mass shape}
 \inf_{y\in\mathbb R^n}
 \left\||u(c^{1/n}\,\cdot)|^2-a^2\mathbf 1_{\mathcal B+y}\right\|_1
 \le C\left(
     \sqrt{\frac{E(u)-m(c)}{c^{1-1/n}}}+c^{-1/(4n)}
      \right).
\end{equation}
Thus energy excess \(o(c^{1-1/n})\) forces convergence of
the rescaled density, up to translation, to a single ball.
For a centered radially decreasing nonnegative minimizer,
the density error with \(y=0\) is \(O(c^{-1/(2n)})\).
\end{theorem}

\begin{proof}
The maximum of \(2F(t)/t^2\) is unique and nondegenerate,
as follows by differentiating the two powers. Hence
\(W_*\ge0\), with zeros at \(0\) and \(\pm a\).
On the nonnegative half-line the two wells are quadratic:
\(W_*(t)\) is comparable to \(t^2\) near zero and to
\((t-a)^2\) near \(a\). At infinity it grows like
\(t^{p+1}/(p+1)\).

Let \(\epsilon=c^{-1/n}\) and \(v(x)=|u(c^{1/n}x)|\).
The modulus preserves both the mass and the energy for
real \(u\). Thus \(\|v\|_2^2=2\), and
\[
 J_\epsilon(v):=\int_{\mathbb R^n}
       \left(\frac{\epsilon}{2}|\nabla v|^2+
                         \frac{W_*(v)}{\epsilon}\right)
       =\frac{E(u)+\omega_*c}{c^{1-1/n}}.
\]
For the upper bound, let \(w:\mathbb R\to(0,a)\) solve
\(w'=-\sqrt{2W_*(w)}\), with \(w(0)=a/2\).
The quadratic wells give exponential decay at \(+\infty\)
and exponential convergence to \(a\) at \(-\infty\).
Write \(\rho_0\) for the radius of \(\mathcal B\).
For the radial trial
\(v_{\epsilon,\rho}(x)=w((|x|-\rho)/\epsilon)\),
polar integration gives, uniformly for \(\rho\) in a
compact interval about \(\rho_0\),
\[
 \|v_{\epsilon,\rho}\|_2^2=a^2|B_\rho|+O(\epsilon),
 \qquad J_\epsilon(v_{\epsilon,\rho})
              =\sigma_*P(B_\rho)+O(\epsilon).
\]
For the first estimate subtract \(a^2\mathbf1_{(-\infty,0)}\)
from \(w^2\) in the rescaled radial integral. For the second,
use \(w'^2=2W_*(w)\) and
\(\int_{\mathbb R}2W_*(w(s))\,ds=\sigma_*\).
Both integrands have finite moments by exponential decay,
which gives the uniform errors upon expanding the radial
Jacobian. Continuity in \(\rho\) gives \(\|v_{\epsilon,\rho}\|_2^2=2\)
for some \(\rho=\rho_0+O(\epsilon)\).
The corresponding trial proves \(\inf J_\epsilon\le S_*+C\epsilon\).

For the lower bound it suffices to consider \(J_\epsilon(v)\)
bounded by a fixed constant larger than \(S_*+1\).
In this range \(\int W_*(v)\le C\epsilon\).
Let \(D_t=\{v>t\}\) and \(V=|\mathcal B|\). Then
\begin{equation}\label{eq density threshold estimate}
 \|v^2-a^2\mathbf1_{D_{a/2}}\|_1\le C\sqrt{\epsilon}.
\end{equation}
Indeed on \(v\le a/2\) the integrand is bounded by \(CW_*(v)\).
On \(a/2<v\le 2a\), it is bounded by \(C\sqrt{W_*(v)}\)
and the region has bounded measure, by the mass constraint.
On \(v>2a\) the integrand is again bounded by \(CW_*(v)\).
For \(\tau=\epsilon^{1/4}\) and \(\tau\le t\le a-\tau\),
\(D_t\triangle D_{a/2}\) lies where \(W_*(v)\ge C^{-1}\tau^2\).
Consequently \(|D_t\triangle D_{a/2}|\le C\sqrt\epsilon\),
and \eqref{eq density threshold estimate} gives
\(\big||D_t|-V\big|\le C\sqrt\epsilon\) uniformly in \(t\).

Use \(g(t)=\sqrt{2W_*(t)}\) and write \(I_n(V')\) for
the perimeter of a ball of volume \(V'\).
The pointwise inequality in the energy bounds
\(\int|\nabla\Phi(v)|\), where
\(\Phi(t)=\int_0^{\min(t,a)}g(s)\,ds\) for \(t\ge0\).
Since \(\Phi(t)\le Ct^2\), the mass constraint makes
\(\Phi(v)\) integrable. The coarea formula gives
\[
 J_\epsilon(v)\ge
 \int_\tau^{a-\tau}g(t) I_n(|D_t|)\,dt+
 \int_\tau^{a-\tau}g(t)\bigl[P(D_t)-I_n(|D_t|)\bigr]\,dt .
\]
The first integral is at least \(S_*-C\sqrt\epsilon\).
Indeed \(I_n\) is Lipschitz near \(V>0\) and the omitted
intervals have total \(g\)-integral \(O(\tau^2)\).
The second integral is nonnegative. Taking the infimum
and combining with the trial proves \eqref{eq large mass surface}.

Set \(\Delta=(E(u)-m(c))/c^{1-1/n}\). For \(\Delta\le1\)
the upper bound on the infimum gives \(J_\epsilon(v)\)
bounded and \(J_\epsilon(v)\le S_*+C\epsilon+\Delta\).
The last coarea estimate therefore bounds the integrated
isoperimetric deficit by \(C(\Delta+\sqrt\epsilon)\).
On a fixed closed interval in \((0,a)\) of positive length,
\(g\) is bounded below. Thus there is a level \(t\) in that
interval with
\[
 P(D_t)-I_n(|D_t|)\le C(\Delta+\sqrt\epsilon).
\]
The quantitative isoperimetric inequality of Fusco, Maggi
and Pratelli \cite{Fusco-Maggi-Pratelli-2008} gives a ball
of volume \(|D_t|\) whose symmetric difference from \(D_t\)
has measure at most \(C(\sqrt\Delta+\epsilon^{1/4})\).
Here the volumes are bounded above and away from zero.
Adjusting the radius of the ball to volume \(V\) changes
the measure by \(O(\sqrt\epsilon)\). Combining this estimate
with \eqref{eq density threshold estimate} and the comparison
of \(D_t\) with \(D_{a/2}\) yields \eqref{eq large mass shape}.
For \(\Delta>1\), the density distance is at most \(4\)
by the mass constraint, so the same estimate holds after
increasing the constant. For a centered radially decreasing
minimizer, \(D_{a/2}\) is already a centered ball.
Its symmetric difference from \(\mathcal B\) is
\(\big||D_{a/2}|-V\big|=O(\sqrt\epsilon)\) by
\eqref{eq density threshold estimate}. This gives the improved
density bound in the radial case.
\end{proof}

\endgroup

\begingroup\color{black}
\subsection{The curvature correction to the minimum energy}

The next term in \eqref{eq large mass surface} can be
computed from the planar transition and the first change
in the density of the interior phase.

\begin{proposition}[Third term in the large-mass expansion]
\label{prop large mass curvature}
Under the hypotheses of Theorem~\ref{thm large mass geometry},
write \(\nu_n=|S^{n-1}|\) and
\(R_c=(2nc/(\nu_n a^2))^{1/n}\).
Let \(K=W_*''(a)>0\), \(D=2(n-1)\sigma_*/a^2\), and let
\(w\) be any translate of the decreasing transition
from \(a\) to \(0\) with \(w'=-\sqrt{2W_*(w)}\). Define
\[
 A=\int_{\mathbb R}\bigl(w(s)^2-a^2\mathbf1_{\{s<0\}}\bigr)\,ds,
 \qquad
 B=\int_{\mathbb R}s\,w'(s)^2\,ds .
\]
Then
\begin{equation}\label{eq large mass curvature}
 \begin{split}
 m(c)={}&-\omega_*c+\nu_n\sigma_*R_c^{n-1}
            +\nu_n \mathcal T R_c^{n-2}+o(R_c^{n-2}),\\
 \mathcal T={}&(n-1)\left(B-\frac{\sigma_* A}{a^2}\right)
                     -\frac{a^2 D^2}{2nK}.
 \end{split}
\end{equation}
The coefficient \(\mathcal T\) is independent of the translate
chosen for \(w\).
\end{proposition}

\begin{proof}
Use a centered positive minimizer \(u=u_\omega\), with
\(\omega\uparrow\omega_*\) as \(c\to\infty\), by
\cite[Theorems~4, 6 and~7]{Lewin-Nodari-2020}.
Write \(d=\omega_*-\omega\) and let \(a_\omega\) be the
larger positive root of \(W_*'(t)=dt\).
The implicit function theorem gives
\(a_\omega=a+ad/K+O(d^2)\). Choose \(R\) so that
\(u(R)=w(0)\). By \cite[Theorem~4 and Lemma~5.2]{Lewin-Nodari-2020},
\(dR\to D\), \(u(R+s)\to w(s)\) locally uniformly,
and for some fixed \(C,\kappa>0\),
\[
 |u'(R+s)|+
 \left|u(R+s)-a_\omega\mathbf1_{\{s<0\}}\right|
 \le C e^{-\kappa|s|}\qquad(s\ge -R).
\]
In particular, dominated convergence with the radial
Jacobian gives
\begin{equation}\label{eq large mass radius shift}
 \frac{2c}{\nu_n}
  =\frac{a_\omega^2}{n}R^n+A R^{n-1}+o(R^{n-1}),
 \qquad
 R_c=R+\frac{A}{a^2}+\frac{2D}{nK}+o(1).
\end{equation}

For the energy, extend \(\sqrt{2W_*(t)}\) from \([0,a]\)
to a signed function \(g\) by taking the negative square
root above \(a\). Then \(g\) is \(C^1\) on
\([0,a_\omega]\), \(g g'=W_*'\), and \(g'(a)<0<g'(0)\).
Set \(H(t)=\int_0^t g(z)\,dz\) and \(z_\omega=u'+g(u)\).
Completing the square and integrating the mixed term by parts
gives
\[
 \frac{E(u)+\omega_*c}{\nu_n}
   =(n-1)\int_0^\infty H(u(r))r^{n-2}\,dr
     +\frac12\int_0^\infty z_\omega(r)^2r^{n-1}\,dr .
\]
In the first integral, \(H(a_\omega)=\sigma_*+O(d^2)\).
Subtracting the function \(H(a_\omega)\mathbf1_{\{r<R\}}\)
and using the exponential bounds yields
\[
 (n-1)\int_0^\infty H(u(r))r^{n-2}\,dr
 =\sigma_*R^{n-1}+(n-1) B R^{n-2}+o(R^{n-2}).
\]
Here the excess integral converges after division by
\(R^{n-2}\) to
\(\int_{\mathbb R}[H(w(s))-\sigma_*\mathbf1_{\{s<0\}}]\,ds=B\),
by integrating by parts and using \((H(w))'=-w'^2\).

We now isolate the contribution of the interior to the
square term. The radial equation gives
\[
 z_\omega'-g'(u)z_\omega=-du-\frac{n-1}{r}u'.
\]
Fix \(L>0\) so that \(g'(u)\) is bounded strictly below zero
on \([R/2,R-L]\) and strictly above zero on \([R+L,\infty)\).
Such an \(L\) follows from the exponential bounds and
\(a_\omega\to a\). The right-hand side is \(O(R^{-1})\)
on \(r\ge R/2\). On the inner interval solve the first-order
equation forward from \(R/2\), where
\(z_\omega=g(a_\omega)+O(e^{-\kappa R/2})=O(R^{-1})\).
On the outer interval solve it backward from infinity,
where \(z_\omega\to0\). Both integrating factors give
\(|z_\omega|\le C/R\). On \([R-L,R+L]\) the same
bound follows by integrating over a fixed length with
bounded coefficients. For \(r\le R/2\) it follows directly
from the exponential bounds.

Hence
\[
 \frac12\int_0^\infty z_\omega(r)^2r^{n-1}\,dr
   =\frac{W_*(a_\omega)}nR^n+o(R^{n-2}).
\]
Indeed in a window \(|r-R|\le L_0\log R\) the integral
of \(z_\omega^2-g(a_\omega)^2\mathbf1_{\{r<R\}}\) is
\(O(R^{n-3}\log R)\). Outside that window,
\(|z_\omega-g(a_\omega)\mathbf1_{\{r<R\}}|
 \le C e^{-\kappa|r-R|}\).
Taking \(L_0\) sufficiently large gives \(o(R^{n-2})\)
after integration with the radial Jacobian.
Since \(W_*(a_\omega)=a^2d^2/(2K)+O(d^3)\), the resulting
bulk term is \(a^2D^2 R^{n-2}/(2nK)+o(R^{n-2})\).

Substituting \eqref{eq large mass radius shift} into the
two energy terms and using \(2(n-1)\sigma_*=a^2D\)
gives \eqref{eq large mass curvature}.
Replacing \(w(s)\) by \(w(s-\ell)\) adds \(a^2\ell\)
to \(A\) and \(\sigma_*\ell\) to \(B\).
This proves translation independence.
\end{proof}

In dimension three with \(q>7/3\) sufficiently close to \(7/3\)
and \(p>7/3\) fixed, the higher-frequency state minimizes
the energy at large \(c\) by Proposition~\ref{prop threshold corrections},
and the low-frequency rescaling gives \(E_-(c)=o(1)\).
Thus the large-mass gap of Proposition~\ref{prop n3 equal mass energy}
has the same three terms as \(-m(c)\), with error \(o(c^{1/3})\).
\endgroup

{\color{black}\paragraph{Cubic--quintic large-mass energy in dimensions one, two and three.}
For the cubic--quintic potential \(F(t)=t^4/4-t^6/6\),
the quadrature on the line gives

\[
 \omega(c)=\tfrac{3}{16}\tanh^2(2c/\sqrt3).
\]

Integrating \(m'(c)=-\omega(c)\), with \(m(0)=0\), yields
\[
 m(c)=-\frac{3}{16}c+\frac{3\sqrt3}{32}
                       \tanh\!\left(\frac{2c}{\sqrt3}\right).
\]
In the plane, Theorem~\ref{thm large mass geometry}
and Proposition~\ref{prop large mass curvature} give
\[
 m(c)=-\frac{3}{16}c
       +\frac{3}{16}\sqrt{2\pi}\,c^{1/2}
       +\frac{21\pi}{128}+o(1).
\]
One can use the transition
\[
 w(s)^2=\frac{a^2}{1+e^{2a^2s/\sqrt3}},\qquad a^2=\frac34 .
\]
The mass excess \(A\) vanishes by symmetry and
\(B=a^2/8=3/32\) by changing variables to \(w^2/a^2\).
In dimension three, the same transition gives
\begin{align*}
 m(c)={}&-\frac{3}{16}c+
       \frac{9}{64\sqrt3}\,4\pi(2/\pi)^{2/3}c^{2/3}\\
       &+\frac{5\pi}{8}(2/\pi)^{1/3}c^{1/3}+o(c^{1/3}).
\end{align*}
The limiting rescaled density in dimension three is \(3/4\)
on a ball of volume \(8/3\), up to translation. This also holds
for families with energy excess \(o(c^{2/3})\).}

\end{document}